\documentclass[a4paper,10pt]{article}

\usepackage[margin=30truemm]{geometry}
\usepackage{graphicx}

\usepackage{latexsym}

\usepackage{amsmath,amssymb,amsthm,bbm,amscd}

\usepackage{amsfonts}
\usepackage{bm}
\usepackage{fancybox}
\usepackage{empheq}
\usepackage{mathrsfs}
\usepackage{mathtools}
\usepackage{mleftright}
\usepackage{nicematrix}
\usepackage{makecell}
\usepackage{multirow}
\usepackage{enumitem}

\usepackage{url}

\usepackage[style=alphabetic, giveninits=true, backend=biber,maxbibnames=99]{biblatex}
\usepackage{bbm}
\mleftright
\usepackage{tikz}
\theoremstyle{definition}

\allowdisplaybreaks
\renewcommand{\Re}{\operatorname{Re}}

\DeclareMathOperator{\disc}{Disc}

\DeclareMathOperator{\res}{Res}
\DeclareMathOperator{\aut}{Aut}

\DeclareMathOperator{\sgn}{sgn}

\DeclareMathOperator{\BLC}{BLC}
\DeclareMathOperator{\Gal}{Gal}
\DeclareMathOperator{\Hom}{Hom}
\DeclareMathOperator{\Sym}{Sym}
\DeclareMathOperator{\Ker}{Ker}

\theoremstyle{plain}
\newtheorem{thm}{Theorem}[section]
\newtheorem{prop}[thm]{Proposition}
\newtheorem{lem}[thm]{Lemma}
\newtheorem{cor}[thm]{Corollary}

\theoremstyle{definition}
\newtheorem{rem}[thm]{Remark}

\newcommand{\Z}{\mathbb{Z}}
\newcommand{\Q}{\mathbb{Q}}
\newcommand{\R}{\mathbb{R}}
\newcommand{\C}{\mathbb{C}}
\newcommand{\rk}[1]{\mathrm{#1} \left( K \right)}
\newcommand{\rkp}[1]{\mathrm{#1} \left( K_p \right)}
\newcommand{\Nfixd}[1]{\sum_{\substack{f \colon 3\text{-adm.} \\ f < #1 }} N^f_d \left( \sigma \right)}
\newcommand{\Nfixdsig}[2]{\sum_{\substack{f \colon 3\text{-adm.} \\ f < #1 }} N^f_d \left( #2 \right)}
\newcommand{\Nfixdpuresig}[2]{\sum_{\substack{f \colon 3\text{-adm.} \\ f < #1 }} N^f_{-3} \left( #2 \right)}
\newcommand{\Nfixdcycsig}[2]{\sum_{\substack{f \colon 3\text{-adm.} \\ f < #1 }} N^f_{1} \left( #2 \right)}
\newcommand{\Nfixf}[1]{\sum_{\substack{d \colon \textnormal{fund.disc.}  \\ \left| d \right| < #1 }} N^f_d \left( \sigma \right)}

\usepackage{hyperref}
\pdfoutput=1

\title{Secondary terms in counting cubic fields ordered by generalized discriminants}
\author{Tatsuya Yamada}
\date{\today}

\begin{document}

\maketitle

\begin{abstract}
    We improve the error term in Shankar and Thorne's count of cubic fields ordered by generalized discriminants. This yields new secondary terms in two ranges of the ordering parameter. We also improve the dependence of the error term on the prescribed local conditions. As applications, we obtain secondary terms for non-abelian sextic Galois extensions of the rationals ordered by discriminant and for cubic fields ordered by the radical of the discriminant. 
\end{abstract}

\section{Introduction}\label{sec1}
Let $N^{\pm}_6 \left( S_3 , X \right)$ denote the number of isomorphism classes of Galois sextic fields $F$ with Galois group $S_3$, such that $0 < \pm \disc \left( F \right) < X$. The primary term of $N^{\pm}_6 \left( S_3 , X \right)$ was obtained independently by Belabas and Fouvry \cite{bf} and by Bhargava and Wood \cite{bw}. Later, Taniguchi and Thorne \cite{tt3} gave a power-saving error estimate and conjectured a secondary term of order $X^{5/18}$ along with its coefficient. Shankar and Thorne \cite{st} further improved the error estimate. In this paper, we prove the conjecture in \cite[(1.2)]{tt3} in the following theorem. 

\begin{thm}\label{s3sextic}
    We have
    \begin{equation*}
        N^{\pm}_6 \left( S_3 , X \right)
        =
        c_6^\pm
        X^{1/3} 
        + k_6^\pm X^{5/18} + O_\varepsilon \left( X^{8/29 + \varepsilon} \right),
    \end{equation*}
    where $c_6^\pm$ and $k_6^\pm$ are the explicit constants given in \eqref{c6} and \eqref{k6}, respectively. 
\end{thm}
For a cubic field $K$, let $\rk{R}$ be the radical of its discriminant, that is, the product of the primes that ramify in $K$. Let $N^{\pm}_{\mathrm{R}} \left( X \right)$ count the isomorphism classes of cubic fields $K$ with $\rk{R} < X$ and $\pm \disc \left( K \right) > 0$. Shankar and Thorne \cite{st} showed that the leading term of $N^{\pm}_{\mathrm{R}} \left( X \right)$ is a constant
multiple of $X \log X$. Our second theorem determines the coefficient of $X$ and gives a power-saving error term.

\begin{thm}\label{radical}
    There exist constants $b^\pm_{\mathrm{R}}$ such that
    \begin{equation*}
        N^{\pm}_{\mathrm{R}} \left( X \right)
        = a^\pm_{\mathrm{R}} X \log X + b^\pm_{\mathrm{R}}X + O_{\varepsilon} \left( X^{16/17 + \varepsilon} \right),
    \end{equation*}
    where $a^\pm_{\mathrm{R}}$ are the explicit constants given in \eqref{ar}.
\end{thm}
We also give a formula for $b^\pm_{\mathrm{R}}$ involving a convergent integral, Euler's constant, and a convergent series over primes. 

To prove Theorems~\ref{s3sextic} and~\ref{radical}, we consider a more general counting problem. In this paper, we study the distribution of cubic fields ordered by ``generalized discriminants'' with specified local conditions, which was investigated by Shankar and Thorne \cite{st}, and improve upon their results. 

To state our main theorem, we first prepare the necessary definitions. Let $K$ be a cubic field. If $K$ is non-Galois, let $\rk{D}$ denote the discriminant of the quadratic resolvent field of $K$ (the unique quadratic subfield of the Galois closure of $K$ over $\Q$). If $K$ is Galois (that is, cyclic), we set $\rk{D} \coloneqq 1$. Then it is known that there exists a positive integer $\rk{F}$ such that
\begin{equation*}
    \disc \left( K \right) = \rk{D} {\rk{F}}^2
\end{equation*}
and that $\rk{F}$ is squarefree away from $3$ and not divisible by $27$. Following \cite{st}, for any positive real number $\beta$, we define 
\begin{equation*}
    \disc_\beta \left( K \right) \coloneqq \left| \rk{D} \right| {\rk{F}}^{\beta},
\end{equation*}
and we call it a \textit{generalized discriminant} of $K$. For $\alpha, \beta > 0$, the identity $\left| \rk{D}\right|^{\alpha} {\rk{F}}^{\beta} = \left( \disc_{\beta/\alpha} \left( K \right) \right)^\alpha$ shows that it suffices to take $\alpha = 1$ when ordering cubic fields. For a non-Galois cubic field $K$ with Galois closure $\widetilde{K}$, we have $\left| \disc \bigl( \widetilde{K} \bigr) \right| = \left( \disc_{4/3} \left( K \right) \right)^3$. Moreover, $\rk{R}$ coincides with $\disc_1 \left( K \right)$ up to factors at the primes $2$ and $3$.

We now describe the local conditions on the cubic fields we count. For each place $v$ of $\Q$, let $\mathscr{A}_v$ denote the set of all isomorphism classes of cubic \'{e}tale algebras over $\Q_v$. For each prime $p$, cubic \'{e}tale algebras over $\Q_p$ are classified into five splitting types: totally split, partially split, inert, partially ramified, and totally ramified. We denote these splitting types, as well as the corresponding subsets of $\mathscr{A}_p$ by $(111)$, $(21)$, $(3)$, $(1^2 1)$, and $(1^3)$, respectively. 

For each place $v$ of $\Q$, take a subset $\sigma_v \subseteq \mathscr{A}_v$ and assume that $\sigma_p = \mathscr{A}_p$ for all but finitely many primes $p$. We call such a collection $\sigma = \left( \sigma_v \right)_v$ a \textit{collection of local conditions} for cubic fields. Furthermore, we assume that each $\sigma_p$ ($p = 2,3$) is a union of equivalence classes in $\mathscr{A}_p$ determined by the following data:
\begin{itemize}
    \item $p=2$: the splitting type and the $2$-adic valuation of the discriminant;
    \item $p=3$: the splitting type, the $3$-adic valuation of the discriminant, and whether the discriminant is a square in $\Q_3^\times$.
\end{itemize}
We say that $\sigma$ is \textit{pure} if for every prime $p \ge 5$ with $\sigma_p \neq \mathscr{A}_p$, one of the following conditions holds:
\begin{equation*}
    \sigma_p \subseteq (111) \cup (21) \cup (3), \quad \sigma_p = (1^2 1), \quad \sigma_p = (1^3).
\end{equation*}
For a pure collection $\sigma = \left( \sigma_v \right)_v$, we define $u_\sigma$, $r_\sigma$, and $t_\sigma$ to be the products of those primes $p \ge 5$ satisfying these three conditions, respectively. By abuse of notation, we also write $\sigma = \left( \sigma_v \right)_v$ for the set of isomorphism classes of cubic fields $K$ such that $K \otimes_{\Q} \Q_v \in \sigma_v$ for all $v$. 

For any $\beta > 0$, we define
\begin{equation*}
    N_\beta \left( \sigma , X \right)
    \coloneqq
    \# \left\{ K \in \sigma ~\middle\vert~ \rk{D} \neq -3, \disc_\beta \left( K \right) < X \right\}.
\end{equation*}
For the exclusion of cubic fields $K$ with $\rk{D} = -3$, see Remark~\ref{dneq-3} below. The following theorem is the main theorem of this paper. 

\begin{thm}\label{maintheorem}
    Let $\sigma$ be a pure collection. We have
    \begin{equation*}
        N_{\beta} \left( \sigma , X \right)
        =
        M_\beta \left( \sigma , X \right)
        + E_{\beta} \left( \sigma , X \right),
    \end{equation*}
    where the main term $M_\beta \left( \sigma , X \right)$ is given by
    \begin{equation*}
        M_\beta \left( \sigma , X \right)
        =
        \begin{dcases}
            L_3 \left( \sigma , 1/ \beta \right) X^{1/ \beta}
            &\text{if}~\beta \le \frac{6}{7},\\
            L_1 \left( \sigma , \beta \right) X
            + L_3 \left( \sigma , 1/ \beta \right) X^{1/ \beta}
            &\text{if}~\frac{6}{7} < \beta < \frac{10}{9}, \beta \neq 1,\\
            A \left( \sigma \right) X \log X
            + B \left( \sigma \right) X
            &\text{if}~\beta = 1,\\
            L_1 \left( \sigma , \beta \right) X
            &\text{if}~\frac{10}{9} \le \beta \le \frac{46}{35},\\
            L_1 \left( \sigma , \beta \right) X
            + L_2 \left( \sigma , 5\beta/6 \right) X^{5/6}
            &\text{if}~\beta > \frac{46}{35}.
        \end{dcases}
    \end{equation*}
    For every $\varepsilon > 0$, the error term $E_\beta \left( \sigma , X \right)$ satisfies
    \begin{equation*}
        \\
        E_{\beta} \left( \sigma , X \right)
        \ll_{\beta , \varepsilon}
        \begin{dcases}
            X^{1/ \left( 2 \beta \right) + \varepsilon} u_\sigma^{1/2} t_\sigma^{-1/2}
            &\text{if}~\beta \le \frac{2}{5},\\
            X^{\frac{16}{10 + 7\beta} + \varepsilon}
            u_\sigma^{\frac{4 + 6 \beta}{10 + 7\beta}}
            r_\sigma^{\frac{10 \beta -4}{10 + 7\beta}}
            t_\sigma^{\frac{-8 + 4 \beta}{10 + 7 \beta}}
            &\text{if}~\frac{2}{5} < \beta < 2,\\
            X^{2/3 + \varepsilon} u_\sigma^{2/3} r_\sigma^{2/3}
            &\text{if}~\beta \ge 2.
        \end{dcases}
    \end{equation*}
    The constants $A \left( \sigma \right)$ and $B \left( \sigma \right)$ are given in \eqref{adef} and \eqref{bdef}, respectively, while $L_1$ is given in \eqref{l1euler} and \eqref{l1ac}, $L_2$ in \eqref{l2euler}, and $L_3$ in \eqref{l3def} and \eqref{l3ac}. 
\end{thm}
Theorem~\ref{maintheorem} improves the error bounds of Shankar and Thorne \cite[Theorems~4 and~5]{st} in the $X$-aspect for all $\beta < 2$. In particular, we obtain new secondary terms in the two ranges $\frac{6}{7} < \beta < \frac{10}{9}$ and $\frac{46}{35} < \beta \le \frac{7}{5}$. The first range contains $\beta = 1$ (Theorem~\ref{radical}), and the second contains $\beta = \frac{4}{3}$ (Theorem~\ref{s3sextic}). The case division for $M_\beta \left( \sigma , X \right)$ in Theorem~\ref{maintheorem} can be understood as follows. For fixed $\sigma$, the three candidate terms have orders $X$, $X^{1/\beta}$, and $X^{5/6}$ (or $X \log X$, $X$, and $X^{5/6}$ when $\beta = 1$). We retain in $M_\beta \left( \sigma , X \right)$ only those terms whose orders exceed the error bound. For $\frac{2}{5} < \beta < 2$, the thresholds follow from the equivalences below.
\begin{equation*}
    \frac{16}{10 + 7 \beta} < \min \left\{ 1 , \frac{1}{\beta} \right\} \Longleftrightarrow \frac{6}{7} < \beta < \frac{10}{9}, \quad
    \frac{16}{10 + 7 \beta} < \frac{5}{6} \Longleftrightarrow \beta > \frac{46}{35}.
\end{equation*}

For $\frac{6}{7} < \beta < \frac{10}{9}$, the relative sizes of the two terms $X$ and $X^{1/ \beta}$ in $M_\beta \left( \sigma , X \right)$ reverse across $\beta = 1$. Both $L_1 \left( \sigma , s \right)$ and $L_3 \left( \sigma , s \right)$ have a simple pole at $s=1$ with the same residue $A \left( \sigma \right)$, so when the two terms are added together, the poles cancel at $\beta = 1$. Indeed, as can be verified from \eqref{l1ac}, \eqref{l3ac}, and \eqref{bdef}, we have
\begin{equation*}
    \lim_{\beta \rightarrow 1} \left( L_1 \left( \sigma , \beta \right) X
    + L_3 \left( \sigma , \frac{1}{\beta} \right) X^{1/ \beta} \right)
    = A \left( \sigma \right) X \log X + B \left( \sigma \right) X.
\end{equation*}

For $0 < \beta < 1$, the error bound in Theorem~\ref{maintheorem} can be weaker than that of \cite[Theorem~4]{st} when $u_\sigma$ or $r_\sigma$ is large relative to $X$. In Theorem~\ref{anabou}, we therefore establish an upper bound for $N_\beta \left( \sigma , X \right)$ and alternative asymptotic estimates for $\frac{2}{5} < \beta < 1$ and $1 < \beta < 2$. Combining Theorems~\ref{maintheorem} and~\ref{anabou} with Proposition~\ref{coeffsigma}, we match or improve upon the error bounds of \cite[Theorems~4 and~5]{st} for all $\beta > 0$, both in the $X$-aspect and in their dependence on the local conditions. 

We note that Theorem~\ref{maintheorem} can be extended to the cases where arbitrary unions of splitting types are allowed for $p \ge 5$. See Remark~\ref{rmgene}. 

For the size of the main term coefficients in Theorem~\ref{maintheorem}, the following holds. The bounds below for $L_1$, $L_2$, and $L_3$ hold beyond the ranges in which each coefficient appears in Theorem~\ref{maintheorem}.

\begin{prop}\label{coeffsigma}
    For any pure collection $\sigma$, we have
    \begin{align*}
        A \left( \sigma \right)
        \ll r_\sigma^{-1} t_\sigma^{-1},
        \quad
        B \left( \sigma \right)
        \ll_{\varepsilon} u_\sigma^{\varepsilon} r_\sigma^{- 1 + \varepsilon} t_\sigma^{- 1 + \varepsilon}.
    \end{align*}
    Furthermore, we have
    \begin{align*}
        L_1 \left( \sigma , \beta \right)
        &\ll_{\beta} r_\sigma^{-1} t_\sigma^{- \beta} &&\text{for } \beta > \frac{1}{2}, \beta \neq 1,\\
        L_2 \left( \sigma , \frac{5\beta}{6} \right)
        &\ll_{\beta, \varepsilon} r_\sigma^{-1 + \varepsilon} t_\sigma^{ - 1/3 - 5 \beta /6} &&\text{for } \beta > \frac{4}{5},\\
        L_3 \left( \sigma , \frac{1}{\beta} \right)
        &\ll_{\beta, \varepsilon}
        \left\{
        \begin{aligned}
            &u_\sigma^{1/2 - 1/ \left( 2 \beta \right) + \varepsilon} r_\sigma^{- 1/\beta + \varepsilon} t_\sigma^{-1/2 -1/ \left( 2 \beta \right) + \varepsilon} \vphantom{1 < \beta < \frac{3}{2}}\\
            &r_\sigma^{-1} t_\sigma^{-1 + \varepsilon} \vphantom{\beta < 1}
        \end{aligned}
        \right.
        &&
        \begin{aligned}
            &\text{if}~ 1 < \beta < \frac{3}{2}, \\
            &\text{if}~ \beta < 1.
        \end{aligned}
    \end{align*}
\end{prop}

\begin{rem}\label{dneq-3}
    In defining $N_{\beta} \left( \sigma , X \right)$, we exclude the fields $K$ with $\rk{D} = -3$. These are precisely the pure cubic fields, which exhibit exceptional behavior because their quadratic resolvent field $\Q \left( \sqrt{-3} \right)$ contains the primitive cube roots of unity. Let us define the counting function for this family by
    \begin{equation*}
        N_\beta^{\mathrm{pr}} \left( \sigma , X \right)
        \coloneqq
        \# \left\{ K \in \sigma ~\middle\vert~ \rk{D} = -3, \disc_\beta \left( K \right) < X \right\}.
    \end{equation*}
    For this function, we can prove the following asymptotic formula (see Theorem~\ref{sbtt}):
    \begin{equation}\label{pureasym}
        N_\beta^{\mathrm{pr}} \left( \sigma , X \right)
        =
        r \left( \sigma , -3 \right) \left( \frac{X}{3} \right)^{1/\beta} \left( \frac{1}{\beta} \log \frac{X}{3} + \kappa \left( \sigma \right) \right)
        + O_{\beta, \varepsilon} \left( X^{1/ \left( 2\beta \right) + \varepsilon} u_\sigma^{1/2} t_\sigma^{-1/2} \right),
    \end{equation}
    where the constants $r \left( \sigma , -3 \right)$ and $\kappa \left( \sigma \right)$ are given in \eqref{rsigd} and \eqref{kappa}, and satisfy $r \left( \sigma , -3 \right) \ll_\varepsilon t_\sigma^{-1 + \varepsilon}$ and $\kappa \left( \sigma \right) \ll_\varepsilon u_\sigma^\varepsilon t_\sigma^\varepsilon$ (see \eqref{rbound},\eqref{kappabound}). For every $\beta > 0$, the error term in \eqref{pureasym} is absorbed into the error bound of Theorem~\ref{maintheorem}. Adding the two formulas yields an asymptotic formula for all cubic fields in $\sigma$. 
\end{rem}

For cubic fields ordered by discriminant, Taniguchi and Thorne \cite{tt} obtained an error bound uniform in the prescribed local conditions. Bhargava, Taniguchi, and Thorne \cite{btt} subsequently sharpened this bound. These estimates have found many applications in the arithmetic statistics of cubic fields. We expect the uniformity in Theorem~\ref{maintheorem} to lead to similar applications. 

We also count cubic fields by imposing separate bounds on $\left| \rk{D} \right|$ and $\rk{F}$. We define
\begin{equation*}
    N \left( \sigma ; Y,Z \right)
    \coloneqq
    \# \left\{ K \in \sigma ~\middle\vert~ \rk{D} \neq -3, \left| \rk{D} \right| < Y, \rk{F} < Z \right\}.
\end{equation*}

\begin{thm}\label{nyz}
    For any pure collection $\sigma$, we have
    \begin{equation*}
        N \left( \sigma ; Y, Z \right)
        = A \left( \sigma \right) YZ + E \left( \sigma ; Y, Z \right),
    \end{equation*}
    where $A \left( \sigma \right)$ is the same constant as in Theorem~\ref{maintheorem} and
    \begin{align*}
        E \left( \sigma ; Y , Z \right) \ll_\varepsilon
        \min &\left\{ YZ^{1/2 + \varepsilon} u_\sigma^\varepsilon r_\sigma^{-1 + \varepsilon} t_\sigma^{-1/2} + Y^{2/3 + \varepsilon} Z^{4/3 + \varepsilon} u_\sigma^{2/3} r_\sigma^{2/3},\right.\\
        &\quad \left. Y^{2/3 + \varepsilon} Z u_\sigma^{1/6} r_\sigma^{-2/3} t_\sigma^{-5/6} + Y^{5/4 + \varepsilon} Z^{1/2 + \varepsilon} u_\sigma^{1/2} t_\sigma^{-1/2}
        \right\}.
    \end{align*}
\end{thm}
This result improves upon \cite[Theorem~19]{st}, where they obtained
\begin{equation*}
    E \left( \sigma ; Y , Z \right) \ll_{\sigma,\varepsilon}
    \left( YZ \right)^\varepsilon \left( YZ^{3/5} +  Y^{11/12} Z+ 
    \min \left\{ Y^{2/3} Z^{4/3} , Y^{7/6} Z^{2/3} \right\} \right)
\end{equation*}
in the proof.

The work of Shankar and Thorne \cite{st} and this paper concern the question of how the distribution of number fields depends on the choice of height used to order them. As a generalization of Malle's conjecture, Ellenberg and Venkatesh \cite[\S 4.2]{ev} considered counting number fields ordered by discriminants weighted according to ramification types. They also posed the problem of counting number fields with independent upper bounds imposed on multiple invariants determined by ramification types. Theorems~\ref{maintheorem} and~\ref{nyz} of this paper are related to these two problems, respectively.

For quartic $D_4$-fields, the choice of height changes the order of the main term. It is a constant multiple of $X$ when the fields are ordered by discriminant \cite{cdo, mt2} and of $X \log X$ when they
are ordered by conductor \cite{asvw}. Furthermore, for a one-parameter family of heights interpolating between the discriminant and the conductor, Alberts and Bucur \cite[\S 9]{albu} obtained asymptotic formulas consisting of two distinct powers of $X$ in a range close to the conductor. For abelian extensions as well, counting problems have been studied for various heights, including ordering by discriminant \cite{Wright} and by conductor or the radical of the discriminant \cite{Wood}.

In recent years, there has been significant progress in viewing such number field counting problems as counting rational points on classifying stacks \cite{dy, dy2, ls, ls2}. In particular, Loughran and Santens \cite{ls} formulated a general conjecture for the leading constant in Malle's conjecture. The radical of the discriminant treated in Theorem~\ref{radical} of this paper is an example of an orbifold anticanonical height on the classifying stack $BS_3$ in their framework \cite[Example~8.3]{ls}.

Understanding which statistical properties change and which are preserved under different choices of height is a fundamental problem in arithmetic statistics. Similar questions also arise in studying the distribution of arithmetic invariants of elliptic curves, such as their ranks and the sizes of their Selmer groups. For instance, Bhargava and Shankar \cite{bs} showed that when elliptic curves are ordered by the naive height, the average size of the $2$-Selmer group is $3$, and Shankar and Taniguchi \cite{stani} subsequently obtained a secondary term for the sum of these sizes. More recently, Janbazi \cite{janbazi} showed that even when elliptic curves are ordered by the maximum of the absolute values of the coefficients of their defining equations, the $\limsup$ of the average size of the $2$-Selmer group is at most $3$.

\subsection*{Overview of the proof}
To prove Theorem~\ref{maintheorem}, we use Dirichlet's hyperbola method to combine two counts of cubic fields, one with $\rk{F}$ fixed and the other with $\rk{D}$ fixed. For $\beta \neq 1$, the count with fixed $\rk{F}$ gives rise to the $X$ and $X^{5/6}$ terms, while the count with fixed $\rk{D}$ gives rise to the $X^{1/ \beta}$ term. At $\beta = 1$, the
leading terms of the two counts together yield the $X \log X$ and $X$ terms.

The key to improving the error estimate is to apply the asymptotic formula for one count to the part treated as an error term in the other. For a fixed $\rk{F}$, as in \cite{st}, we use the uniform estimates of Bhargava, Taniguchi, and Thorne \cite{btt} (Theorem~\ref{btta}). On the other hand, for a fixed $\rk{D}$, our starting point is the expression of the associated Dirichlet series as a finite sum of Euler products, established by Cohen and Thorne \cite{ct14} and generalized to include local conditions in \cite{st}. We factor each Euler product as a degree-two $L$-function times a Dirichlet series that converges absolutely for $\Re \left( s \right) > \frac{1}{2}$. We apply the hyperbola method again, this time to the convolution of their coefficients. We use the uniform estimates of Lowry-Duda, Taniguchi, and Thorne \cite{ldtt} for partial sums of the coefficients of the $L$-function, together with the absolute convergence of the remaining series. This lowers the exponent of $Z$ in the error term for the count with $\rk{F} < Z$ from $\frac{2}{3} + \varepsilon$ to $\frac{1}{2} + \varepsilon$ (Theorem~\ref{sbtt}). We use Theorem~\ref{nyz} to estimate the contribution of the rectangle $\left| \rk{D} \right| < U$, $\rk{F} < V$ common to the two counts. Guided by the error estimates in Theorems~\ref{btta} and~\ref{sbtt}, we choose the upper right corner $\left( U, V \right)$ of this rectangle on the curve $UV^\beta = X$. This yields the error bound in Theorem~\ref{maintheorem}.

Theorem~\ref{averd} estimates the average of the leading coefficient $r \left( \sigma , d \right)$ in Theorem~\ref{sbtt} over fundamental discriminants $d \neq -3$. Shankar and Thorne \cite{st} estimated this average indirectly by comparing two asymptotic formulas for $N \left( \sigma; Y, Z \right)$. We estimate the average directly by expressing $r \left( \sigma , d \right)$ in terms of real character sums and applying Heath-Brown's mean value estimate \cite{hb} and the P\'olya--Vinogradov inequality. The resulting uniform bound improves the error term in Theorem~\ref{nyz} and yields a meromorphic continuation of $L_3 \left( \sigma, s \right)$ to $\Re \left( s \right) > \frac{2}{3}$.

\subsection*{Organization of the paper}
In Section~\ref{sec2}, we give the necessary preliminaries and study the count of cubic fields with a fixed $\rk{F}$. In Section~\ref{fixresolv}, we obtain an improved asymptotic formula for counting cubic fields with a fixed quadratic resolvent, and in Section~\ref{secrave}, we estimate the average of its main term coefficient over fundamental discriminants. In Section~\ref{ponyz}, we prove Theorem~\ref{nyz}, and in Section~\ref{pomt}, we establish Theorem~\ref{maintheorem} and Proposition~\ref{coeffsigma}. Finally, as applications of Theorem~\ref{maintheorem}, in Sections~\ref{pos3sextic} and \ref{poradical} we prove theorems generalizing Theorems~\ref{s3sextic} and~\ref{radical}, respectively, to include local conditions.

\subsection*{Acknowledgements}
The author would like to express his sincere gratitude to his supervisor, Prof. Takashi Taniguchi, for his constant guidance and many valuable suggestions. This work was supported by JST~SPRING, Grant Number JPMJSP2148, and by the Research Institute for Mathematical Sciences, an International Joint Usage/Research Center located in Kyoto University. 

\subsection*{Note on AI assistance}
During the preparation of this manuscript, the author used Google Gemini to assist with English translation, language editing, and checking routine details of the exposition. All mathematical results and proofs were independently verified by the author, who takes full responsibility for the content of this paper.

\section{Preliminaries}\label{sec2}
In this section, we gather several auxiliary estimates for cubic fields which are required for the proof of our main theorem. Before proceeding to these results, we first define the quadratic resolvent algebra and the invariants $\rkp{D}$ and $\rkp{F}$ for a cubic \'{e}tale algebra $K_p$ over $\Q_p$. 

For a prime $p$ and a cubic \'{e}tale algebra $K_p$ over $\Q_p$, the natural action of the absolute Galois group $\Gal \left( \overline{\Q_p} / \Q_p \right)$ on the three element set $\Hom_{\Q_p} \left( K_p , \overline{\Q_p} \right)$ induces a continuous homomorphism
\begin{equation*}
    \rho_{K_p} \colon \Gal \left( \overline{\Q_p} / \Q_p \right) \longrightarrow \Sym \left( \Hom_{\Q_p} \left( K_p , \overline{\Q_p} \right) \right).
\end{equation*}
Let $N \coloneqq \Ker \rho_{K_p}$ and $H \coloneqq \Ker \left( \sgn \circ \rho_{K_p} \right)$, where $\sgn$ denotes the sign homomorphism on $\Sym \left( \Hom_{\Q_p} \left( K_p , \overline{\Q_p} \right) \right)$. Then $N$ is a normal subgroup of $H$ of index $1$ or $3$, and thus $\overline{\Q_p}^N / \overline{\Q_p}^H$ is an abelian extension of degree $1$ or $3$. Moreover, the quadratic \'{e}tale algebra over $\Q_p$ corresponding to the action of $\Gal \left( \overline{\Q_p} / \Q_p \right)$ on $\left\{ \pm 1 \right\}$ via $\sgn \circ \rho_{K_p}$ is called the \textit{quadratic resolvent algebra} of $K$; it is $\overline{\Q_p}^H$ if $\sgn \circ \rho_{K_p}$ is surjective, and $\Q_p \times \Q_p$ if $\sgn \circ \rho_{K_p}$ is trivial. 

We define $\rkp{D}$ to be the discriminant $\disc \left( \overline{\Q_p}^H \right)$. Furthermore, the conductor ideal of $\overline{\Q_p}^N / \overline{\Q_p}^H$ is generated by an element of $\Z_p$, and we define $\rkp{F}$ to be such a generator. Here, $\rkp{D}$ and $\rkp{F}$ are elements of $\Z_p \setminus \left\{ 0 \right\}$ determined up to $\left( \Z_p^\times \right)^2$ and $\Z_p^\times$, respectively. By the conductor-discriminant formula, we have the relation $\disc \left( K_p \right) = \rkp{D} \rkp{F}^2$. For a cubic field $K$, these global and local invariants satisfy $\mathrm{D} \left( K \otimes_\Q \Q_p \right) \in \rk{D} \left( \Z_p^\times \right)^2$
and $\mathrm{F} \left( K \otimes_\Q \Q_p \right) \in \rk{F} \Z_p^\times$; in particular, we have $v_p \left( \rk{D} \right) = v_p \left( \mathrm{D} \left( K \otimes_\Q \Q_p \right) \right)$ and $v_p \left( \rk{F} \right) = v_p \left( \mathrm{F} \left( K \otimes_\Q \Q_p \right) \right)$.

We now organize the local conditions and give the explicit description of the classification for $p=2$ and $3$ mentioned in Section~\ref{sec1}. Recall from Section~\ref{sec1} that there are five cubic splitting types of cubic \'{e}tale algebras over $\Q_p$: totally split $(111)$, partially split $(21)$, inert $(3)$, partially ramified $(1^2 1)$, and totally ramified $(1^3)$. Although these symbols omit the prime $p$, the underlying base field $\Q_p$ is always clear from the context. To obtain the finer classification, we further classify cubic \'{e}tale algebras $K_p$ over $\Q_p$ by the splitting type of the quadratic resolvent algebra of $K_p$, $v_p \left( \rkp{D} \right)$, and $v_p \left( \rkp{F} \right)$ in addition to the cubic splitting type of $K_p$. 

For $p \ge 5$, the cubic splitting type uniquely determines these three additional conditions (so that specifying a single cubic splitting type is equivalent to specifying all four of these conditions) as follows:
\begin{itemize}
    \item \makebox[1cm][l]{$(111)$ \hfill :} $v_p \left( \rkp{D} \right) = v_p \left( \rkp{F} \right) = 0$. The quadratic resolvent algebra is split. 
    \item \makebox[1cm][l]{$(21)$ \hfill :} $v_p \left( \rkp{D} \right) = v_p \left( \rkp{F} \right) = 0$. The quadratic resolvent algebra is inert. 
    \item \makebox[1cm][l]{$(3)$ \hfill :} $v_p \left( \rkp{D} \right) = v_p \left( \rkp{F} \right) = 0$. The quadratic resolvent algebra is split. 
    \item \makebox[1cm][l]{$(1^2 1)$ \hfill :} $v_p \left( \rkp{D} \right) = 1$ and $v_p \left( \rkp{F} \right) = 0$. The quadratic resolvent algebra is ramified. 
    \item \makebox[1cm][l]{$(1^3)$ \hfill :} \parbox[t]{\linewidth-1.2cm}{$v_p \left( \rkp{D} \right) = 0$ and $v_p \left( \rkp{F} \right) = 1$. The quadratic resolvent algebra is split if $p \equiv 1 \pmod{3}$, and inert if $p \equiv 2 \pmod{3}$. }
\end{itemize}

For $p =2$, the cubic splitting types $(111)$, $(21)$, $(3)$, and $(1^3)$ uniquely determine $v_p \left( \rkp{D} \right)$, $v_p \left( \rkp{F} \right)$, and the splitting type of the quadratic resolvent algebra, which are identical to those given in the $p \ge 5$ case. The partially ramified type $(1^2 1)$ also uniquely determines $v_2 \left( \mathrm{F} \left( K_2 \right) \right) =0$ and that the splitting type of the quadratic resolvent algebra is ramified, but $v_2 \left( \mathrm{D} \left( K_2 \right) \right)$ can take the values $2$ or $3$. Therefore, we define $(1^2 1)_2$ and $(1^2 1)_3$ as the sets of partially ramified cubic \'{e}tale algebras $K_2$ over $\Q_2$ satisfying $v_2 \left( \mathrm{D} \left( K_2 \right) \right) = 2$ and $v_2 \left( \mathrm{D} \left( K_2 \right) \right) =3$, respectively. 

For $p=3$, the cubic splitting types $(111)$, $(21)$, $(3)$, and $(1^2 1)$ uniquely determine $v_p \left( \rkp{D} \right)$, $v_p \left( \rkp{F} \right)$, and the splitting type of the quadratic resolvent algebra, which are identical to those given in the $p \ge 5$ case. However, for the totally ramified type $(1^3)$, the pair $\left( v_3 \left( \mathrm{D} \left( K_3 \right) \right) , v_3 \left( \mathrm{F} \left( K_3 \right) \right) \right)$ can take the values $\left( 1,1 \right)$, $\left( 0,2 \right)$, or $\left( 1,2 \right)$, corresponding to $v_3 \left( \disc \left( K_3 \right) \right) = 3$, $4$, and $5$, respectively. For cubic \'{e}tale algebras with $\left( v_3 \left( \mathrm{D} \left( K_3 \right) \right) , v_3 \left( \mathrm{F} \left( K_3 \right) \right) \right)$ equal to $\left( 1,1 \right)$ or $\left( 1,2 \right)$, the quadratic resolvent algebra is ramified. In contrast, for $K_3$ with $\left( v_3 \left( \mathrm{D} \left( K_3 \right) \right) , v_3 \left( \mathrm{F} \left( K_3 \right) \right) \right) = \left( 0,2 \right)$, the quadratic resolvent algebra can be either split or inert. We denote by $( 1^3 )_3$ and $( 1^3 )_5$ the sets of totally ramified cubic \'{e}tale algebras over $\Q_3$ with $\left( v_3 \left( \mathrm{D} \left( K_3 \right) \right) , v_3 \left( \mathrm{F} \left( K_3 \right) \right) \right)$ equal to $\left( 1,1 \right)$ and $\left( 1,2 \right)$, respectively. Furthermore, we denote by $( 1^3 )_{4+}$ and $( 1^3 )_{4-}$ the sets of totally ramified cubic \'{e}tale algebras with $\left( v_3 \left( \mathrm{D} \left( K_3 \right) \right) , v_3 \left( \mathrm{F} \left( K_3 \right) \right) \right) = \left( 0,2 \right)$ such that the quadratic resolvent algebra is split or inert, respectively. 

In what follows, for each prime $p$, we refer to each of these specific subsets of $\mathscr{A}_p$ representing the possibly refined splitting types as a \textit{basic local condition at $p$}. We denote the set of all basic local conditions at $p$ by $\BLC_p$. Explicitly, $\BLC_p$ is given by
\begin{equation*}
    \BLC_p =
    \begin{dcases}
        \left\{ (111) , (21) , (3) , (1^2 1)_2 , (1^2 1)_3 , (1^3) \right\} &\text{if}~p=2,\\
        \left\{ (111) , (21) , (3) , (1^2 1) , (1^3)_3 , (1^3)_{4+} , (1^3)_{4-} , (1^3)_5 \right\} &\text{if}~p=3,\\
        \left\{ (111) , (21) , (3) , (1^2 1) , (1^3) \right\} &\text{if}~p \ge 5. 
    \end{dcases}
\end{equation*}
Using this notation, the conditions for $p=2$ and $3$ in the definition of a pure collection simply state that $\sigma_p$ is a disjoint union of basic local conditions at $p$. In the remainder of this paper, $\sigma$ always denotes a pure collection, and we set $P_\sigma \coloneqq u_\sigma r_\sigma t_\sigma$, which is the product of primes $p \ge 5$ with $\sigma_p \neq \mathscr{A}_p$. 

For later convenience, for each prime $p$, we classify the cubic \'{e}tale algebras over $\Q_p$ by the values $v_p \left( \rkp{D} \right)$ and $v_p \left( \rkp{F} \right)$. We define the set of all possible pairs of these valuations as
\begin{equation*}
    \mathcal{E}_p \coloneqq
    \left\{ \left( v_p \left( \mathrm{D} \left( K_p \right) \right) , v_p \left( \mathrm{F} \left( K_p \right) \right) \right) ~\middle\vert~  K_p \in \mathscr{A}_p \right\}. 
\end{equation*}
From the discussion above, the set $\mathcal{E}_p$ is explicitly given by
\begin{equation*}
    \mathcal{E}_p =
    \begin{dcases}
        \left\{ \left( 0,0 \right) , \left( 2,0 \right) , \left( 3,0 \right) , \left( 0,1 \right) \right\} &\text{if}~p=2,\\
        \left\{ \left( 0,0 \right) , \left( 1,0 \right) , \left( 1,1 \right) , \left( 0,2 \right) , \left( 1,2 \right) \right\} &\text{if}~p=3,\\
        \left\{ \left( 0,0 \right) , \left( 1,0 \right) , \left( 0,1 \right) \right\} &\text{if}~p \ge 5. 
    \end{dcases}
\end{equation*}
For each $a = \left( a_1 , a_2 \right) \in \mathcal{E}_p$, we let $\mathscr{A}_p \left( a \right) = \mathscr{A}_p \left( a_1 , a_2 \right)$ denote the set of cubic \'{e}tale algebras $K_p$ over $\Q_p$ satisfying $v_p \left( \rkp{D} \right) = a_1$ and $v_p \left( \rkp{F} \right) = a_2$. 

Furthermore, we define the specific collections of local conditions $\mathscr{A}^+$, $\mathscr{A}^-$, and $\mathscr{A}$ corresponding to the cases where no restrictions are imposed at finite primes. Explicitly, in these collections, the condition at each finite prime is given by $\mathscr{A}_p$, and the condition at the infinite place is given by the sets $\left\{ \R^3 \right\}$, $\left\{ \R \times \C \right\}$, and $\left\{ \R^3 , \R \times \C \right\}$, respectively. 

We call a positive integer \textit{$3$-admissible} if it is squarefree away from $3$ and not divisible by $27$; recall that $\rk{F}$ is always a $3$-admissible positive integer. For a fundamental discriminant $d$ and a $3$-admissible positive integer $f$, we define
\begin{equation*}
    N^f_d \left( \sigma \right) \coloneqq
    \# \left\{ K \in \sigma ~\middle\vert~ \rk{D} = d , \rk{F} = f \right\},
\end{equation*}
which is exactly the number of $K \in \sigma$ with $\disc \left( K \right) = df^2$. By convention, we consider $1$ to be a fundamental discriminant. 

We begin with the counting results for cubic fields $K$ with a fixed $\rk{F}$. 

\begin{thm}[\mbox{\cite[Theorems~1.3 and~1.4]{btt}}]\label{btta}
    For $Y > 0$, we have
    \begin{equation*}
        \Nfixf{Y}
        = C_1 \left( \sigma , f \right) Y + C_2 \left( \sigma , f \right) Y^{5/6}
        + E^f \left( \sigma , Y \right)
    \end{equation*}
    where for any $Y , Z \ge 1$ and any $Y_f$ with $0 < Y_f \le Y$, 
    \begin{equation*}
        \sum_{\substack{f \colon 3\textnormal{-adm.} \\ f< Z}} \left| E^f \left( \sigma, Y_f \right) \right|
        \ll_\varepsilon Y^{2/3 + \varepsilon} Z^{4/3 + \varepsilon} u_\sigma^{2/3} r_\sigma^{2/3}.
    \end{equation*}
\end{thm}
Here, $C_1 \left( \sigma , f \right)$ and $C_2 \left( \sigma , f \right)$ are the coefficients explicitly given in \cite[p.~779]{st}. We remark that although the local conditions $\sigma_2$ and $\sigma_3$ may be more refined than the cubic splitting types, their effect on the error bounds in \cite{btt} is bounded by an absolute constant. Following \cite{st}, we introduce the Dirichlet series:
\begin{equation*}
    L_1 \left( \sigma , s \right) \coloneqq \sum_{f \colon 3\text{-adm.}} \frac{C_1 \left( \sigma , f \right)}{f^s}
    ~~,~~
    L_2 \left( \sigma , s \right) \coloneqq \sum_{f \colon 3\text{-adm.}} \frac{C_2 \left( \sigma , f \right)}{f^s}.
\end{equation*}
By \cite[Proposition~9]{st}, they admit the following Euler product representations:
\begin{align}
    L_1 \left( \sigma , s \right)
    &= c_\infty \left( \sigma_\infty \right)
    \prod_p c_p \left( \sigma_p , s \right) \left( 1- \frac{1}{p} \right),\label{l1euler}\\
    L_2 \left( \sigma , s \right)
    &= \frac{4 \zeta \left( 1/3 \right)}{5 \Gamma \left( 2/3 \right)^3 \zeta \left( 5/3 \right)} \cdot k_\infty \left( \sigma_\infty \right) \prod_p k_p \left( \sigma_p , s \right),\label{l2euler}
\end{align}
where
\begin{align*}
    c_\infty \left( \sigma_\infty \right)
    &\coloneqq
    \frac{1}{2} \left( \sum_{K_\infty \in \sigma_\infty } \frac{1}{\left| \aut \left( K_\infty \right) \right|} \right)
    =
    \begin{dcases}
        \frac{1}{12} &\text{if}~ \sigma_\infty = \left\{ \R^3 \right\},\\
        \frac{1}{4} &\text{if}~ \sigma_\infty = \left\{ \R \times \C \right\},\\
        \frac{1}{3} &\text{if}~ \sigma_\infty = \left\{ \R^3 , \R \times \C \right\},
    \end{dcases}\\
    k_\infty \left( \sigma_\infty \right)
    &\coloneqq
    \begin{dcases}
        1 &\text{if}~ \sigma_\infty = \left\{ \R^3 \right\},\\
        \sqrt{3} &\text{if}~ \sigma_\infty = \left\{ \R \times \C \right\},\\
        1+ \sqrt{3} &\text{if}~ \sigma_\infty = \left\{ \R^3 , \R \times \C \right\},
    \end{dcases}
    \\
    c_p \left( \sigma_p , s \right)
    &\coloneqq \sum_{\left( a_1 , a_2 \right) \in \mathcal{E}_p} p^{-a_2 \left( s-2 \right)}
    \mathcal{C}_p \left( \sigma_p \cap \mathscr{A}_p \left( a_1 , a_2 \right) \right),\\
    k_p \left( \sigma_p , s \right)
    &\coloneqq
    \sum_{\left( a_1 , a_2 \right) \in \mathcal{E}_p}
    p^{-a_2 \left( s- 5/3 \right)} \mathcal{K}_p \left( \sigma_p \cap \mathscr{A}_p \left( a_1 , a_2 \right) \right).
\end{align*}
Regarding the terms $\mathcal{C}_p \left( \sigma_p \cap \mathscr{A}_p \left( a_1 , a_2 \right) \right)$ and $\mathcal{K}_p \left( \sigma_p \cap \mathscr{A}_p \left( a_1 , a_2 \right) \right)$ in the above formulas, they are additive with respect to disjoint unions, and thus their values can be computed from the values for each basic local condition, which are summarized in Table~\ref{ck} based on \cite[Table~1]{btt}. In this table, we provide the values for each basic local condition $\ell_p$, allowing for the calculation of the specific local conditions considered in this paper. For convenience, we also indicate the corresponding pair $a \in \mathcal{E}_p$ such that $\ell_p \subseteq \mathscr{A}_p \left( a \right)$. In particular, when $\sigma_p = \mathscr{A}_p$, it follows directly from the definitions above and Table~\ref{ck} that
\begin{align*}
    c_p \left( \mathscr{A}_p , s \right) &= 
    \begin{dcases}
        1 + \frac{1}{p} + \frac{1}{p^s} & \mathrm{if}~ p \neq 3, \\
        \frac{4}{3} + \frac{2}{3^{s+1}} + \frac{1}{3^{2s-1}} & \mathrm{if}~ p = 3,
    \end{dcases}
    \\
    k_p \left( \mathscr{A}_p , s \right) &= 
    \begin{dcases}
        \frac{1- p^{-2/3}}{\left( 1- p^{-5/3} \right) \left( 1+ p^{-1} \right)}
        \left( 1+ \frac{1}{p^{2/3}} + \frac{1}{p} + \frac{1}{p^{4/3}}
        + \frac{1}{p^{s+1/3}} \right)
        & \mathrm{if}~ p \neq 3, \\
        \frac{3}{4} \cdot \frac{1- 3^{-2/3}}{1- 3^{-5/3}}
        \left( \frac{4}{3} + \frac{1}{3^{2/3}} + \frac{1}{3^{4/3}}
        + \frac{2}{3^{s+ 4/3}} + \frac{1}{3^{2s - 1/3}}\right)
        & \mathrm{if}~ p = 3.
    \end{dcases}
\end{align*}

\begin{table}[p]
    \centering
    \caption{Values of $\mathcal{C}_p$ and $\mathcal{K}_p$}
    \label{ck}

    {\bfseries (a) Case $p = 2$} \\ [0.5em]
    \begin{NiceTabular}{c|c||c|c}[cell-space-limits=3pt]
         $\ell_2 \in \BLC_2$ & $a \in \mathcal{E}_2$ & $\mathcal{C}_2 \left( \ell_2 \right)$
         & $\mathcal{K}_2 \left( \ell_2 \right)$\\
         \hline\hline
         $(111)$ & \Block{3-1}{$\left( 0,0 \right)$} & $\frac{1}{6}$
         & $\frac{\left( 1+ 2^{-1/3} \right)^3}{6} \cdot \frac{1- 2^{-1/3}}{\left( 1- 2^{-5/3} \right) \left( 1+ 2^{-1} \right)}$
         \\
         \Hline
         $(21)$ & & $\frac{1}{2}$
         & $\frac{\left( 1+ 2^{-1/3} \right) \left( 1+ 2^{-2/3} \right)}{2} \cdot \frac{1- 2^{-1/3}}{\left( 1- 2^{-5/3} \right) \left( 1+ 2^{-1} \right)}$
         \\
         \Hline
         $(3)$ & & $\frac{1}{3}$
         & $\frac{1+ 2^{-1}}{3} \cdot \frac{1- 2^{-1/3}}{\left( 1- 2^{-5/3} \right) \left( 1+ 2^{-1} \right)}$
         \\
         \Hline
         $(1^21)_2$ & $\left( 2,0 \right)$ & $\frac{1}{2} \cdot \frac{1}{2}$
         & $\frac{\left( 1+ 2^{-1/3} \right)^2}{2} \cdot \frac{1- 2^{-1/3}}{\left( 1- 2^{-5/3} \right) \left( 1+ 2^{-1} \right)} \cdot \frac{1}{2}$
         \\
         \Hline
         $(1^21)_3$ & $\left( 3,0 \right)$ & $\frac{1}{2} \cdot \frac{1}{2}$
         & $\frac{\left( 1+ 2^{-1/3} \right)^2}{2} \cdot \frac{1- 2^{-1/3}}{\left( 1- 2^{-5/3} \right) \left( 1+ 2^{-1} \right)} \cdot \frac{1}{2}$
         \\
         \Hline
         $(1^3)$ &  $\left( 0,1 \right)$ & $\frac{1}{2^2}$
         & $\frac{1+ 2^{-1/3}}{2^2} \cdot \frac{1- 2^{-1/3}}{\left( 1- 2^{-5/3} \right) \left( 1+ 2^{-1} \right)}$
    \end{NiceTabular}

    \vspace{1.9em}

    {\bfseries (b) Case $p = 3$} \\ [0.5em]
    \begin{NiceTabular}{c|c||c|c}[cell-space-limits=3pt]
         $\ell_3 \in \BLC_3$ & $a \in \mathcal{E}_3$ & $\mathcal{C}_3 \left( \ell_3 \right)$
         & $\mathcal{K}_3 \left( \ell_3 \right)$\\
         \hline\hline
         $(111)$ & \Block{3-1}{$\left( 0,0 \right)$} & $\frac{1}{6}$
         & $\frac{\left( 1+ 3^{-1/3} \right)^3}{6} \cdot \frac{1- 3^{-1/3}}{\left( 1- 3^{-5/3} \right) \left( 1+ 3^{-1} \right)}$
         \\
         \Hline
         $(21)$ &  & $\frac{1}{2}$
         & $\frac{\left( 1+ 3^{-1/3} \right) \left( 1+ 3^{-2/3} \right)}{2} \cdot \frac{1- 3^{-1/3}}{\left( 1- 3^{-5/3} \right) \left( 1+ 3^{-1} \right)}$
         \\
         \Hline
         $(3)$ &  & $\frac{1}{3}$
         & $\frac{1+ 3^{-1}}{3} \cdot \frac{1- 3^{-1/3}}{\left( 1- 3^{-5/3} \right) \left( 1+ 3^{-1} \right)}$
         \\
         \Hline
         $(1^21)$ & $\left( 1,0 \right)$ & $\frac{1}{3}$
         & $\frac{\left( 1+ 3^{-1/3} \right)^2}{3} \cdot \frac{1- 3^{-1/3}}{\left( 1- 3^{-5/3} \right) \left( 1+ 3^{-1} \right)}$
         \\
         \Hline
         $(1^3)_3$ & $\left( 1,1 \right)$ & $\frac{1}{3^2} \cdot \frac{2}{3}$
         & $\frac{1+ 3^{-1/3}}{3^2} \cdot \frac{1- 3^{-1/3}}{\left( 1- 3^{-5/3} \right) \left( 1+ 3^{-1} \right)} \cdot \frac{2}{3}$
         \\
         \Hline
         $(1^3)_{4+}$ & \Block{2-1}{$\left( 0,2 \right)$} & $\frac{1}{3^2} \cdot \frac{1}{9}$
         & $\frac{1+ 3^{-1/3}}{3^2} \cdot \frac{1- 3^{-1/3}}{\left( 1- 3^{-5/3} \right) \left( 1+ 3^{-1} \right)}  \cdot \frac{1}{9}$
         \\
         \Hline
         $(1^3)_{4-}$ &  & $\frac{1}{3^2} \cdot \frac{1}{9}$
         & $\frac{1+ 3^{-1/3}}{3^2} \cdot \frac{1- 3^{-1/3}}{\left( 1- 3^{-5/3} \right) \left( 1+ 3^{-1} \right)}  \cdot \frac{1}{9}$
         \\
         \Hline
         $(1^3)_5$ & $\left( 1,2 \right)$ & $\frac{1}{3^2} \cdot \frac{1}{9}$
         & $\frac{1+ 3^{-1/3}}{3^2} \cdot \frac{1- 3^{-1/3}}{\left( 1- 3^{-5/3} \right) \left( 1+ 3^{-1} \right)} \cdot \frac{1}{9}$
    \end{NiceTabular}
    
    \vspace{1.9em}

    {\bfseries (c) Case $p \ge 5$} \\ [0.5em]
    \begin{NiceTabular}{c|c||c|c}[cell-space-limits=3pt]
         $\ell_p \in \BLC_p$ & $a \in \mathcal{E}_p$ & $\mathcal{C}_p \left( \ell_p \right)$
         & $\mathcal{K}_p \left( \ell_p \right)$\\
         \hline\hline
         $(111)$ & \Block{3-1}{$\left( 0,0 \right)$} & $\frac{1}{6}$
         & $\frac{\left( 1+ p^{-1/3} \right)^3}{6} \cdot \frac{1- p^{-1/3}}{\left( 1- p^{-5/3} \right) \left( 1+ p^{-1} \right)}$
         \\
         \Hline
         $(21)$ & & $\frac{1}{2}$
         & $\frac{\left( 1+ p^{-1/3} \right) \left( 1+ p^{-2/3} \right)}{2} \cdot \frac{1- p^{-1/3}}{\left( 1- p^{-5/3} \right) \left( 1+ p^{-1} \right)}$
         \\
         \Hline
         $(3)$ & & $\frac{1}{3}$
         & $\frac{1+ p^{-1}}{3} \cdot \frac{1- p^{-1/3}}{\left( 1- p^{-5/3} \right) \left( 1+ p^{-1} \right)}$
         \\
         \Hline
         $(1^21)$ & $\left( 1,0 \right)$ & $\frac{1}{p}$
         & $\frac{\left( 1+ p^{-1/3} \right)^2}{p} \cdot \frac{1- p^{-1/3}}{\left( 1- p^{-5/3} \right) \left( 1+ p^{-1} \right)}$
         \\
         \Hline
         $(1^3)$ & $\left( 0,1 \right)$ & $\frac{1}{p^2}$
         & $\frac{1+ p^{-1/3}}{p^2} \cdot \frac{1- p^{-1/3}}{\left( 1- p^{-5/3} \right) \left( 1+ p^{-1} \right)}$
    \end{NiceTabular}
\end{table}
We see that $C_1 \left( \sigma , f \right) = C_2 \left( \sigma , f \right) = 0$ unless $t_\sigma \mid f$ and $\left( f , u_\sigma r_\sigma \right) = 1$, and $C_1 \left( \sigma , f \right) < r_\sigma^{-1}$ and $C_2 \left( \sigma , f \right) \ll_\varepsilon f^{-1/3} r_\sigma^{-1 + \varepsilon}$ when $t_\sigma \mid f$ and $\left( f , u_\sigma r_\sigma \right) = 1$. In particular, the Dirichlet series and the Euler products for $L_1 \left( \sigma , s \right)$ and $L_2 \left( \sigma , s \right)$ converge absolutely for $\Re \left( s \right) > 1$ and $\Re \left( s \right) > \frac{2}{3}$, respectively. Furthermore, from the bound for $C_2 \left( \sigma , f \right)$ above, we immediately obtain
\begin{equation}\label{c_2ave}
    \sum_{\substack{f \colon 3\text{-adm.} \\ f < Z}} C_2 \left( \sigma , f \right)
    \ll_\varepsilon \sum_{\substack{f \colon 3\text{-adm.} \\ f < Z \\ t_\sigma \mid f}} f^{-1/3} r_\sigma^{-1 + \varepsilon}
    \ll Z^{2/3} r_\sigma^{-1 + \varepsilon} t_\sigma^{-1}.
\end{equation}
For $C_1 \left( \sigma , f \right)$, the following proposition provides an asymptotic formula for its average. 

\begin{prop}\label{c1}
    For $Z \ge 1$, we have
    \begin{equation*}
        \sum_{\substack{f \colon 3\text{-adm.} \\ f<Z}} C_1 \left( \sigma , f \right)
        = A \left( \sigma \right) Z + E_\mathrm{F} \left( \sigma , Z \right),
    \end{equation*}
    where 
    \begin{equation}\label{adef}
        A \left( \sigma \right)
        = c_\infty \left( \sigma_\infty \right)
        \prod_p c_p \left( \sigma_p , 1 \right)
        \left( 1- \frac{1}{p} \right)^2
    \end{equation}
    and $E_\mathrm{F} \left( \sigma , Z \right) \ll_{\varepsilon} Z^{1/2 + \varepsilon} u_\sigma^\varepsilon r_\sigma^{-1+ \varepsilon} t_\sigma^{- 1/2}$. 
\end{prop}

\begin{proof}
    The function $\xi_\sigma \left( s \right) \coloneqq L_1 \left( \sigma , s \right) \zeta \left( s \right)^{-1}$ has the following Euler product representation, which converges absolutely for $\Re \left( s \right) > \frac{1}{2}$: 
    \begin{align*}
        \xi_\sigma \left( s \right)
        &= c_\infty \left( \sigma_\infty \right)
        \prod_p c_p \left( \sigma_p , s \right) \left( 1- \frac{1}{p} \right) \left( 1 - \frac{1}{p^s} \right)\\
        &= \frac{c_\infty \left( \sigma_\infty \right)}{\zeta \left( 2 \right)}
        \prod_p \frac{p c_p \left( \sigma_p , s \right)}{p+1} \left( 1 - \frac{1}{p^s} \right)\\
        &= \frac{c_\infty \left( \sigma_\infty \right)}{\zeta \left( 2 \right)}
        \prod_{p \mid 6 P_\sigma} \frac{p c_p \left( \sigma_p , s \right)}{p+1} \left( 1 - \frac{1}{p^s} \right)
        \prod_{p \nmid 6 P_\sigma} \left( 1 - \frac{1}{p+1} \cdot \frac{1}{p^s} - \frac{p}{p+1} \cdot \frac{1}{p^{2s}} \right). 
    \end{align*}
    Furthermore, its corresponding Dirichlet series also converges absolutely in the half-plane $\Re \left( s \right) > \frac{1}{2}$. Let $a_\sigma \left( n \right)$ denote the Dirichlet coefficients of $\xi_\sigma \left( s \right)$, that is,
    \begin{equation*}
        \xi_\sigma \left( s \right) = \sum_{n \ge 1} \frac{a_\sigma \left( n \right)}{n^s}.
    \end{equation*}
    We define $\Xi_\sigma \left( s \right)$ and $\Xi \left( s \right)$ as follows:
    \begin{align*}
        \Xi_\sigma \left( s \right) &\coloneqq \sum_{n \ge 1} \frac{\left| a_\sigma \left( n \right) \right|}{n^s},\\
        \Xi \left( s \right) &\coloneqq \prod_{p} \left( 1 + \frac{1}{p+1} \cdot \frac{1}{p^s} + \frac{p}{p+1} \cdot \frac{1}{p^{2s}} \right).
    \end{align*}
    By comparing the local factors, for any fixed $\frac{1}{2} < \tau < 1$, we have
    \begin{align*}
        \Xi_\sigma \left( \tau \right) = \Xi \left( \tau \right) \cdot\frac{\Xi_\sigma \left( \tau \right)}{\Xi \left( \tau \right)} 
        &\ll \prod_{p \mid u_\sigma} \frac{p}{p+1} \left( 1 + \frac{1}{p^\tau} \right) \prod_{p \mid r_\sigma} \frac{1}{p+1} \left( 1 + \frac{1}{p^\tau} \right) \prod_{p \mid t_\sigma} \frac{p^{1-\tau}}{p+1} \left( 1 + \frac{1}{p^\tau} \right)\\
        &\ll_{\tau , \varepsilon} u_\sigma^\varepsilon r_\sigma^{-1+ \varepsilon} t_\sigma^{- \tau + \varepsilon},
    \end{align*}
    which yields the following estimates:
    \begin{align*}
        \sum_{n < X} \left| a_\sigma \left( n \right) \right| &\le
        X^{1/2 + \varepsilon} \sum_{n < X} \frac{\left| a_\sigma \left( n \right) \right|}{n^{1/2 + \varepsilon}} \le X^{1/2 + \varepsilon} \Xi_\sigma \left( \frac{1}{2} + \varepsilon \right) \ll_\varepsilon X^{1/2 + \varepsilon} u_\sigma^\varepsilon r_\sigma^{-1+ \varepsilon} t_\sigma^{- 1/2 + \varepsilon},\\
        \sum_{n \ge X} \frac{\left| a_\sigma \left( n \right) \right|}{n} &\le
        X^{-1/2 + \varepsilon} \sum_{n \ge X} \frac{\left| a_\sigma \left( n \right) \right|}{n^{1/2 + \varepsilon}} \le X^{-1/2 + \varepsilon} \Xi_\sigma \left( \frac{1}{2} + \varepsilon \right) \ll_\varepsilon X^{-1/2 + \varepsilon} u_\sigma^\varepsilon r_\sigma^{-1+ \varepsilon} t_\sigma^{- 1/2 + \varepsilon}.
    \end{align*}
    Finally, since $L_1 \left( \sigma , s \right) = \xi_\sigma \left( s \right) \zeta \left( s \right)$, the coefficients satisfy
    \begin{equation*}
        C_1 \left( \sigma , f \right) = \sum_{mk = f} a_\sigma \left( m \right). 
    \end{equation*}
    Thus, we have
    \begin{align*}
        \sum_{\substack{f \colon 3\text{-adm.} \\ f<Z}} C_1 \left( \sigma , f \right)
        = \sum_{mk< Z} a_\sigma \left( m \right)
        &= \sum_{m < Z} a_\sigma \left( m \right) \sum_{k < Z/m} 1\\
        &= \sum_{m < Z} a_\sigma \left( m \right) \left( \frac{Z}{m} + O \left( 1 \right) \right)\\
        &= \xi_\sigma \left( 1 \right) Z + O \left( Z \sum_{m \ge Z} \frac{\left| a_\sigma \left( m \right) \right|}{m} + \sum_{m < Z} \left| a_\sigma \left( m \right) \right| \right)\\
        &= \xi_\sigma \left( 1 \right) Z + O_\varepsilon \left( Z^{1/2 + \varepsilon} u_\sigma^\varepsilon r_\sigma^{-1+ \varepsilon} t_\sigma^{- 1/2 + \varepsilon} \right).
    \end{align*}
    Note that $A \left( \sigma \right) = \xi_\sigma \left( 1 \right)$. If $t_\sigma \le Z$, then $t_\sigma^\varepsilon \le Z^\varepsilon$, which yields $E_\mathrm{F} \left( \sigma , Z \right) \ll_{\varepsilon} Z^{1/2 + \varepsilon} u_\sigma^\varepsilon r_\sigma^{-1+ \varepsilon} t_\sigma^{- 1/2}$. On the other hand, if $t_\sigma > Z$, then $C_1 \left( \sigma , f \right) = 0$ for all $f < Z$, and hence
    \begin{equation*}
        \left| E_\mathrm{F} \left( \sigma , Z \right) \right| = \xi_\sigma \left( 1 \right) Z = \xi_\mathscr{A} \left( 1 \right) \frac{\xi_\sigma \left( 1 \right)}{\xi_\mathscr{A} \left( 1 \right)} Z \ll Z r_\sigma^{-1} t_\sigma^{-1}
        \le Z^{1/2} r_\sigma^{-1} t_\sigma^{-1/2}
        \le Z^{1/2 + \varepsilon} r_\sigma^{-1} t_\sigma^{-1/2}. 
    \end{equation*}
    This completes the proof. 
\end{proof}

Finally, as an immediate consequence of Theorem~\ref{btta} and the bounds for $C_1 \left( \sigma , f \right)$ and $C_2 \left( \sigma , f \right)$ above, we obtain the following estimate by dyadic decomposition. 

\begin{cor}\label{Efsum}
    For any $r \in \R$, $Y \ge 1$, and $Z > 0$, we have
    \begin{equation*}
        \sum_{\substack{f \colon 3\textnormal{-adm.} \\ f< Z}} \left| E^f \left( \sigma, f^r Y \right) \right|
        \ll_{r, \varepsilon} Y^{2/3 + \varepsilon} \left( 1 + Z^{4/3 + 2r/3 +\varepsilon} \right) u_\sigma^{2/3} r_\sigma^{2/3}.
    \end{equation*}
\end{cor}

\begin{proof}
    We may assume $Z > 1$, as the sum is empty otherwise. First, for terms with $f^r Y < 1$, the counting function vanishes, so
    \begin{equation*}
        E^f \left( \sigma , f^r Y \right)
        = -C_1 \left( \sigma , f \right) f^r Y - C_2 \left( \sigma , f \right) \left( f^r Y \right)^{5/6}. 
    \end{equation*}
    Using $C_1 \left( \sigma , f \right) < r_\sigma^{-1}$ and $C_2 \left( \sigma , f \right) \ll_\varepsilon f^{-1/3} r_\sigma^{-1 + \varepsilon}$, together with $f^r Y < 1$, we have $E^f \left( \sigma , f^r Y \right) \ll_\varepsilon \left( f^r Y \right)^{2/3} r_\sigma^{-1 + \varepsilon}$. Hence, 
    \begin{align*}
        \sum_{\substack{f \colon 3\text{-adm.} \\ f< Z \\ f^r Y < 1}} \left| E^f \left( \sigma , f^r Y \right) \right|
        \ll
        \sum_{\substack{f \colon 3\text{-adm.} \\ f< Z \\ f^r Y < 1}} \left( f^r Y \right)^{2/3} r_\sigma^{-1 + \varepsilon}
        &\ll_{r, \varepsilon}
        Y^{2/3} \left( 1 + Z^{1 + 2r/3 + \varepsilon} \right) r_\sigma^{-1 + \varepsilon}\\
        &\le
        Y^{2/3} \left( 1 + Z^{4/3 + 2r/3 + \varepsilon} \right) u_\sigma^{2/3} r_\sigma^{2/3}. 
    \end{align*}
    For the remaining terms with $f^r Y \ge 1$, breaking the sum over $f$ into dyadic intervals $2^k \le f < 2^{k+1}$ and applying Theorem~\ref{btta} (noting that $f^r Y \le \max\left\{ 1, 2^r \right\} 2^{kr} Y$ and $2^{kr} Y \ge 1$ on each non-empty interval) yields 
    \begin{align*}
        \sum_{\substack{f \colon 3\text{-adm.} \\ f< Z}} \left| E^f \left( \sigma , f^r Y \right) \right|
        &\le \sum_{k \le \log_2 Z} \sum_{\substack{f \colon 3\text{-adm.} \\ 2^k \le f < 2^{k+1}}} \left| E^f \left( \sigma , f^r Y \right) \right| \\
        &\ll_{r, \varepsilon} \sum_{k \le \log_2 Z} \left( 2^{kr} Y \right)^{2/3 + \varepsilon} \left( 2^k \right)^{4/3 + \varepsilon} u_\sigma^{2/3} r_\sigma^{2/3} \\
        &\ll_{r,\varepsilon} Y^{2/3 + \varepsilon} u_\sigma^{2/3} r_\sigma^{2/3} \sum_{k \le \log_2 Z}  2^{k \left( 4/3 + 2r/3 +\varepsilon \right)}\\
        &\ll_{r, \varepsilon} Y^{2/3 + \varepsilon} \left( 1 + Z^{4/3 + 2r/3 +\varepsilon} \right) u_\sigma^{2/3} r_\sigma^{2/3}. 
    \end{align*}
    Combining the two parts completes the proof. 
\end{proof}

\section{Counting cubic fields with a fixed quadratic resolvent}\label{fixresolv}
In this section, we turn our attention to the counting results for cubic fields with a fixed quadratic resolvent field. The main objective of this section is to prove Theorem~\ref{sbtt} below, which improves the error term in the previously known asymptotic formula \cite[Theorem~13]{st}. This improvement plays a crucial role in obtaining the sharper error term in Theorem~\ref{maintheorem}. 

The following theorem provides our improved asymptotic formula for the counting results for cubic fields $K$ with a fixed $\rk{D}$. 

\begin{thm}\label{sbtt}
    For a fundamental discriminant $d$, there exist constants $r \left( \sigma , d \right)$ and $\kappa \left( \sigma \right)$ such that for $Z > 0$, 
    \begin{equation*}
        \Nfixd{Z}
        = 
        \begin{dcases}
            r \left( \sigma , -3 \right) Z \left( \log Z + \kappa \left( \sigma \right) \right) + E_d \left( \sigma , Z \right) &\text{if~} d = -3,\\
            r \left( \sigma , d \right) Z + E_d \left( \sigma , Z \right) &\text{if~} d \neq -3,
        \end{dcases}
    \end{equation*}
    where for any $r \in \R$, $Y>0$, and $Z \ge 1$,
    \begin{equation*}
        \sum_{\substack{d \colon \textnormal{fund.disc.}  \\ \left| d \right| < Y}} \left| E_d \left( \sigma , \left| d \right|^r Z \right) \right|
        \ll_{r , \varepsilon} \left( 1 + Y^{5/4 + r/2 + \varepsilon} \right) Z^{1/2 + \varepsilon} u_\sigma^{1/2} t_\sigma^{-1/2}. 
    \end{equation*}
\end{thm}
Here, $r \left( \sigma , d \right)$ and $\kappa \left( \sigma \right)$ are explicitly given later in this section (see \eqref{rsigd} and \eqref{kappa}).

To prove Theorem~\ref{sbtt}, we first establish the following bound for $E_d \left( \sigma , Z \right)$.

\begin{prop}\label{sbtteach}
    For a fundamental discriminant $d$ and $Z \ge 1$, we have
    \begin{equation*}
        E_d \left( \sigma , Z \right)
        \ll_\varepsilon
        \bigl( 1+ \# \mathscr{L}_3 \left( d , u_\sigma \right) \bigr) \left|d \right|^{1/4} Z^{1/2 + \varepsilon} u_\sigma^{1/2 + \varepsilon} t_\sigma^{-1/2},
    \end{equation*}
    where for a squarefree positive integer $u$, we define
    \begin{equation*}
        \mathscr{L}_3 \left( d , u \right)
        \coloneqq 
        \left\{ K \colon \textnormal{cubic field} ~\middle\vert~ \disc \left( K \right) = - \frac{k^2d}{3}, -3k^2d , -27k^2d \textnormal{ for some } k \mid u \right\}.
    \end{equation*}
    Moreover, if $\varepsilon< \frac{1}{2}$, then this bound holds for all $Z > 0$.
\end{prop}

Following \cite{st}, we consider the associated Dirichlet series:
\begin{equation*}
    \Phi_{\sigma , d} \left( s \right)
    \coloneqq c^{\textnormal{red}}_{\sigma, d} + \sum_{\substack{K \in \sigma \\ \rk{D} = d}} \frac{1}{{\rk{F}}^s},
\end{equation*}
where
\begin{equation*}
    c^{\textnormal{red}}_{\sigma , d}
        \coloneqq
        \begin{dcases}
            \frac{1}{2} & \mathrm{if}~ \Q \times \Q \left[ X \right]/ \left( X^2 - d \right) \textnormal{ satisfies } \sigma, \\
            0 & \mathrm{otherwise}.~
        \end{dcases}
\end{equation*}

To prove Proposition~\ref{sbtteach}, it is sufficient to establish the asymptotic formula for a collection of local conditions $\sigma$ satisfying the following assumption:
\begin{equation}\tag{$\ast$}\label{asum}
    \text{for each prime } p \mid P_\sigma \text{, } \sigma_p \text{ is one of } (111), (21), (1^2 1), \text{ or } (1^3).
\end{equation}
Indeed, for general $\sigma$, the counting function reduces to a linear combination of $\ll 5^{\omega \left( u_\sigma \right)} \ll_\varepsilon u_\sigma^\varepsilon$ cases satisfying \eqref{asum}. 

Under \eqref{asum}, we adapt the explicit formula from \cite[Theorem~11]{st} based on the approach outlined in \cite[Remark~12]{st}. Let $u'_\sigma$ be the product of primes $p \mid P_\sigma$ such that $\sigma_p = (111)$. Specifically, by applying these modifications and normalizing by the corresponding constant factor, we decompose $\Phi_{\sigma , d} \left( s \right)$ into a sum of Dirichlet series having explicit Euler products:
\begin{equation*}
    \Phi_{\sigma , d} \left( s \right) = f_{\sigma , d} \left( s \right)
    + \sum_{E \in  \mathscr{L}_3 \left( d , u'_\sigma \right)} f_{\sigma , E} \left( s \right).
\end{equation*}
Here, the terms $f_{\sigma , d} \left( s \right)$ and $f_{\sigma , E} \left( s \right)$ correspond to the first term and the summand of the second term in \cite[Theorem~11]{st}, respectively. We refer the reader to \cite{st} for the precise definitions of these series. Although we consider a broader class of local conditions at the prime $p=2$ and $3$ than those in \cite{st}, their explicit formula remains valid by making suitable modifications to the Euler product representations of $f_{\sigma , d} \left( s \right)$ and $f_{\sigma , E} \left( s \right)$. Specifically, if $\sigma_p$ contains no $K_p$ satisfying $\left( \rkp{D} / p \right) = \left( d/p \right)$ and $v_p \left( \mathrm{D} \left( K_p \right) \right) = v_p \left( d \right)$, then $\Phi_{\sigma , d} \left( s \right) = 0$. Otherwise, this specification simply removes the terms $p^{-as}$ from the $p$-th Euler factor for the values $a$ that $v_p \left( \mathrm{F} \left( K_p \right) \right)$ can no longer take. 

We first prepare some notation and auxiliary propositions. 
In what follows, we use $\diamond$ as a placeholder for either the fundamental discriminant $d$ or a cubic field $E \in \mathscr{L}_3 \left( d , u'_\sigma \right)$; for example, $f_{\sigma , \diamond}$ denotes either $f_{\sigma , d}$ or $f_{\sigma , E}$, and similarly for the other quantities. Let $\lambda_{\sigma , \diamond} \left( n \right)$ be the coefficients of the Dirichlet series for $f_{\sigma , \diamond} \left( s \right)$, so that
\begin{equation*}
    f_{\sigma , \diamond} \left( s \right) = \sum_{n \ge 1} \frac{\lambda_{\sigma , \diamond} \left( n \right)}{n^s}. 
\end{equation*}

To estimate the coefficients of $f_{\sigma , \diamond} \left( s \right)$, we compare this Dirichlet series with $L_\diamond \left( s \right)$, where $L_d \left( s \right)$ is the Dedekind zeta function of the quadratic field $\Q \left( \sqrt{-3d} \right)$ for $d \neq -3$, $L_{-3} \left( s \right) = {\zeta \left( s \right)}^2$, and for a cubic field $E \in \mathscr{L}_3 \left( d , u'_\sigma \right)$, $L_E \left( s \right)$ is the associated Artin $L$-function, which satisfies $\zeta_E \left( s \right) = \zeta \left( s \right) L_E \left( s \right)$. Precisely, we define the ratio as follows:
\begin{equation*}
    g_{\sigma , \diamond} \left( s \right) \coloneqq \frac{f_{\sigma , \diamond} \left( s \right)}{L_\diamond \left( s \right)}.
\end{equation*}
It is easy to obtain the necessary estimates regarding $g_{\sigma , \diamond} \left( s \right)$. $g_{\sigma , E} \left( s \right)$ has an Euler product representation that converges absolutely for $\Re \left( s \right) > \frac{1}{2}$. Furthermore, its corresponding Dirichlet series also converges absolutely in the half-plane $\Re \left( s \right) > \frac{1}{2}$. 

Let $\nu_{\sigma , \diamond} \left( n \right)$ denote the Dirichlet coefficients of $g_{\sigma , \diamond} \left( s \right)$; that is,
\begin{equation*}
    g_{\sigma , \diamond} \left( s \right) = \sum_{n \ge 1} \frac{\nu_{\sigma , \diamond} \left( n\right)}{n^s}.
\end{equation*}
To bound the sums involving $\nu_{\sigma , \diamond} \left( n \right)$, we define
\begin{equation*}
    \left| g_{\sigma , \diamond} \right| \left( s \right)
    \coloneqq
    \sum_{n \ge 1} \frac{\left| \nu_{\sigma , \diamond} \left( n \right) \right|}{n^s}.
\end{equation*}
Note that $\left| g_{\sigma , \diamond} \right| \left( s \right)$ vanishes if $r_\sigma \nmid d$. For $r_\sigma \mid d$, $\left| g_{\sigma , \diamond} \right| \left( s \right)$ clearly has a convergent Euler product for $\Re \left( s \right) > \frac{1}{2}$, and noting that its local factors are $\le 1 + 3 \cdot p^{-2s} + 2 \cdot p^{-3s}$ for $p \nmid 6d P_\sigma$, $\ll p^{- \Re \left( s \right)}$ for $p \mid t_\sigma$, and $\ll 1$ for other primes, we obtain the bound $\left| g_{\sigma , \diamond} \right| \left( \tau \right) \ll_{\tau , \varepsilon} \left| d \right|^{\varepsilon} u_\sigma^{\varepsilon} t_\sigma^{- \tau + \varepsilon}$ for any $\tau > \frac{1}{2}$. Hence, for $\tau \le \tau'$ and $\tau' > \frac{1}{2}$, we have
\begin{equation*}
    \sum_{k < X} \frac{\left| \nu_{\sigma , \diamond} \left( k \right) \right|}{k^{\tau}}
    \le X^{\tau' - \tau} \sum_{k < X} \frac{\left| \nu_{\sigma , \diamond} \left( k \right) \right|}{k^{\tau'}}
    \le X^{\tau' - \tau} \left| g_{\sigma , \diamond} \right| \left( \tau' \right)
    \ll_{\tau' , \varepsilon} \left| d \right|^{\varepsilon} X^{\tau' - \tau} u_\sigma^{\varepsilon} t_\sigma^{- \tau' + \varepsilon}.
\end{equation*}
Furthermore, for $\frac{1}{2} < \tau \le \tau'$, we obtain
\begin{equation*}
    \sum_{k \ge X} \frac{\left| \nu_{\sigma , \diamond} \left( k \right) \right|}{k^{\tau'}}
    \le X^{\tau - \tau'} \sum_{k \ge X} \frac{\left| \nu_{\sigma , \diamond} \left( k \right) \right|}{k^{\tau}}
    \le X^{\tau - \tau'} \left| g_{\sigma , \diamond} \right| \left( \tau \right)
    \ll_{\tau , \varepsilon} \left| d \right|^{\varepsilon} X^{\tau - \tau'} u_\sigma^{\varepsilon} t_\sigma^{- \tau + \varepsilon}.
\end{equation*}

We now turn to the coefficients of $L_\diamond \left( s \right)$. Let $\mu_\diamond \left( n \right)$ be the coefficients of the Dirichlet series for $L_\diamond \left( s \right)$, so that
\begin{equation*}
    L_\diamond \left( s \right) = \sum_{n \ge 1} \frac{\mu_\diamond \left( n \right)}{n^s}. 
\end{equation*}
In the following proposition, we establish uniform estimates for the averages of $\mu_\diamond \left( n \right)$. 

\begin{prop}\label{summu}
    For $X \ge 1$, we have
    \begin{equation*}
        \sum_{n < X} \mu_\diamond \left( n \right)
        = 
        \begin{dcases}
            R_d \left( X \right) + O_\varepsilon \left( \left| d \right|^{1/3} X^{1/3 + \varepsilon} \right) &\text{if}~ \diamond \text{ is } d,\\
            O_\varepsilon \left( \left| d \right|^{1/3} X^{1/3 + \varepsilon} u_\sigma^{2/3} \right)
            &\text{if}~\diamond \text{ is } E,
        \end{dcases}
    \end{equation*}
    where $R_{-3} \left( X \right) = X \left( \log X + 2 \gamma -1 \right)$ for $d = -3$ and $R_d \left( X \right) = \res_{s=1} \left( L_d \left( s \right) \right) X$ for $d \neq -3$. 
\end{prop}

\begin{proof}
    When $\diamond$ is $d$, the estimate immediately follows from \cite{voronoi} if $d = -3$ and from \cite[Theorem~3]{ldtt} if $d \neq -3$. When $\diamond$ is $E$, $L_E \left( s \right)$ satisfies the functional equation
    \begin{equation*}
        \Delta \left( s \right) L_E \left( s \right)
        = \Delta \left( 1-s \right) \widetilde{L_E} \left( 1-s \right)
    \end{equation*}
    with
    \begin{equation*}
        \Delta \left( s \right)
        = 
        \begin{dcases}
            {\Gamma \left( \frac{s}{2} \right)}^2 &\text{if}~ E \text{ is totally real},\\
            \Gamma \left( \frac{s}{2} \right) \Gamma \left( \frac{s+1}{2} \right) &\text{if}~ E \text{ is complex},
        \end{dcases}
    \end{equation*}
    and
    \begin{equation*}
        \widetilde{L_E} \left( s \right)
        = \left| \disc \left( E \right) \right|^{s-1/2} \pi^{1-2s} L_E \left( s \right)
        = \sum_{n \ge 1} \frac{\pi \mu_E \left( n \right)}{\left| \disc \left( E \right) \right|^{1/2}} \left( \frac{\pi^2n}{\left| \disc \left( E \right) \right|} \right)^{-s}.
    \end{equation*}
    The Artin $L$-function $L_E \left( s \right)$ is entire, and $\Delta \left( s \right) / \left( 1-s \right) \Delta \left( 1-s \right)$ has no pole in $\Re \left( s \right) \ge 1$. 
    We apply Theorem~5 in \cite{ldtt} with $\delta = 1, A=1, R_{\phi} \left( X \right) = 0$. 
    Since $\left| \mu_E \left( n \right) \right|$ can be uniformly bounded by the divisor function, we have
    \begin{equation*}
        \sum_{X \le n \le X + O \left( y \right)} \left| \mu_E \left( n \right) \right| \ll X^\varepsilon y
    \end{equation*}
    for $1 \le y \le X$, and we also have
    \begin{equation*}
        \sum_{n \le \pi^{-2} \left| \disc \left( E \right) \right| Z} \left| \frac{\pi \mu_E \left( n \right)}{{\left| \disc \left( E \right) \right|^{1/2}}} \right|
        \ll \left| \disc \left( E \right) \right|^{1/2} Z \log \left( \left| \disc \left( E \right) \right| Z \right)
        \ll_\varepsilon \left| d \right|^{1/2 + \varepsilon} Z^{1+ \varepsilon} u_\sigma^{1+ \varepsilon}.
    \end{equation*}
    Therefore, we may take
    \begin{equation*}
        B_\psi \left( Z \right) \ll \left| \disc \left( E \right) \right|^{1/2}Z \log \left( \left| \disc \left( E \right) \right| Z \right),
    \end{equation*}
    and we obtain
    \begin{align*}
        \sum_{n < X} \mu_E \left( n \right)
        &\ll \sum_{X \le n \le X + O\left( X^{1/2 - \eta} \right)} \left| \mu_E \left( n \right) \right| + X^{1/4} \left( X^{2 \eta} \right)^{-3/4} B_\psi \left( X^{2 \eta} \right)\\
        &\ll_\varepsilon X^{1/2 - \eta + \varepsilon} + \left| d \right|^{1/2 + \varepsilon} X^{1/4 + \eta / 2 + \varepsilon} u_\sigma^{1+ \varepsilon},
    \end{align*}
    for every $\frac{1}{2} \le \eta \le \frac{1}{2}$. 
    Assuming $X^2 \ge \left| d \right| u_\sigma^2$, we choose $X^\eta = \left| d \right|^{-1/3} X^{1/6} u_\sigma^{-2/3}$, which satisfies $- \frac{1}{2} \le \eta \le \frac{1}{6} \le \frac{1}{2}$. 
    Since $\left| d \right| u_\sigma^2 \le X^2$ allows us to absorb $\left| d \right|^\varepsilon u_\sigma^\varepsilon$ into $X^{\varepsilon}$; this yields the desired bound. 
    If $X^2 < \left| d \right| u_\sigma^2$, since $\mu_E \left( n \right) \ll_\varepsilon n^\varepsilon$, we have
    \begin{equation*}
        \sum_{n < X} \mu_E \left( n \right)
        \ll_\varepsilon X^{1+ \varepsilon}
        \ll_\varepsilon \left| d \right|^{1/3} X^{1/3 + \varepsilon} u_\sigma^{2/3}.
    \end{equation*}
    Thus, the same bound holds in this case. This completes the proof. 
\end{proof}
By \cite[(48)]{ldtt}, we also have $R_d \left( X \right) \ll_\varepsilon \left| d \right|^\varepsilon \left( X^{1 + \varepsilon} + X^{1- \varepsilon} \right)$ for $X > 0$. For convenience, we set $R_E \left( X \right) \coloneqq 0$. Then, the estimates in Proposition~\ref{summu} can be unified as
\begin{equation*}
    \sum_{n < X} \mu_\diamond \left( n \right)
    = R_\diamond \left( X \right) + O_\varepsilon \left( \left| d \right|^{1/3} X^{1/3 + \varepsilon} u_\sigma^{2/3} \right).
\end{equation*}

Furthermore, since $\mu_{d} \left( n \right) (\ge 0)$ and $\left| \mu_E \left( n \right) \right|$ can be uniformly bounded by the divisor function, we obtain
\begin{align*}
    \sum_{m < X} \frac{\left| \mu_\diamond \left( m \right) \right|}{m^{\tau}}
    &\le X^{\tau' - \tau} \sum_{m < X} \frac{\left| \mu_\diamond \left( m \right) \right|}{m^{\tau'}}
    \le X^{\tau' - \tau} {\zeta \left( \tau' \right)}^2
    \ll_{\tau'} X^{\tau' - \tau},
\end{align*}
for $\tau \le \tau'$ and $\tau' > 1$. 

With these preparations, we now prove Proposition~\ref{sbtteach}. 

\begin{proof}[Proof of Proposition~\textnormal{\ref{sbtteach}}]
To estimate the sum $\lambda_{\sigma , \diamond} \left( n \right)$, we apply Dirichlet's hyperbola method. Pick $1 \le U \le Z$ to be optimized later, and let $V \coloneqq ZU^{-1}$. Applying Proposition~\ref{summu} together with the absolute bounds for $\mu_\diamond$ and $\nu_{\sigma , \diamond}$ established above, we obtain
\begin{align*}
    &\quad\sum_{n< Z} \lambda_{\sigma , \diamond} \left( n \right)
    = \sum_{mk < Z} \mu_\diamond \left( m \right) \nu_{\sigma , \diamond} \left( k \right)\\
    &= \sum_{k < V} \nu_{\sigma , \diamond} \left( k \right) \sum_{m < Z/k} \mu_\diamond \left( m \right)
    + \sum_{m < U} \mu_\diamond \left( m \right) \sum_{k < Z/m} \nu_{\sigma , \diamond} \left( k \right)
    - \sum_{m < U} \mu_\diamond \left( m \right) \sum_{k < V} \nu_{\sigma , \diamond} \left( k \right)\\
    &= 
    \begin{aligned}[t]
        & \sum_{k < V} R_\diamond \left( \frac{Z}{k} \right) \nu_{\sigma , \diamond} \left( k \right)
        + O_\varepsilon \left(
        \left| d \right|^{1/3} Z^{1/3 + \varepsilon}
        u_\sigma^{2/3} \sum_{k < V} \frac{\left| \nu_{\sigma , \diamond} \left( k \right) \right|}{k^{1/3 +\varepsilon}}
        \right)\\
        &+ O_\varepsilon \left(
        \left| d \right|^{\varepsilon} Z^{1/2 + \varepsilon}
        u_\sigma^{\varepsilon} t_\sigma^{- 1/2} \sum_{m < U} \frac{\left| \mu_\diamond \left( m \right) \right|}{m^{1/2 + \varepsilon}}
        \right)\\
        &+ O_\varepsilon \left(
        \left( R_\diamond \left( U \right) + \left|d \right|^{1/3} U^{1/3+ \varepsilon} u_\sigma^{2/3} \right) \left| d \right|^{\varepsilon} V^{1/2 + \varepsilon} u_\sigma^{\varepsilon} t_\sigma^{- 1/2}
        \right)
    \end{aligned}\\
    &= 
    \begin{aligned}[t]
        &\sum_{k \ge 1} R_\diamond \left( \frac{Z}{k} \right) \nu_{\sigma , \diamond} \left( k \right)
        + O \left( \left| d \right|^\varepsilon Z^{1+ \varepsilon} \sum_{k \ge V} \frac{\left| \nu_{\sigma , \diamond} \left( k \right) \right|}{k^{1- \varepsilon}} \right)
        + O_\varepsilon \left(
        \left| d \right|^{1/3} Z^{1/3 + \varepsilon}
        u_\sigma^{2/3} \sum_{k < V} \frac{\left| \nu_{\sigma , \diamond} \left( k \right) \right|}{k^{1/3 +\varepsilon}}
        \right)\\
        &+ O_\varepsilon \left(
        \left| d \right|^{\varepsilon} Z^{1/2 + \varepsilon}
        u_\sigma^{\varepsilon} t_\sigma^{- 1/2} \sum_{m < U} \frac{\left| \mu_\diamond \left( m \right) \right|}{m^{1/2 + \varepsilon}}
        \right)\\
        &+ O_\varepsilon \left(
        \left( R_\diamond \left( U \right) + \left|d \right|^{1/3} U^{1/3+ \varepsilon} u_\sigma^{2/3} \right) \left| d \right|^{\varepsilon} V^{1/2 + \varepsilon} u_\sigma^{\varepsilon} t_\sigma^{- 1/2}
        \right)
    \end{aligned}\\
    &= 
    \begin{aligned}[t]
        &\sum_{k \ge 1} R_\diamond \left( \frac{Z}{k} \right) \nu_{\sigma , \diamond} \left( k \right)
        + O_{\varepsilon} \left( \left| d \right|^{\varepsilon} Z^{1+ \varepsilon} V^{- 1/2 + \varepsilon} u_\sigma^{\varepsilon} t_\sigma^{- 1/2} \right)
        + O_\varepsilon \left(
        \left| d \right|^{1/3 + \varepsilon} Z^{1/3 + \varepsilon} V^{1/6}
        u_\sigma^{2/3 + \varepsilon} t_\sigma^{- 1/2}
        \right)\\
        &+ O_\varepsilon \left(
        \left| d \right|^{\varepsilon} Z^{1/2 + \varepsilon} U^{1/2}
        u_\sigma^{\varepsilon} t_\sigma^{-1/2}
        \right)
        + O_\varepsilon \left(
        \left( R_\diamond \left( U \right) + \left|d \right|^{1/3} U^{1/3+ \varepsilon} u_\sigma^{2/3} \right) \left| d \right|^{\varepsilon} V^{1/2+ \varepsilon} u_\sigma^{\varepsilon} t_\sigma^{- 1/2}
        \right)
    \end{aligned}\\
    &= \sum_{k \ge 1} R_\diamond \left( \frac{Z}{k} \right) \nu_{\sigma , \diamond} \left( k \right)
    + O_{\varepsilon} \left( \left| d \right|^{\varepsilon} U^{1 + \varepsilon} V^{1/2+ \varepsilon} u_\sigma^{\varepsilon} t_\sigma^{-1/2} \right)
    + O_\varepsilon \left( \left| d \right|^{1/3 + \varepsilon} U^{1/3 + \varepsilon} V^{1/2 + \varepsilon} u_\sigma^{2/3 + \varepsilon} t_\sigma^{-1/2} \right). 
\end{align*}
Assuming $Z^2 \ge \left| d \right| u_\sigma^2$, we may choose $\left( U, V \right) = \left( \left| d \right|^{1/2} u_\sigma , \left| d \right|^{-1/2} Z u_\sigma^{-1} \right)$, which satisfies $1 \le U \le Z$. Since $\left| d \right| u_\sigma^2 \le Z^2$, absorbing $\left| d \right|^\varepsilon u_\sigma^\varepsilon$ into $Z^\varepsilon$ yields the asymptotic formula
\begin{equation*}
    \sum_{n < Z} \lambda_{\sigma , \diamond} \left( n \right)
    = \sum_{k \ge 1} R_\diamond \left( \frac{Z}{k} \right) \nu_{\sigma , \diamond} \left( k \right) + O_{\varepsilon} \left( \left|d \right|^{1/4} Z^{1/2 + \varepsilon} u_\sigma^{1/2} t_\sigma^{-1/2} \right).
\end{equation*}
If $Z^2 < \left| d \right| u_\sigma^2$, since 
\begin{align*}
    \sum_{n < Z} \lambda_{\sigma , \diamond} \left( n \right)
    &\ll \sum_{k < Z} \left| \nu_{\sigma , \diamond} \left( k \right) \right| \sum_{m < Z/k} \left| \mu_\diamond \left( m \right) \right|\\
    &\ll_\varepsilon Z^{1+\varepsilon} \sum_{k < Z} \frac{\left| \nu_{\sigma , \diamond} \left( k \right) \right|}{k^{1+ \varepsilon}}
    \ll \left| g_{\sigma , \diamond} \right| \left( 1 + \varepsilon \right) Z^{1+ \varepsilon}
    \ll_\varepsilon \left| d \right|^\varepsilon Z^{1+ \varepsilon} u_\sigma^\varepsilon t_\sigma^{-1}
\end{align*}
and 
\begin{equation*}
    \sum_{k \ge 1} R_\diamond \left( \frac{Z}{k} \right) \nu_{\sigma , \diamond} \left( k \right)
    \ll_\varepsilon \left| d \right|^\varepsilon Z^{1+ \varepsilon} \sum_{k \ge 1} \frac{\left| \nu_{\sigma , \diamond} \left( k \right) \right|}{k^{1- \varepsilon}}
    = \left| d \right|^\varepsilon Z^{1+ \varepsilon} \left| g_{\sigma , \diamond} \right| \left( 1 - \varepsilon \right)
    \ll_\varepsilon \left| d \right|^{\varepsilon} Z^{1+ \varepsilon} u_\sigma^\varepsilon t_\sigma^{-1 + \varepsilon},
\end{equation*}
we have
\begin{align*}
    \sum_{n < Z} \lambda_{\sigma , \diamond} \left( n \right)
    - \sum_{k \ge 1} R_\diamond \left( \frac{Z}{k} \right) \nu_{\sigma , \diamond} \left( k \right)
    \ll_\varepsilon \left| d \right|^\varepsilon Z^{1+ \varepsilon} u_\sigma^{2\varepsilon} t_\sigma^{-1+ \varepsilon}
    &=
    \left|d \right|^{1/4} Z^{1/2 + 3\varepsilon} u_\sigma^{1/2} t_\sigma^{-1 + \varepsilon} \left( \frac{Z^2}{\left| d \right| u_\sigma^2} \right)^{1/4 - \varepsilon}\\
    &\ll_\varepsilon \left|d \right|^{1/4} Z^{1/2 + \varepsilon} u_\sigma^{1/2} t_\sigma^{-1/2}. 
\end{align*}
Thus, the same bound holds in this case. Since $g_{\sigma , E} \left( 1 \right) R_E \left( Z \right) =0$, we obtain
\begin{align*}
    &\Nfixd{Z}\\
    &= \sum_{n < Z} \lambda_{\sigma , d} \left( n \right)
    + \sum_{E \in \mathscr{L}_3 \left( d , u'_\sigma \right)} \sum_{n < Z} \lambda_{\sigma , E} \left( n \right)\\
    &= 
    \begin{aligned}[t]
        \sum_{k \ge 1} R_d \left( \frac{Z}{k} \right) \nu_{\sigma , d} \left( k \right)
        &+ O_{\varepsilon} \left( \left|d \right|^{1/4} Z^{1/2 + \varepsilon} u_\sigma^{1/2} t_\sigma^{-1/2} \right)\\
        &+ \sum_{E \in \mathscr{L}_3 \left( d , u'_\sigma \right)} O_{\varepsilon} \left( \left|d \right|^{1/4} Z^{1/2 + \varepsilon} u_\sigma^{1/2} t_\sigma^{-1/2} \right)
    \end{aligned}
    \\
    &= \sum_{k \ge 1} R_d \left( \frac{Z}{k} \right) \nu_{\sigma , d} \left( k \right)
    + O_\varepsilon \left( \bigl( 1+ \# \mathscr{L}_3 \left( d , u_\sigma \right) \bigr) \left|d \right|^{1/4} Z^{1/2 + \varepsilon} u_\sigma^{1/2} t_\sigma^{-1/2} \right).
\end{align*}
Here
\begin{align*}
    \sum_{k \ge 1} R_{-3} \left( \frac{Z}{k} \right) \nu_{\sigma , -3} \left( k \right)
    &= R_{-3} \left( Z \right) \sum_{k \ge 1} \frac{\nu_{\sigma , -3} \left( k \right)}{k} - Z \sum_{k \ge 1} \frac{\nu_{\sigma , -3} \left( k \right) \log k}{k}\\
    &= R_{-3} \left( Z \right) g_{\sigma , -3} \left( 1 \right) + Z g'_{\sigma , -3} \left( 1 \right)\\
    &= g_{\sigma , -3} \left( 1 \right) Z \left( \log Z + 2 \gamma -1 + \frac{g'_{\sigma , -3} \left( 1 \right)}{g_{\sigma , -3} \left( 1 \right)} \right),\\
    \sum_{k \ge 1} R_d \left( \frac{Z}{k} \right) \nu_{\sigma , d} \left( k \right)
    &=
    R_d \left( Z \right) \sum_{k \ge 1} \frac{\nu_{\sigma , d} \left( k \right)}{k}
    = g_{\sigma , d} \left( 1 \right) \res_{s=1} \left( L_d \left( s \right) \right) Z
    = \res_{s=1} \left( f_{\sigma, d} \left( s \right) \right) Z
\end{align*}
Finally, suppose that $0 < Z < 1$ and $\varepsilon < \frac{1}{2}$, and set $\delta \coloneqq \min \left\{ \frac{1}{8} , \varepsilon \right\}$. Since the counting function vanishes, we have
\begin{equation*}
    E_d \left( \sigma , Z \right)
    = - \sum_{k \ge 1} R_d \left( \frac{Z}{k} \right) \nu_{\sigma , d} \left( k \right).
\end{equation*}
By \cite[(48)]{ldtt}, together with $X \le X^{1/2 + \varepsilon}$ and $X \left| \log X \right| \ll_\varepsilon X^{1/2 + \varepsilon}$ for $0 < X < 1$, we have $R_d \left( X \right) \ll_\varepsilon \left| d \right|^\delta X^{1/2 + \varepsilon}$ for $0 < X < 1$. Applying the bound $\left| g_{\sigma , d} \right| \left( \tau \right) \ll_{\tau , \delta} \left| d \right|^\delta u_\sigma^\delta t_\sigma^{-\tau + \delta}$ with $\tau = \frac{1}{2} + \varepsilon$ therefore yields
\begin{equation*}
    E_d \left( \sigma , Z \right)
    \ll_\varepsilon \left| d \right|^\delta Z^{1/2 + \varepsilon} \left| g_{\sigma , d} \right| \left( \frac{1}{2} + \varepsilon \right)
    \ll_\varepsilon
    \left| d \right|^{2\delta} Z^{1/2 + \varepsilon} u_\sigma^\delta t_\sigma^{-1/2 - \varepsilon + \delta}
    \ll_\varepsilon
    \left| d \right|^{1/4} Z^{1/2 + \varepsilon} u_\sigma^{1/2} t_\sigma^{-1/2}.
\end{equation*}
This completes the proof of Proposition~\ref{sbtteach}. 
\end{proof}

The Dirichlet series $f_{\sigma , d} \left( s \right)$ appearing above is defined not only for the collection of local conditions satisfying \eqref{asum} but for any pure collection $\sigma = \left( \sigma_v \right)_v$, given by the Euler product:
\begin{equation}\label{feuler}
    f_{\sigma , d} \left( s \right)
    = \sum_{K_\infty \in \sigma_\infty} w_\infty \left( K_\infty , d \right) \prod_p \left( \sum_{\substack{\ell_p \in \BLC_p \\ \ell_p \subseteq \sigma_p}} w_p \left( \ell_p , d , s \right) \right),
\end{equation}
where 
\begin{equation*}
    w_\infty \left( \R^3 , d \right)
    =
    \begin{dcases}
        0 &\text{if} ~ d<0,\\
        \frac{1}{2} &\text{if} ~ d=1,\\
        \frac{1}{6} &\text{if} ~ d>1,
    \end{dcases}
    \quad \text{and} \quad
    w_\infty \left( \R \times \C , d \right)
    =
    \begin{dcases}
        \frac{1}{2} &\text{if} ~ d<-3,\\
        \frac{1}{6} &\text{if} ~ d=-3,\\
        0 &\text{if} ~ d > 0. 
    \end{dcases}
\end{equation*}
The terms $w_p \left( \ell_p , d , s \right)$ are summarized in Table~\ref{wpd}. Here, for any fundamental discriminant $d$, $\chi_{d} \colon \Z \rightarrow \left\{ -1 , 0 , 1 \right\}$ is the primitive real character associated with the field $\Q \left( \sqrt{d} \right)$, which is given by the Kronecker symbol $\chi_d \left( n \right) = \left( d/n \right)$ for any $n \in \Z$. Furthermore, $d^\ast$ denotes the discriminant of $\Q \left( \sqrt{-3d} \right)$. In particular, when $d = -3$, we have $d^\ast = 1$ and $\chi_{d^\ast}$ is the trivial character. Note that if $\sigma_p$ is incompatible with $d$ for some prime $p$, the $p$-th Euler factor becomes $0$, in which case $f_{\sigma , d} \left( s \right)$ naturally vanishes. 
\begin{table}[htb]
    \centering
    \caption{Terms of $w_p \left( \ell_p , d , s \right)$}
    \label{wpd}

    {\bfseries (a) Case $p = 2$} \\ [0.5em]
    \begin{NiceTabular}{c|cccccc}[cell-space-limits=3pt]
         \diagbox{$\quad d$}{$\ell_p \quad$} & $(111)$ & $( 2 1 )$ & $(3)$ & $( 1^2 1 )_2$ & $( 1^2 1 )_3$ & $(1^3)$
         \\
         \hline
         \hline
         $v_2 \left( d \right) = 2$ & $0$ & $0$ & $0$ & $1$ & $0$ & $0$
         \\
         $v_2 \left( d \right) = 3$ & $0$ & $0$ & $0$ & $0$ & $1$ & $0$
         \\
         $d \equiv \pm 1 \pmod{8}$ & $\frac{1}{3}$ & $0$ & $\frac{2}{3}$ & $0$ & $0$ & $0$
         \\
         $d \equiv \pm 3 \pmod{8}$ & $0$ & $1$ & $0$ & $0$ & $0$ & $\frac{2}{2^s}$
    \end{NiceTabular}

    \vspace{1.9em}

    {\bfseries (b) Case $p = 3$} \\ [0.5em]
    \begin{NiceTabular}{c|cccccccc}[cell-space-limits=3pt]
         \diagbox{$\quad d$}{$\ell_p \quad$} & $(111)$ & $( 2 1 )$ & $(3)$ & $( 1^2 1 )$ & $( 1^3 )_3$ & $( 1^3 )_{4+}$ & $( 1^3 )_{4-}$ & $(1^3)_5$
         \\
         \hline
         \hline
         $d \equiv 3 \pmod{9}$ & $0$ & $0$ & $0$ & $1$ & $\frac{2}{3^s}$ & $0$ & $0$ & $0$
         \\
         $d \equiv 6 \pmod{9}$ & $0$ & $0$ & $0$ & $1$ & $\frac{2}{3^s}$ & $0$ & $0$ & $\frac{6}{3^{2s}}$
         \\
         $d \equiv 1 \pmod{3}$ & $\frac{1}{3}$ & $0$ & $\frac{2}{3}$ & $0$ & $0$ & $\frac{2}{3^{2s}}$ & $0$ & $0$
         \\
         $d \equiv 2 \pmod{3}$ & $0$ & $1$ & $0$ & $0$ & $0$ & $0$ & $\frac{2}{3^{2s}}$ & $0$
    \end{NiceTabular}
    
    \vspace{1.9em}

    {\bfseries (c) Case $p \ge 5$} \\ [0.5em]
    \begin{NiceTabular}{c|ccccc}[cell-space-limits=3pt]
         \diagbox{$\quad d$}{$\ell_p \quad$} & $(111)$ & $( 2 1 )$ & $(3)$ & $( 1^2 1 )$ & $(1^3)$
         \\
         \hline
         \hline
         $p \mid d$ & $0$ & $0$ & $0$ & $1$ & $0$
         \\
         $\left( \frac{d}{p} \right) =1$ & $\frac{1}{3}$ & $0$ & $\frac{2}{3}$ & $0$ & $\frac{1+ \chi_{d^\ast} \left( p \right)}{p^s}$
         \\
         $\left( \frac{d}{p} \right) =-1$ & $0$ & $1$ & $0$ & $0$ & $\frac{1+ \chi_{d^\ast} \left( p \right)}{p^s}$
    \end{NiceTabular}
\end{table}

The coefficient $r \left( \sigma , d \right)$ in Theorem~\ref{sbtt} is then explicitly calculated as follows. For $d = -3$, we have
\begin{equation}\label{aboconv-3}
    r \left( \sigma , -3 \right)
    = g_{\sigma , -3} \left( 1 \right)
    = \lim_{s \rightarrow 1} \frac{f_{\sigma, -3} \left( s \right)}{{\zeta \left( s \right)}^2}
    = W_\infty \left( \sigma_\infty, -3 \right) \prod_p W_p \left( \sigma_p , -3 \right) \left( 1 - \frac{1}{p} \right)^2,
\end{equation}
and for $d \neq -3$, we have
\begin{align}
    r \left( \sigma , d \right)
    = \res_{s=1} \left( f_{\sigma, d} \left( s \right) \right)
    &= \lim_{s \rightarrow 1} \frac{f_{\sigma , d} \left( s \right)}{\zeta \left( s \right)} \notag\\
    &= W_\infty \left( \sigma_\infty, d \right) \prod_p W_p \left( \sigma_p , d \right) \left( 1 - \frac{1}{p} \right) \label{notabsoconv}\\
    &= L \left( 1 , \chi_{d^{\ast}} \right) W_\infty \left( \sigma_\infty ,d \right) \prod_p W_p \left( \sigma_p , d \right) \left( 1- \frac{\chi_{d^\ast} \left( p \right)}{p} \right) \left( 1 - \frac{1}{p} \right), \label{aboconv}
\end{align}
where
\begin{align*}
    W_\infty \left( \sigma_\infty, d \right) &= \sum_{K_\infty \in \sigma_\infty} w_\infty \left( K_\infty , d \right),\\
    W_p \left( \sigma_p , d \right) &= \sum_{\substack{\ell_p \in \BLC_p \\ \ell_p \subseteq \sigma_p}} w_p \left( \ell_p , d , 1 \right). 
\end{align*}
Note that the Euler product in \eqref{aboconv} converges absolutely, whereas that in \eqref{notabsoconv} does not. Setting
\begin{equation*}
    l_d
    =
    \begin{dcases}
        1 &\text{if~} d= -3,\\
        L \left( 1 , \chi_{d^{\ast}} \right) &\text{if~} d \neq -3,\\
    \end{dcases}
\end{equation*}
we can write \eqref{aboconv-3} and \eqref{aboconv} in a unified form as
\begin{equation}\label{rsigd}
    r \left( \sigma , d \right)
    = l_d   W_\infty \left( \sigma_\infty ,d \right) \prod_p W_p \left( \sigma_p , d \right) \left( 1- \frac{\chi_{d^\ast} \left( p \right)}{p} \right) \left( 1 - \frac{1}{p} \right).
\end{equation}
$\kappa \left( \sigma \right)$ is explicitly calculated as
\begin{equation}\label{kappa}
    \kappa \left( \sigma \right)
    = 2 \gamma -1 + \frac{g'_{\sigma , -3} \left( 1 \right)}{g_{\sigma , -3} \left( 1 \right)}
    = 2 \gamma -1 + \sum_{p} W'_p \left( \sigma_p \right),
\end{equation}
where
\begin{equation*}
    W'_p \left( \sigma_p \right)
    = \frac{\sum_{\substack{\ell_p \in \BLC_p \\ \ell_p \subseteq \sigma_p}} w'_p \left( \ell_p , -3 , 1 \right)}{\sum_{\substack{\ell_p \in \BLC_p \\ \ell_p \subseteq \sigma_p}} w_p \left( \ell_p , -3 , 1 \right)}
    + \frac{2 \log p}{p-1}.
\end{equation*}
Although the above expression is undefined when $r \left( \sigma , -3 \right) = 0$ due to a zero denominator, the main term in Theorem~\ref{sbtt} vanishes in this case, so the value of $\kappa \left( \sigma \right)$ is immaterial. In particular, for $p \neq 3$, we have
\begin{equation*}
    W'_p \left( \mathscr{A}_p \right) = 
    \frac{6 \log p}{\left( p + 2 \right) \left( p - 1 \right)}.
\end{equation*}

From Table~\ref{wpd} (c), for each prime $p \mid r_\sigma$, we have $W_p \left( \sigma_p , d \right) = 0$ unless $p \mid d$; thus $r \left( \sigma , d \right) = 0$ unless $r_\sigma \mid d$. On the other hand, we have
\begin{equation*}
    W_p \left( \sigma_p , d \right) \left( 1- \frac{\chi_{d^\ast} \left( p \right)}{p} \right) \left( 1 - \frac{1}{p} \right)
    \le
    \begin{dcases}
        \frac{2}{p} &\text{if~} p \mid t_\sigma, \\
        1 &\text{if~} p \nmid 6t_\sigma. 
    \end{dcases}
\end{equation*}
Hence, we obtain
\begin{equation}\label{rbound}
    r \left( \sigma , d \right) \ll_\varepsilon l_d t_\sigma^{-1 + \varepsilon} \ll_\varepsilon \left| d \right|^\varepsilon t_\sigma^{-1 + \varepsilon}
\end{equation}
when $r_\sigma \mid d$ by \cite[(48)]{ldtt}. 

Similarly, we estimate $\kappa \left( \sigma \right)$. Note that if $r_\sigma \neq 1$, then $r_\sigma \nmid \left( -3 \right)$ and hence $r \left( \sigma , -3 \right) = 0$. More generally, as remarked above, whenever $r \left( \sigma , -3 \right) = 0$ the main term in Theorem~\ref{sbtt} vanishes and the value of $\kappa \left( \sigma \right)$ is immaterial. We therefore assume that $r \left( \sigma , -3 \right) \neq 0$, in which case $r_\sigma = 1$ and $W_p \left( \sigma_p, -3 \right) \neq 0$ for all primes $p$. Since there are only finitely many possibilities for $\sigma_2$ and $\sigma_3$, we have $W'_2 \left( \sigma_2 \right) + W'_3 \left( \sigma_3 \right) \ll 1$. For primes $p \ge 5$, it follows from Table~\ref{wpd} (c) that
\begin{equation*}
    W'_p \left( \sigma_p \right) = 
    \begin{dcases}
        \frac{2 \log p}{p-1} &\text{if~} p \mid u_\sigma,\\
        - \frac{\left( p-3 \right) \log p}{p-1} &\text{if~} p \mid t_\sigma, \\
        \frac{6 \log p}{\left( p + 2 \right) \left( p - 1 \right)} &\text{if~} p \nmid 6 u_\sigma t_\sigma, 
    \end{dcases}
\end{equation*}
Consequently, we obtain
\begin{equation}\label{kappabound}
    \kappa \left( \sigma \right)
    = 2 \gamma -1 + \sum_{p} W'_p \left( \sigma_p \right)
    \ll 1 + \log \left( u_\sigma t_\sigma \right)
    \ll_\varepsilon u_\sigma^\varepsilon t_\sigma^\varepsilon.
\end{equation}

To deduce Theorem~\ref{sbtt} from Proposition~\ref{sbtteach}, we prepare the following lemma to bound the sum involving $\# \mathscr{L}_3 \left( d , u_\sigma \right)$. 

\begin{lem}\label{ld}
    For any real number $r$ and $Y > 0$, we have
    \begin{equation*}
        \sum_{\substack{d \colon \textnormal{fund.disc.}  \\ \left| d \right| < Y}}
        \bigl( 1+ \# \mathscr{L}_3 \left( d , u_\sigma \right) \bigr) \left| d \right|^r
        \ll_{r, \varepsilon} \left( 1 + Y^{1+r+\varepsilon} \right) \cdot u_\sigma^{\varepsilon}.
    \end{equation*}
\end{lem}

\begin{proof}
    We trivially have
    \begin{equation*}
        \sum_{\substack{d \colon \textnormal{fund.disc.}  \\ \left| d \right| < Y}} \left| d \right|^r \ll_{r,\varepsilon} 1 + Y^{1+r+\varepsilon}. 
    \end{equation*}
    For the remaining sum, by breaking up the sum over $d$ into dyadic intervals, it follows from \cite[Lemma~15]{st} that
    \begin{align*}
        &\sum_{\substack{d \colon \textnormal{fund.disc.}  \\ \left| d \right| < Y}}
        \# \mathscr{L}_3 \left( d , u_\sigma \right) \cdot \left| d \right|^r\\
        &\ll \sum_{k \le \log_2 Y} \sum_{\substack{d \colon \textnormal{fund.disc.}  \\ 2^k \le \left| d \right| < 2^{k+1}}} 
        \sum_{f \mid u_\sigma} \# \left\{ K \colon \text{cubic field} ~\middle\vert~ \disc \left( K \right) = - \frac{d}{3} f^2, -3 d f^2 , -27 d f^2 \right\}
        \cdot \left| d \right|^r\\
        &\ll_{r, \varepsilon} \sum_{k \le \log_2 Y} 2^{kr} \sum_{f \mid u_\sigma} \left( 27 \cdot 2^{k+1} f^2 \right)^{1+ \varepsilon} f^{-2}\\
        &\ll_{\varepsilon} \sum_{k \le \log_2 Y} 2^{k\left( 1+r+ \varepsilon \right)} \sum_{f \mid u_\sigma} f^{\varepsilon}\\
        &\ll_{r, \varepsilon} \left( 1 + Y^{1+r+\varepsilon} \right) \cdot u_\sigma^{\varepsilon}.
    \end{align*}
\end{proof}

Now we are ready to prove Theorem~\ref{sbtt}. 

\begin{proof}[Proof of Theorem~\textnormal{\ref{sbtt}}]
    We may assume $Y > 1$, as the sum is empty otherwise. Combining Proposition~\ref{sbtteach} with Lemma~\ref{ld} first yields
    \begin{align*}
        \sum_{\substack{d \colon \textnormal{fund.disc.}  \\ \left| d \right| < Y}} \left| E_d \left( \sigma , \left| d \right|^r Z \right) \right|
        &\ll_\varepsilon
        \sum_{\substack{d \colon \textnormal{fund.disc.}  \\ \left| d \right| < Y}} \bigl( 1+ \# \mathscr{L}_3 \left( d , u_\sigma \right) \bigr) \left| d \right|^{1/4} u_\sigma^{1/2 + \varepsilon} t_\sigma^{-1/2} \left( \left| d \right|^r Z \right)^{1/2 + \varepsilon}\\
        &\ll_{r , \varepsilon} \left( 1 + Y^{5/4 + r/2 + \varepsilon} \right) Z^{1/2 + \varepsilon} u_\sigma^{1/2 + \varepsilon} t_\sigma^{-1/2}
    \end{align*}
    To remove the extra factor $u_\sigma^\varepsilon$, we split the sum into two parts according to whether $\left| d \right|^r Z \ge u_\sigma$ or $\left| d \right|^r Z < u_\sigma$. 

    For the first part, using $u_\sigma^{2\varepsilon} \le \left( \left| d \right|^r Z \right)^{2\varepsilon}$ together with Proposition~\ref{sbtteach} and Lemma~\ref{ld}, we obtain
    \begin{align*}
        \sum_{\substack{d \colon \textnormal{fund.disc.}  \\ \left| d \right| < Y \\ \left| d \right|^r Z \ge u_\sigma}} \left| E_d \left( \sigma , \left| d \right|^r Z \right) \right|
        &\ll_\varepsilon \sum_{\substack{d \colon \textnormal{fund.disc.}  \\ \left| d \right| < Y \\ \left| d \right|^r Z \ge u_\sigma}} \bigl( 1+ \# \mathscr{L}_3 \left( d , u_\sigma \right) \bigr) \left| d \right|^{1/4} u_\sigma^{1/2 + \varepsilon} t_\sigma^{-1/2} \left( \left| d \right|^r Z \right)^{1/2 + \varepsilon}\\
        &\le \sum_{\substack{d \colon \textnormal{fund.disc.}  \\ \left| d \right| < Y \\ \left| d \right|^r Z \ge u_\sigma}} \bigl( 1+ \# \mathscr{L}_3 \left( d , u_\sigma \right) \bigr) \left| d \right|^{1/4 + r/ 2 + 3r\varepsilon} Z^{1/2 + 3\varepsilon} u_\sigma^{1/2-\varepsilon} t_\sigma^{-1/2}\\
        &\ll_{r , \varepsilon} \left( 1 + Y^{5/4 + r/2 + \varepsilon} \right) Z^{1/2 + \varepsilon} u_\sigma^{1/2} t_\sigma^{-1/2}.
    \end{align*}
    
    For the second part, let $\sigma' = \left( \sigma_v' \right)_v$ be the pure collection obtained from $\sigma$ by setting $\sigma_p' \coloneqq \mathscr{A}_p$ for all $p \mid u_\sigma$ and $\sigma_v' \coloneqq \sigma_v$ for all other places $v$, so that $u_{\sigma'} = 1$, $r_{\sigma'} = r_\sigma$, and $t_{\sigma'} = t_\sigma$. Applying the bound established at the beginning of the proof to $\sigma'$ gives
    \begin{equation*}
        \sum_{\substack{d \colon \textnormal{fund.disc.}  \\ \left| d \right| < Y \\ u_\sigma > \left| d \right|^r Z}} \left| E_d \left( \sigma' , \left| d \right|^r Z \right) \right|
        \ll_{r, \varepsilon}
        \left( 1 + Y^{5/4 + r/2 + \varepsilon} \right) Z^{1/2 + \varepsilon} t_\sigma^{-1/2}. 
    \end{equation*}
    Next, for $X > 0$, let $M_d \left( X \right)$ and $M'_d \left( X \right)$ denote the main terms in Theorem~\ref{sbtt} (with $X$ in place of $Z$) for $\sigma$ and $\sigma'$, respectively. Since $Z \ge 1$ implies $\left| \log \left( 3^r Z \right) \right| \le \left| r \right| \log 3 + \log Z \ll_{r, \varepsilon} Z^\varepsilon$, it follows from \eqref{rbound} and \eqref{kappabound} (together with $1 = u_{\sigma'} \le u_\sigma$) that $\left| M_d \left( \left| d \right|^r Z \right) \right|,\left| M'_d \left( \left| d \right|^rZ \right) \right| \ll_{r, \varepsilon} \left| d \right|^\varepsilon \left( \left| d \right|^r Z \right)Z^{\varepsilon} u_\sigma^{\varepsilon} t_\sigma^{-1 + \varepsilon}$ for every fundamental discriminant $d$. Hence we have
    \begin{align*}
        &\sum_{\substack{d \colon \textnormal{fund.disc.}  \\ \left| d \right| < Y \\ u_\sigma > \left| d \right|^r Z}} \left| M_d \left( \left| d \right|^r Z \right) \right| + \sum_{\substack{d \colon \textnormal{fund.disc.}  \\ \left| d \right| < Y \\ u_\sigma > \left| d \right|^r Z}} \left| M'_d \left( \left| d \right|^rZ \right) \right|\\
        &\ll_{r, \varepsilon} \sum_{\substack{d \colon \textnormal{fund.disc.}  \\ \left| d \right| < Y \\ u_\sigma > \left| d \right|^r Z}} \left| d \right|^\varepsilon \left( \left| d \right|^r Z \right)Z^{\varepsilon} u_\sigma^{\varepsilon} t_\sigma^{-1 + \varepsilon}\\
        &= Z^{1/2 + 2\varepsilon} u_\sigma^{1/2} t_\sigma^{-1 + \varepsilon} \sum_{\substack{d \colon \textnormal{fund.disc.}  \\ \left| d \right| < Y \\ u_\sigma > \left| d \right|^r Z}} \left( \frac{\left| d \right|^r Z}{u_\sigma} \right)^{1/2 - \varepsilon} \left| d \right|^{r/2+ \left( r + 1 \right) \varepsilon}\\
        &\ll_{r, \varepsilon} Z^{1/2 + \varepsilon} u_\sigma^{1/2} t_\sigma^{-1 + \varepsilon} \sum_{\substack{d \colon \textnormal{fund.disc.}  \\ \left| d \right| < Y}} \left| d \right|^{r/2+ \varepsilon}\\
        &\ll_{r, \varepsilon} \left( 1 + Y^{1+ r/2 + \varepsilon} \right) Z^{1/2 +\varepsilon} u_\sigma^{1/2} t_\sigma^{-1 + \varepsilon}
    \end{align*}
    Finally, since
    \begin{equation*}
        0 \le \Nfixd{\left| d \right|^r Z} \le \Nfixdsig{\left| d \right|^r Z}{\sigma'}, 
    \end{equation*}
    for each fundamental discriminant $d$, we conclude that
    \begin{align*}
        &\sum_{\substack{d \colon \textnormal{fund.disc.}  \\ \left| d \right| < Y \\ u_\sigma > \left| d \right|^r Z}} \left| E_d \left( \sigma , \left| d \right|^r Z \right) \right|\\
        &= \sum_{\substack{d \colon \textnormal{fund.disc.}  \\ \left| d \right| < Y \\ u_\sigma > \left| d \right|^r Z}} \left| \Nfixd{\left| d \right|^r Z} - M_d \left( \left| d \right|^r Z \right) \right|\\
        &\le \sum_{\substack{d \colon \textnormal{fund.disc.}  \\ \left| d \right| < Y \\ u_\sigma > \left| d \right|^r Z}} \Nfixd{\left| d \right|^r Z} + \sum_{\substack{d \colon \textnormal{fund.disc.}  \\ \left| d \right| < Y \\ u_\sigma > \left| d \right|^r Z}} \left| M_d \left( \left| d \right|^r Z \right) \right|\\
        &\le \sum_{\substack{d \colon \textnormal{fund.disc.}  \\ \left| d \right| < Y \\ u_\sigma > \left| d \right|^r Z}} \Nfixdsig{\left| d \right|^r Z}{\sigma'} + \sum_{\substack{d \colon \textnormal{fund.disc.}  \\ \left| d \right| < Y \\ u_\sigma > \left| d \right|^r Z}} \left| M_d \left( \left| d \right|^r Z \right) \right|\\
        &\ll \sum_{\substack{d \colon \textnormal{fund.disc.}  \\ \left| d \right| < Y \\ u_\sigma > \left| d \right|^r Z}} \left| M_d \left( \left| d \right|^r Z \right) \right| + \sum_{\substack{d \colon \textnormal{fund.disc.}  \\ \left| d \right| < Y \\ u_\sigma > \left| d \right|^r Z}} \left| M'_d \left( \left| d \right|^r Z \right) \right| + \sum_{\substack{d \colon \textnormal{fund.disc.}  \\ \left| d \right| < Y \\ u_\sigma > \left| d \right|^r Z}} \left| E_d \left( \sigma , \left| d \right|^r Z \right) \right|\\
        &\ll_{r,\varepsilon}
        \left( 1 + Y^{1+ r/2 + \varepsilon} + Y^{5/4 + r/2 + \varepsilon} \right) Z^{1/2 + \varepsilon} u_\sigma^{1/2} t_\sigma^{-1/2}\\
        &\ll_{r,\varepsilon}
        \left( 1 + Y^{5/4 + r/2 + \varepsilon} \right) Z^{1/2 + \varepsilon} u_\sigma^{1/2} t_\sigma^{-1/2}.
    \end{align*}
    Combining the estimates for the two parts completes the proof of Theorem~\ref{sbtt}. 
\end{proof}

\begin{rem}
    By applying the same argument as in the proof of Theorem~\ref{sbtt} without summing over $d$, one can also remove the extra factor $u_\sigma^\varepsilon$ from Proposition~\ref{sbtteach}. That is, for a fundamental discriminant $d$ and $Z \ge 1$, we have
    \begin{equation*}
        E_d \left( \sigma , Z \right)
        \ll_\varepsilon
        \bigl( 1+ \# \mathscr{L}_3 \left( d , u_\sigma \right) \bigr) \left|d \right|^{1/4} Z^{1/2 + \varepsilon} u_\sigma^{1/2} t_\sigma^{-1/2},
    \end{equation*}
    and if $\varepsilon< \frac{1}{2}$, then this bound holds for all $Z > 0$.
\end{rem}

\section{Estimates for the average of \texorpdfstring{$r \left( \sigma , d \right)$}{r(d)}}\label{secrave}

In this section, we estimate the sum of $r \left( \sigma , d \right)$ over fundamental discriminants $d$:
\begin{thm}\label{averd}
    There exists a constant $A' \left( \sigma \right)$ depending only on $\sigma$ such that for $Y \ge 1$, 
    \begin{equation*}
        S \left( \sigma, Y \right)
        \coloneqq
        \sum_{\substack{d \colon \textnormal{fund.disc.}  \\ 3 \neq \left| d \right| < Y}}
        r \left( \sigma , d \right)
        = A' \left( \sigma \right) Y + E_\mathrm{D} \left( \sigma , Y \right),
    \end{equation*}
    where $E_\mathrm{D} \left( \sigma , Y \right) \ll_{\varepsilon} Y^{2/3 + \varepsilon} u_\sigma^{1/6} r_\sigma^{-2/3} t_\sigma^{-5/6}$. 
\end{thm}

To estimate $S \left( \sigma, Y \right)$, we divide the proof into several steps. We first rewrite the sum and split it into three parts by introducing two parameters. We then estimate each part separately, and finally combine these estimates to complete the proof of Theorem~\ref{averd}. 

\subsection{Rewriting the average and splitting the character sum}
For a fundamental discriminant $d \neq -3$, recall that
\begin{equation*}
    r \left( \sigma , d \right) =
    W_\infty \left( \sigma_\infty , d \right) \prod_p W_p \left( \sigma_p , d \right) \left( 1 - \frac{1}{p} \right). 
\end{equation*}
For $p \neq 3$, $W_p \left( \mathscr{A}_p , d \right)$ is given by
\begin{equation*}
    W_p \left( \mathscr{A}_p , d \right)
    =
    \begin{dcases}
        1 + \frac{1 + \chi_{d^{\ast}} \left( p \right)}{p} &\text{if} ~ p \nmid d^\ast, \\
        1 &\text{if} ~ p \mid d^\ast, \\
    \end{dcases}
\end{equation*}
and thus $r \left( \sigma , d \right)$ can be rewritten as follows:
\begin{align*}
    r \left( \sigma , d \right)
    &= W_\infty \left( \sigma_\infty , d \right) \prod_p W_p \left( \sigma_p , d \right) \left( 1 - \frac{1}{p} \right)\\
    &= W_\infty \left( \sigma_\infty , d \right)
    \prod_{\substack{p \mid 6 d P_\sigma}} W_p \left( \sigma_p , d \right) \left( 1 + \frac{1 + \chi_{d^{\ast}} \left( p \right)}{p} \right)^{-1}
    \prod_{p} \left( 1 + \frac{1 + \chi_{d^{\ast}} \left( p \right)}{p} \right) \left( 1 - \frac{1}{p} \right)\\
    &= W_\infty \left( \sigma_\infty , d \right)
    \delta_\sigma \left( d \right)
    \prod_{\substack{p \nmid 6 P_\sigma \\ p \mid d}} \frac{p}{p+1}
    \prod_{p} \left( 1 + \frac{1 + \chi_{d^{\ast}} \left( p \right)}{p} \right) \left( 1 - \frac{1}{p} \right)\\
    &= \frac{W_\infty \left( \sigma_\infty , d \right)
    \delta_\sigma \left( d \right)}{\zeta \left( 2 \right)}
    \prod_{\substack{p \nmid 6 P_\sigma \\ p \mid d}} \frac{p}{p+1}
    \prod_{p} \left( 1+ \frac{\chi_{d^{\ast}} \left( p \right)}{p + 1} \right),
\end{align*}
where
\begin{equation*}
    \delta_\sigma \left( d \right) = 
    \prod_{p \mid 6 P_\sigma} W_p \left( \sigma_p , d \right) \left( 1 + \frac{1 + \chi_{d^\ast} \left( p \right)}{p} \right)^{-1}.
\end{equation*}
Here, we define a multiplicative function $\psi$ by $\psi \left( p \right) = \left( p+1 \right)^{-1}$ and $\psi \left( p^k \right) = 0$ for $k \ge 2$. Since the infinite product
\begin{equation*}
    \prod_{p} \left( 1+ \frac{\chi_{d^{\ast}} \left( p \right)}{p + 1} \right) \left( 1- \frac{\chi_{d^\ast} \left( p \right)}{p} \right)
\end{equation*}
can be expanded into an absolutely convergent series, its Dirichlet convolution with $L \left( 1 , \chi_{d^\ast} \right) = \sum_{n =1}^\infty \chi_{d^\ast} \left( n \right) n^{-1}$, namely $\sum_{n=1}^\infty \psi \left( n \right) \chi_{d^\ast} \left( n \right)$, converges and the 
\begin{equation*}
    \sum_{n = 1}^\infty \psi \left( n \right) \chi_{d^{\ast}} \left( n \right)
    = \prod_{p} \left( 1+ \frac{\chi_{d^{\ast}} \left( p \right)}{p + 1} \right)
\end{equation*}
holds. Hence, we have
\begin{equation*}
    r \left( \sigma , d \right) = \frac{W_\infty \left( \sigma_\infty , d \right)
    \delta_\sigma \left( d \right)}{\zeta \left( 2 \right)}
    \prod_{\substack{p \nmid 6 P_\sigma \\ p \mid d}} \frac{p}{p+1}
    \sum_{n = 1}^\infty \psi \left( n \right) \chi_{d^{\ast}} \left( n \right).
\end{equation*}
We split the sum over $n$ into three parts using parameters $N_0$ and $N_1 ~\left( 1 \le N_0 \le N_1 \right)$, which will be chosen later: 
\begin{equation*}
    S \left( \sigma , Y \right)
    = S_{1} \left( N_0 ; \sigma , Y \right) +
    S_{2} \left( N_0, N_1 ; \sigma , Y \right)
    + S_{3} \left( N_1 ; \sigma , Y \right),
\end{equation*}
where
\begin{align}
    S_{1} \left( N_0 ; \sigma , Y \right)
    &= \sum_{\substack{d \colon \textnormal{fund.disc.}  \\ 3 \neq \left| d \right| < Y}} \frac{W_\infty \left( \sigma_\infty , d \right)}{\zeta \left( 2 \right)} \delta_\sigma \left( d \right) \prod_{\substack{p \nmid 6 P_\sigma \\ p \mid d}} \frac{p}{p+1}
    \sum_{n < N_0}
    \psi \left( n \right) \chi_{d^{\ast}} \left( n \right),\label{s(1)}\\
    S_{2} \left( N_0, N_1 ; \sigma , Y \right)
    &= \sum_{\substack{d \colon \textnormal{fund.disc.}  \\3 \neq \left| d \right| < Y}} \frac{W_\infty \left( \sigma_\infty , d \right)}{\zeta \left( 2 \right)} \delta_\sigma \left( d \right) \prod_{\substack{p \nmid 6 P_\sigma \\ p \mid d}} \frac{p}{p+1}
    \sum_{N_0 \le n \le N_1}
    \psi \left( n \right) \chi_{d^{\ast}} \left( n \right),\label{s(2)}\\
    S_{3} \left( N_1 ; \sigma , Y \right)
    &= \sum_{\substack{d \colon \textnormal{fund.disc.}  \\ 3 \neq \left| d \right| < Y}} \frac{W_\infty \left( \sigma_\infty , d \right)}{\zeta \left( 2 \right)} \delta_\sigma \left( d \right) \prod_{\substack{p \nmid 6 P_\sigma \\ p \mid d}} \frac{p}{p+1}
    \sum_{n > N_1}
    \psi \left( n \right) \chi_{d^{\ast}} \left( n \right).\label{s(3)}
\end{align}

\subsection{The tail estimate}
We first estimate $S_{3} \left( N_1 ; \sigma , Y \right)$. The innermost sum over $n$ in \eqref{s(3)} is estimated in the following proposition. 

\begin{prop}\label{s(3)innersum}
    For $N_1 > 0$
    \begin{equation*}
        \sum_{n > N_1}  \psi \left( n \right) \chi_{d^{\ast}} \left( n \right)
        \ll_\varepsilon \left| d \right|^{1/4+ \varepsilon} N_1^{-1/2}.
    \end{equation*}
\end{prop}

\begin{proof}
    We define the function $g \left( n \right)$ by
    \begin{equation*}
        g \left( n \right)
        \coloneqq
        \sum_{n_1 n_2 = n} \psi \left( n_1 \right) \frac{\mu \left( n_2 \right)}{n_2}.
    \end{equation*}
    Recognizing that the function $n \mapsto \mu \left( n \right) n^{-1}$ is the Dirichlet inverse of the function $n \mapsto n^{-1}$, this definition directly yields the decomposition
    \begin{equation*}
        \psi \left( n \right)
        =
        \sum_{n_1 n_2 = n} \frac{g \left( n_1 \right)}{n_2}.
    \end{equation*}
    Hence, we have
    \begin{align*}
        \sum_{n > N_1}  \psi \left( n \right) \chi_{d^{\ast}} \left( n \right)
        &= \lim_{M \rightarrow \infty} \sum_{N_1 < n \le M} \chi_{d^{\ast}} \left( n \right) \sum_{n_1 n_2 = n} \frac{g \left( n_1 \right)}{n_2}\\
        &= \lim_{M \rightarrow \infty} \sum_{n_1 \le M} \chi_{d^{\ast}} \left( n_1 \right) g \left( n_1 \right) \sum_{N_1/{n_1} < n_2 \le M/{n_1}} \frac{\chi_{d^{\ast}} \left( n_2 \right)}{n_2}\\
        &\ll \lim_{M \rightarrow \infty} \sum_{n_1 \le M} \left| g \left( n_1 \right) \right| \left| \sum_{N_1/{n_1} < n_2 \le M/{n_1}} \frac{\chi_{d^{\ast}} \left( n_2 \right)}{n_2} \right|
    \end{align*}
    We now estimate the inner sum. By the P\'{o}lya-Vinogradov inequality, we have
    \begin{equation*}
        \sum_{n_2 < t} \chi_{d^{\ast}} \left( n_2 \right) \ll \left| d^\ast \right|^{1/2} \log {\left| d^\ast \right|} \ll_\varepsilon \left| d \right|^{1/2 + \varepsilon}
    \end{equation*}
    for any $t>0$. Applying partial summation to this yields
    \begin{equation*}
        \sum_{X_1 < n_2 \le X_2} \frac{\chi_{d^{\ast}} \left( n_2 \right)}{n_2}
        \ll_\varepsilon \frac{\left| d \right|^{1/2 + \varepsilon}}{X_1}
    \end{equation*}
    for any $0< X_1 \le X_2$. Thus, we have
    \begin{equation*}
        \sum_{N_1/n_1 < n_2 \le M/n_1} \frac{\chi_{d^{\ast}} \left( n_2 \right)}{n_2}
        \ll_\varepsilon \frac{n_1 \left| d \right|^{1/2 + \varepsilon}}{N_1}.
    \end{equation*}
    For $N_1/n_1 < \left| d \right|^{1/2}$, namely $n_1 > \left|d \right|^{-1/2} N_1$, we also obtain an alternative bound
    \begin{align*}
        \sum_{N_1/n_1 < n_2 \le M/n_1} \frac{\chi_{d^{\ast}} \left( n_2 \right)}{n_2}
        &=
        \sum_{N_1 /{n_1} < n_2 \le \min \left\{ \left|d \right|^{1/2} , M/n_1 \right\}} \frac{\chi_{d^{\ast}} \left( n_2 \right)}{n_2}
        +
        \sum_{\min \left\{ \left|d \right|^{1/2} , M/n_1 \right\} < n_2 \le M/ n_1} \frac{\chi_{d^{\ast}} \left( n_2 \right)}{n_2}\\
        &\ll_\varepsilon
        \sum_{N_1 /{n_1} < n_2 \le \left|d \right|^{1/2}} \frac{1}{n_2}
        +\frac{\left| d \right|^{1/2 + \varepsilon}}{\left|d \right|^{1/2}}
        \ll_\varepsilon \left|d \right|^\varepsilon
    \end{align*}
    Therefore, we obtain
    \begin{align*}
        \sum_{n > N_1}  \psi \left( n \right) \chi_{d^{\ast}} \left( n \right)
        &\ll_\varepsilon \frac{\left| d \right|^{1/2 + \varepsilon}}{N_1} \sum_{n_1 \le \left| d \right|^{-1/2} N_1} n_1 \left| g \left( n_1 \right) \right|
        + \lim_{M \rightarrow \infty} \left| d \right|^\varepsilon \sum_{\left| d \right|^{-1/2} N_1 < n_1 \le M} \left| g \left( n_1 \right) \right|\\
        &= \frac{\left| d \right|^{1/2 + \varepsilon}}{N_1} \sum_{n_1 \le \left| d \right|^{-1/2} N_1} n_1 \left| g \left( n_1 \right) \right|
        + \left| d \right|^\varepsilon \sum_{n_1 > \left| d \right|^{-1/2} N_1} \left| g \left( n_1 \right) \right|
    \end{align*}
    Since $g$ is defined as the Dirichlet convolution of multiplicative functions, it is also multiplicative. Evaluating $g \left( n \right)$ at prime powers yields
    \begin{equation*}
        g \left( p \right) = g \left( p^2 \right) = - \frac{1}{p \left( p+1 \right)} \ll \frac{1}{p^2},
        \quad
        g\left( p^j \right) = 0 ~\left( j \ge 3 \right). 
    \end{equation*}
    Thus, $g \left( k \right) = 0$ unless $k$ is cube-free. For any $X>0$, we have
    \begin{align*}
        \sum_{k \le X} k \left| g \left( k \right) \right|
        =
        \sum_{\substack{0< k_1 k_2^2 < X \\ k_1, k_2 \colon \textnormal{sqf.}  \\ \left( k_1 , k_2 \right) = 1}} k_1 k_2^2 \left| g \left( k_1 k_2^2 \right) \right|
        \ll \sum_{\substack{0< k_1 k_2^2 < X \\ k_1, k_2 \colon \textnormal{sqf.}  \\ \left( k_1 , k_2 \right) = 1}} \frac{1}{k_1}
        &\ll \sum_{0< k_1 < X} \frac{1}{k_1} \sum_{0< k_2 < \sqrt{X/k_1}} 1\\
        &\ll X^{1/2} \sum_{0< k_1 < X} \frac{1}{k_1^{3/2}}
        \ll X^{1/2}.
    \end{align*}
    By partial summation, this implies
    \begin{equation*}
        \sum_{n > X} \left| g \left( n \right) \right|
        = \sum_{n > X} \frac{n \left| g \left( n \right) \right|}{n}
        \ll X^{-1/2}
    \end{equation*}
    From these bounds with $X= \left| d \right|^{-1/2} N_1$, 
    \begin{equation*}
        \sum_{n > N_1}  \psi \left( n \right) \chi_{d^{\ast}} \left( n \right)
        \ll_\varepsilon \left|d \right|^{1/4 + \varepsilon} N_1^{-1/2}. 
    \end{equation*}
\end{proof}
From Table~\ref{wpd}, we have
\begin{equation*}
    \frac{W_\infty \left( \sigma_\infty , d \right)}{\zeta \left( 2 \right)} \delta_\sigma \left( d \right)
    \prod_{\substack{p \nmid 6 P_\sigma \\ p \mid d}} \frac{p}{p+1}
    =
    \begin{dcases}
        0 &\text{if~} r_\sigma \nmid d,\\
        O_\varepsilon \left( t_\sigma^{-1 + \varepsilon} \right) &\text{if~} r_\sigma \mid d.\\
    \end{dcases}
\end{equation*}
Applying this along with Proposition~\ref{s(3)innersum} yields
\begin{equation}\label{s(3)hyouka}
    S_{3} \left( N_1 ; \sigma , Y \right)
    \ll_\varepsilon 
    \sum_{\substack{d \colon \textnormal{fund.disc.}  \\ 3 \neq \left| d \right| < Y \\ r_\sigma \mid d}} \left| d \right|^{1/4 + \varepsilon} N_1^{-1/2} t_\sigma^{-1 + \varepsilon}
    \ll Y^{5/4 + \varepsilon} N_1^{-1/2} r_\sigma^{-1} t_\sigma^{-1 + \varepsilon}. 
\end{equation}

\subsection{The middle-range estimate}
Next, we estimate $S_{2} \left( N_0, N_1 ; \sigma , Y \right)$. We decompose $S_{2} \left( N_0, N_1 ; \sigma , Y \right)$ according to the sign of $d$ as $S_{2} \left( N_0, N_1 ; \sigma , Y \right) = S_{2}^+ \left( N_0, N_1 ; \sigma , Y \right) + S_{2}^- \left( N_0, N_1 ; \sigma , Y \right)$, where
\begin{align*}
    S_{2}^\pm \left( N_0, N_1 ; \sigma , Y \right)
    &= \sum_{\substack{d \colon \textnormal{fund.disc.}  \\ 0 < \pm d < Y \\ d \neq -3}} \frac{W_\infty \left( \sigma_\infty , d \right)}{\zeta \left( 2 \right)} \delta_\sigma \left( d \right) \prod_{\substack{p \nmid 6 P_\sigma \\ p \mid d}} \frac{p}{p+1}
    \sum_{N_0 \le n \le N_1}
    \psi \left( n \right) \chi_{d^{\ast}} \left( n \right)\\
    &= \sum_{\substack{d \colon \textnormal{fund.disc.}  \\ 0 < \pm d < Y \\ d \neq -3 \\ r_\sigma \mid d}} \frac{W_\infty \left( \sigma_\infty , d \right)}{\zeta \left( 2 \right)} \delta_\sigma \left( d \right) \prod_{\substack{p \nmid 6 P_\sigma \\ p \mid d}} \frac{p}{p+1}
    \sum_{N_0 \le n \le N_1}
    \psi \left( n \right) \chi_{d^{\ast}} \left( n \right). 
\end{align*}
For simplicity, we set
\begin{equation*}
    C_\sigma \left( d \right)
    \coloneqq
    \frac{W_\infty \left( \sigma_\infty , d \right)}{\zeta \left( 2 \right)} \delta_\sigma \left( d \right) \prod_{\substack{p \nmid 6 P_\sigma \\ p \mid d}} \frac{p}{p+1}.
\end{equation*}
Then, we can rewrite $S_{2}^\pm \left( N_0, N_1 ; \sigma , Y \right)$ as follows:
\begin{align*}
    S_{2}^\pm \left( N_0, N_1 ; \sigma , Y \right)
    &= \sum_{\substack{d \colon \textnormal{fund.disc.}  \\ 0 < \pm d < Y \\ d \neq -3 \\ r_\sigma \mid d}} \sum_{N_0 \le n \le N_1 } C_\sigma \left( d \right)
    \psi \left( n \right) \chi_{d^{\ast}} \left( n \right)\\
    &= \sum_{\substack{N_0 \le n \le N_1 \\ n \colon \textnormal{sqf.}}} \sum_{\substack{d \colon \textnormal{fund.disc.}  \\ 0 < \pm d < Y \\ d \neq -3 \\ r_\sigma \mid d}} \psi \left( n \right) C_\sigma \left( d \right)
    \chi_{d^{\ast}} \left( n \right)\\
    &=
    \begin{aligned}[t]
        &\sum_{\substack{N_0 \le n \le N_1 \\ n \colon \textnormal{sqf.odd}}} \sum_{\substack{r_ \sigma d' \colon \textnormal{fund.disc.}  \\ 0 < \pm d' < Y/ r_\sigma \\ 3 \nmid d'}}  \psi \left( n \right) C_\sigma \left( r_ \sigma d' \right) \left( \frac{-3 r_\sigma}{n} \right) \left( \frac{d'}{n} \right)\\
        &\quad- \sum_{\substack{N_0/2 \le n \le N_1/2 \\ n \colon \textnormal{sqf.odd}}} \sum_{\substack{r_ \sigma d' \colon \textnormal{fund.disc.}  \\ 0 < \pm d' < Y/r_\sigma \\ 3 \nmid d'}} \left( \frac{-3r_\sigma}{n} \right) \psi \left( 2n \right) \left( \frac{r_ \sigma d'}{2} \right) C_\sigma \left( r_ \sigma d' \right) \left( \frac{d'}{n} \right)\\
        &\quad+ \sum_{\substack{N_0 \le n \le N_1 \\ n \colon \textnormal{sqf.odd}}}  \sum_{\substack{3r_ \sigma d' \colon \textnormal{fund.disc.}  \\ 0 < \pm d' < Y/\left( 3r_\sigma \right) \\ r_ \sigma d' \neq -1}} \left( \frac{-r_\sigma}{n} \right) \psi \left( n \right)  C_\sigma \left( 3r_ \sigma d' \right) \left( \frac{d'}{n} \right)\\
        &\quad+ \sum_{\substack{N_0/2 \le n \le N_1/2 \\ n \colon \textnormal{sqf.odd}}} \sum_{\substack{3r_ \sigma d' \colon \textnormal{fund.disc.}  \\ 0 < \pm d' < Y/\left( 3r_\sigma \right) \\ r_ \sigma d' \neq -1}} \left( \frac{-r_\sigma}{n} \right) \psi \left( 2n \right) \left( \frac{r_ \sigma d'}{2} \right) C_\sigma \left( 3r_ \sigma d' \right) \left( \frac{d'}{n} \right)
    \end{aligned}
\end{align*}
To estimate these four sums simultaneously, we prove the following lemma. 

\begin{lem}\label{s(2)innersum}
    For any $1 \le X_0 \le X_1, Y > 0$, and any uniformly bounded sequences $\left( a_n \right)$ and $\left( b_d \right)$, we have
    \begin{equation*}
        \sum_{\substack{X_0 \le n \le X_1 \\ n \colon \textnormal{odd}}}
        \sum_{0 < \pm d < Y}
        a_n \psi \left( n \right) b_d \left( \frac{d}{n} \right)
        \ll_\varepsilon X_1^\varepsilon Y^{1/2 + \varepsilon} + X_0^{-1/2 + \varepsilon} Y^{1+ \varepsilon}. 
    \end{equation*}
\end{lem}

\begin{proof}
    If $Y \le 1$, then the sum is empty and the bound is trivial; we therefore assume $Y > 1$. If 
    
    Let $\mathbbm{1}_{\left[ X_0 , X_1 \right]}$ be the indicator function of the interval $\left[ X_0 , X_1 \right]$. Breaking up the sum over $n$ into dyadic intervals and applying Corollary~4 of \cite{hb} together with the bounds $a_n \psi \left( n \right) \ll n^{-1}$ and $b_d \ll 1$, we obtain
    \begin{align*}
        &\sum_{\substack{X_0 \le n \le X_1 \\ n \colon \textnormal{odd}}}
        \sum_{0 < \pm d < Y}
        a_n \psi \left( n \right) b_d \left( \frac{d}{n} \right)\\
        &= \sum_{\left\lfloor\log_2 X_0 \right\rfloor \le k \le \log_2 X_1} \sum_{2^k \le n < 2^{k+1}}
        \sum_{0 < \pm d < Y} \mathbbm{1}_{\left[ X_0 , X_1 \right]} \left( n \right) a_n \psi \left( n \right) b_d \left( \frac{d}{n} \right)\\
        &\ll_\varepsilon \sum_{\left\lfloor\log_2 X_0 \right\rfloor \le k \le \log_2 X_1} \frac{1}{2^k} \left( 2^{k+1} Y \right)^\varepsilon \left( 2^{k+1} Y^{1/2} + \left( 2^{k+1} \right)^{1/2} Y \right)\\
        &\ll_\varepsilon Y^{1/2 + \varepsilon} \sum_{\left\lfloor\log_2 X_0 \right\rfloor \le k \le \log_2 X_1} \left( 2^{\varepsilon} \right)^{k} + Y^{1+\varepsilon} \sum_{\left\lfloor\log_2 X_0 \right\rfloor \le k \le \log_2 X_1} \left( 2^{-1/2 + \varepsilon} \right)^k\\
        &\ll_\varepsilon X_1^\varepsilon Y^{1/2 + \varepsilon} + X_0^{-1/2 + \varepsilon} Y^{1+ \varepsilon}
\end{align*}
\end{proof}
By using the bound $C_\sigma \left( d \right) \ll_\varepsilon t_\sigma^{-1 + \varepsilon}$ and applying Lemma~\ref{s(2)innersum} to the four sums in the decomposition of $S_{2}^\pm \left( N_0, N_1 ; \sigma , Y \right)$ (replacing the lower bound $N_0/2$ by $\max \left\{ N_0 / 2 , 1 \right\}$, and noting that the sums with $N_1 / 2 < 1$ are empty), we obtain
\begin{align}
    S_{2} \left( N_0, N_1 ; \sigma , Y \right)
    &= S_{2}^+ \left( N_0, N_1 ; \sigma , Y \right)
    + S_{2}^- \left( N_0, N_1 ; \sigma , Y \right) \notag \\
    &\ll_\varepsilon
    Y^{1/2 + \varepsilon} N_1^\varepsilon r_\sigma^{-1/2} t_\sigma^{-1 + \varepsilon} + Y^{1+ \varepsilon} N_0^{-1/2 + \varepsilon} r_\sigma^{-1} t_\sigma^{-1 + \varepsilon}.\label{s(2)hyouka}
\end{align}

\subsection{The short-range estimate and the main term}
Finally, we estimate $S_{1} \left( N_0 ; \sigma , Y \right)$. We decompose $S_{1} \left( N_0 ; \sigma , Y \right)$ into its positive and negative parts as $S_{1} \left( N_0 ; \sigma , Y \right) = S_{1}^+ \left( N_0 ; \sigma , Y \right) + S_{1}^- \left( N_0 ; \sigma , Y \right)$, where
\begin{equation*}
    S_{1}^\pm \left( N_0 ; \sigma , Y \right)
    = \sum_{\substack{d \colon \textnormal{fund.disc.}  \\ 0 < \pm d < Y \\ d \neq -3}} \frac{W_\infty \left( \sigma_\infty , d \right)}{\zeta \left( 2 \right)} \delta_\sigma \left( d \right) \prod_{\substack{p \nmid 6 P_\sigma \\ p \mid d}} \frac{p}{p+1}
    \sum_{n < N_0}
    \psi \left( n \right) \chi_{d^{\ast}} \left( n \right).
\end{equation*}
We set
\begin{equation*}
    r \left( \sigma , d,n \right)
    \coloneqq
    \delta_\sigma \left( d \right)
    \psi \left( n \right) \chi_{d^{\ast}} \left( n \right)
    \prod_{\substack{p \nmid 6 P_\sigma \\ p \mid d}} \frac{p}{p+1}
\end{equation*}
for all fundamental discriminants $d$ (including $d = -3$). Since $r \left( \sigma , 1,n \right) \ll \psi \left( n \right) \ll n^{-1}$ and $r \left( \sigma , -3,n \right) \ll \psi \left( n \right) \ll n^{-1}$, their contributions to the sum are bounded by $O \left( \log {N_0} \right)$. Thus we have
\begin{align*}
    S_{1}^+ \left( N_0 ; \sigma , Y \right)
    &=
    \begin{dcases}
        \frac{1}{6\zeta \left( 2 \right)} \sum_{\substack{d \colon \textnormal{fund.disc.}  \\ 0 < d < Y}} \sum_{n < N_0} r \left( \sigma , d,n \right) + O \left( \log {N_0} \right) &\text{if}~  \R^3 \in \sigma_\infty,\\
        0 &\text{if}~  \R^3 \notin \sigma_\infty,
    \end{dcases}
    \\
    S_{1}^- \left( N_0 ; \sigma , Y \right)
    &= 
    \begin{dcases}
        \frac{1}{2 \zeta \left( 2 \right)} \sum_{\substack{d \colon \textnormal{fund.disc.}  \\ 0 < -d < Y}} \sum_{n < N_0} r \left( \sigma , d,n \right)
        + O \left( \log {N_0} \right) &\text{if}~  \R \times \C \in \sigma_\infty,\\
        0 &\text{if}~  \R \times \C \notin \sigma_\infty,
    \end{dcases}
\end{align*}
Hence, it suffices to estimate the sum
\begin{equation*}
    \sum_{\substack{d \colon \textnormal{fund.disc.}  \\ 0 < \pm d < Y}} \sum_{n < N_0} r \left( \sigma , d,n \right)
    = \sum_{n < N_0} \sum_{\substack{d \colon \textnormal{fund.disc.}  \\ 0 < \pm d < Y}} r \left( \sigma , d,n \right)
    = \sum_{n < N_0} \sum_{\substack{d \colon \textnormal{fund.disc.}  \\ 0 < \pm d < Y \\ r_\sigma \mid d}} r \left( \sigma , d,n \right).
\end{equation*}

By decomposing the fundamental discriminant $d$ as $2^a 3^b r_\sigma m$, where $a \in \left\{ 0,2,3 \right\}$, $b \in \left\{ 0,1 \right\}$, and $\left( m , 6 r_\sigma \right) = 1$, we express the sum over $d$ as
\begin{align*}
    &\sum_{\substack{d \colon \textnormal{fund.disc.}  \\ 0 < \pm d < Y \\ r_\sigma \mid d}} r \left( \sigma , d,n \right) \\
    &= \sum_{\substack{ a \in \left\{ 0,2,3 \right\} \\ b \in \left\{ 0,1 \right\} }}
    \sum_{\substack{0 < \pm m < 2^{-a} 3^{-b} r_\sigma^{-1} Y \\  \left( m , 6r_\sigma \right) = 1 \\ 2^a 3^b r_\sigma m \colon \textnormal{fund.disc.}}}
    \delta_\sigma \left( 2^a 3^b r_\sigma m \right)
    \psi \left( n \right) \chi_{-2^a 3^{1-b} r_\sigma m} \left( n \right)
    \prod_{\substack{p \nmid 6 P_\sigma \\ p \mid 2^a 3^b r_\sigma m}} \frac{p}{p+1} \\
    &= \sum_{\substack{ a \in \left\{ 0,2,3 \right\} \\ b \in \left\{ 0,1 \right\} }}
    \left( \frac{-2^a 3^{1-b} r_\sigma}{n} \right)
    \sum_{\substack{0 < \pm m < 2^{-a} 3^{-b} r_\sigma^{-1} Y \\  \left( m , 6 r_\sigma \right) = 1 \\ 2^a 3^b r_\sigma m \colon \textnormal{fund.disc.}}}
    \delta_\sigma \left( 2^a 3^b r_\sigma m \right)
    \psi \left( n \right) \left( \frac{m}{n} \right)
    \prod_{\substack{p \nmid u_\sigma t_\sigma \\ p \mid m}} \frac{p}{p+1}. 
\end{align*}
Observe that for a given $\sigma$ and fixed $a \in \left\{ 0,2,3 \right\}, b \in \left\{ 0,1 \right\}$, the value of $\delta_\sigma \left( 2^a 3^b r_\sigma m \right)$ for $m$ appearing in the above sum is entirely determined by the values of $\left( m /p \right)$ for each prime $p \mid 6 u_\sigma t_\sigma$. 
We define $\mathcal{A}_\sigma$ to be the set of all mappings from the set of prime divisors of $6 u_\sigma t_\sigma$ to $\left\{ -1 , 0 , 1 \right\}$. For each $\phi \in \mathcal{A}_\sigma$, we define $\mathbb{Z}_\phi$ to be the set of all integers $m$ such that $(m/p) = \phi \left( p \right)$ for all primes $p \mid 6 u_\sigma t_\sigma$. We let $\mathbbm{1}_\phi$ be the indicator function of $\mathbb{Z}_\phi$. It can be explicitly written as
\begin{equation}\label{1phim}
    \mathbbm{1}_\phi \left( m \right)
    = \prod_{\substack{p \mid 6 u_\sigma t_\sigma \\ \phi \left( p \right) = 0}}
    \left( 1- \left( \frac{m}{p} \right)^2 \right)
    \prod_{\substack{p \mid 6 u_\sigma t_\sigma \\ \phi \left( p \right) \neq 0}}
    \frac{1}{2} \left( \left( \frac{m}{p} \right)^2 + \phi \left( p \right) \left( \frac{m}{p} \right) \right).
\end{equation}
Using this, we can decompose the sum over $m$ according to $\phi \in \mathcal{A}_\sigma$ as follows:
\begin{align*}
    &\sum_{\substack{0 < \pm m < 2^{-a} 3^{-b} r_\sigma^{-1} Y \\  \left( m , 6r_\sigma \right) = 1 \\ 2^a 3^b r_\sigma m \colon \textnormal{fund.disc.}}}
    \delta_\sigma \left( 2^a 3^b r_\sigma m \right)
    \psi \left( n \right) \left( \frac{m}{n} \right)
    \prod_{\substack{p \nmid u_\sigma t_\sigma \\ p \mid m}} \frac{p}{p+1} \\
    &= \sum_{\phi \in \mathcal{A}_\sigma}
    \delta_\sigma \left( a,b,\phi \right)
    \sum_{\substack{0 < \pm m < 2^{-a} 3^{-b} r_\sigma^{-1} Y \\  \left( m , 6r_\sigma \right) = 1 \\ 2^a 3^b r_\sigma m \colon \textnormal{fund.disc.}}}
    \mathbbm{1}_\phi \left( m \right)
    \psi \left( n \right) \left( \frac{m}{n} \right)
    \prod_{\substack{p \nmid u_\sigma t_\sigma \\ p \mid m}} \frac{p}{p+1} \\
    &= \sum_{\phi \in \mathcal{A}_\sigma}
    \delta_\sigma \left( a,b,\phi \right)
    \sum_{0 < \pm m < 2^{-a} 3^{-b} r_\sigma^{-1} Y}
    \mathbbm{1}_{a,b}^\sigma \left( m \right)
    \mathbbm{1}_\phi \left( m \right) 
    \psi \left( n \right) \left( \frac{m}{n} \right)
    \prod_{\substack{p \nmid u_\sigma t_\sigma \\ p \mid m}} \frac{p}{p+1}.
\end{align*}
Here, $\mathbbm{1}_{a,b}^\sigma$ is the indicator function of the set of squarefree integers $m$ such that $\left( m,6 r_\sigma \right) =1$ and $2^a 3^b r_\sigma m$ is a fundamental discriminant. Furthermore, $\delta_\sigma \left( a,b,\phi \right)$ denotes the value of $\delta_\sigma \left( 2^a 3^b r_\sigma m \right)$ for any $m \in \mathbb{Z}_\phi$ satisfying $\mathbbm{1}_{a,b}^\sigma \left( m \right) = 1$, which is well-defined. In terms of Dirichlet characters, $\mathbbm{1}_{a,b}^\sigma \left( m \right)$ can be explicitly written as 
\begin{equation}\label{1abm}
    \mathbbm{1}_{a,b}^\sigma \left( m \right)
    \coloneqq
    \mu^2 \left( r_\sigma \left| m \right| \right) \times
    \begin{dcases}
        \frac{1}{2} \left( \chi^2_{-4} \left( m \right) + \chi_{-4} \left( r_\sigma m \right) \right) \chi^2_{-3} \left( m \right)  &\text{if}~ \left( a, b \right) = \left( 0,0 \right) , \left( 2,1 \right),\\
        \frac{1}{2} \left( \chi^2_{-4} \left( m \right) - \chi_{-4} \left( r_\sigma m \right) \right) \chi^2_{-3} \left( m \right)  &\text{if}~ \left( a, b \right) = \left( 0,1 \right) , \left( 2,0 \right),\\
        \chi^2_{-4} \left( m \right) \chi^2_{-3} \left( m \right) &\text{if}~ \left( a, b \right) = \left( 3,0 \right) , \left( 3,1 \right).
    \end{dcases}
\end{equation}

From \eqref{1phim} and \eqref{1abm}, $\mathbbm{1}_{a,b}^\sigma \left( m \right) \mathbbm{1}_\phi \left( m \right)$ can be expanded into a finite linear combination of Dirichlet characters. We define $\mathcal{X}_\sigma$ to be the set of all real Dirichlet characters whose moduli divide $24 u_\sigma t_\sigma$. Then, we can write
\begin{equation*}
    \mathbbm{1}_{a,b}^\sigma \left( m \right) \mathbbm{1}_\phi \left( m \right)
    = \mu^2 \left( r_\sigma \left| m \right| \right) \sum_{\chi \in \mathcal{X}_\sigma} c_\chi^\sigma \left( a,b,\phi \right) \chi \left( m \right)
\end{equation*}
for some coefficients $c_\chi^\sigma \left( a,b,\phi \right)$. Furthermore, it is easy to see that $\left| c_\chi^\sigma \left( a,b,\phi \right) \right| \le 1$. Additionally, for fixed $a$, $b$, and $\phi$, the number of characters $\chi \in \mathcal{X}_\sigma$ for which $c_\chi^\sigma \left( a,b,\phi \right) \neq 0$ is at most $2^{\omega \left( 6 u_\sigma t_\sigma \right) + 1}$. 
Therefore, we have
\begin{align}
    &\sum_{\substack{d \colon \textnormal{fund.disc.}  \\ 0 < \pm d < Y}} \sum_{n < N_0} r \left( \sigma , d,n \right)\notag\\
    &=
    \sum_{\substack{ a \in \left\{ 0,2,3 \right\} \\ b \in \left\{ 0,1 \right\} \\ \phi \in \mathcal{A}_\sigma \\ \chi \in \mathcal{X}_\sigma}}
    \delta_\sigma \left( a,b,\phi \right)
    c_\chi^\sigma \left( a,b,\phi \right)
    \sum_{n < N_0} \psi \left( n \right)
    \left( \frac{-2^a 3^{1-b} r_\sigma}{n} \right)
    T^\pm_\sigma \left( \frac{Y}{2^a 3^b r_\sigma} , \left( \frac{\cdot}{n} \right) \chi \right),\label{sigsigr}
\end{align}
where for $X > 0$ and real Dirichlet character $\chi$, 
\begin{equation*}
    T^\pm_\sigma \left( X , \chi \right)
    \coloneqq
    \sum_{0 < \pm m < X}
    \mu^2 \left( r_\sigma \left| m \right| \right)
    \chi \left( m \right)
    \prod_{\substack{p \nmid u_\sigma t_\sigma \\ p \mid m}} \frac{p}{p+1}.
\end{equation*}
We estimate this sum in the following proposition. 

\begin{prop}\label{sxchi}
    For $X > 0$ and a real Dirichlet character $\chi$ modulo $q$, we have
    \begin{enumerate}
        \item if $\chi$ is principal, we have
        \begin{equation*}
            T^\pm_\sigma \left( X , \chi \right) =
            a_\sigma \left( \chi \right) X + O_\varepsilon \left( q^{\varepsilon} X^{1/2} r_\sigma^\varepsilon \right),
        \end{equation*}
        where
        \begin{equation*}
            0 < a_\sigma \left( \chi \right)
            = \frac{\varphi \left( q \right)}{q}
            \prod_{\substack{p \mid r_\sigma \\ p \nmid q}} \left( 1 - \frac{1}{p} \right)
            \prod_{\substack{p \mid u_\sigma t_\sigma \\ p \nmid q}} \left( 1 - \frac{1}{p^2} \right)
            \prod_{p \nmid qP_\sigma} \left( 1 - \frac{2}{p \left( p+1 \right)}\right)
            \le 1.
        \end{equation*}
        The main term coefficient $a_\sigma \left( \chi \right)$ is common to both signs. 
        \item if $\chi$ is not principal, we have
        \begin{equation*}
            T^\pm_\sigma \left( X , \chi \right) 
            \ll_\varepsilon q^{1/4 + \varepsilon} X^{1/2} r_\sigma^\varepsilon.
        \end{equation*}
    \end{enumerate}
\end{prop}

\begin{proof}
    If $0 < X \le 1$, then $T^\pm_\sigma \left( X , \chi \right) = 0$, and $0 < a_\sigma \left( \chi \right) X \le X^{1/2}$ when $\chi$ is principal, so the claim is trivial. We therefore assume $X > 1$. Since $T^-_\sigma \left( X , \chi \right) = \chi \left( -1 \right) T^+_\sigma \left( X , \chi \right)$, it suffices to consider only $T^+_\sigma \left( X , \chi \right)$. 
    We define
    \begin{equation*}
        \theta_\sigma \left( m \right)
        \coloneqq
        \mu^2 \left( r_\sigma m \right)
        \prod_{\substack{p \nmid u_\sigma t_\sigma \\ p \mid m}} \frac{p}{p+1}.
    \end{equation*}
    Then, by the M\"{o}bius inversion formula, we obtain
    \begin{align*}
        T^+_\sigma \left( X , \chi \right)
        &=
        \sum_{0 < m < X}
        \chi \left( m \right)
        \sum_{m_1 m_2 = m} \left( \theta_\sigma \ast \mu \right) \left( m_1 \right)\\
        &=
        \sum_{0 < m_1 < X} \chi \left( m_1 \right) \left( \theta_\sigma \ast \mu \right) \left( m_1 \right) \sum_{0 < m_2 < X/{m_1}} \chi \left( m_2 \right)\\
        &=
        \sum_{0 < m_1 < X} \chi \left( m_1 \right) \left( \theta_\sigma \ast \mu \right) \left( m_1 \right) \sum_{0 < m_2 < X/{m_1}} \chi \left( m_2 \right),
    \end{align*}
    where $\ast$ denotes the Dirichlet convolution. Since $\theta_\sigma$ is multiplicative, $\theta_\sigma \ast \mu$ is also multiplicative. Its values at prime powers $p^j$ vanish for $j \ge 3$, and for $j = 1, 2$, they are given by
    \begin{equation}\label{thetamuconv}
        \left( \theta_\sigma \ast \mu \right) \left( p \right)
        =
        \begin{dcases}
            -1 &\text{if}~ p \mid r_\sigma,\\
            0 &\text{if}~ p \mid u_\sigma t_\sigma,\\
            - \frac{1}{p+1} &\text{if}~ p \nmid P_\sigma,
        \end{dcases}
        \quad\quad
        \left( \theta_\sigma \ast \mu \right) \left( p^2 \right)
        =
        \begin{dcases}
            0 &\text{if}~ p \mid r_\sigma,\\
            -1 &\text{if}~ p \mid u_\sigma t_\sigma,\\
            -\frac{p}{p+1} &\text{if}~ p \nmid P_\sigma.
        \end{dcases}
    \end{equation}
    It follows that $\left| \left( \theta_\sigma \ast \mu \right) \left( p \right) \right| \le \left( p,r_\sigma \right) p^{-1}$ and $\left| \left( \theta_\sigma \ast \mu \right) \left( p^2 \right) \right| \le 1$. Using these bounds, we can estimate the average of $\left| \left( \theta_\sigma \ast \mu \right) \left( k \right) \right|$ as follows:
    \begin{align*}
        \sum_{0< k < X} \left| \left( \theta_\sigma \ast \mu \right) \left( k \right) \right|
        =
        \sum_{\substack{0< k_1 k_2^2 < X \\ k_1, k_2 \colon \textnormal{sqf.}  \\ \left( k_1 , k_2 \right) = 1}} \left| \left( \theta_\sigma \ast \mu \right) \left( k_1 k_2^2 \right) \right|
        &\ll
        \sum_{\substack{0< k_1 k_2^2 < X \\ k_1, k_2 \colon \textnormal{sqf.}  \\ \left( k_1 , k_2 \right) = 1}} \frac{\left( k_1 , r_\sigma \right)}{k_1}\\
        &\ll
        \sum_{k_1 = 1}^\infty \frac{\left( k_1 , r_\sigma \right)}{k_1}
        \sum_{0< k_2 < \sqrt{X/{k_1}}} 1\\
        &\ll
        X^{1/2} \sum_{k_1 = 1}^\infty \frac{\left( k_1 , r_\sigma \right)}{k_1^{3/2}}\\
        &=
        X^{1/2} \zeta \left( \frac{3}{2} \right) \prod_{p \mid r_\sigma} \left( 1 + \frac{p-1}{p^{3/2}} \right)\\
        &\ll_\varepsilon X^{1/2} r_\sigma^\varepsilon. 
    \end{align*}
    By partial summation, this also yields
    \begin{equation*}
        \sum_{X_0 < k < X_1} \frac{\left| \left( \theta_\sigma \ast \mu \right) \left( k \right) \right|}{k}
        \ll_\varepsilon X_0^{-1/2} r_\sigma^\varepsilon.
    \end{equation*}
    We divide our estimation into two cases depending on whether $\chi$ is principal or not. 
    \begin{enumerate}
        \item \textbf{The case where $\chi$ is not principal. }
        By the P\'{o}lya-Vinogradov inequality and the trivial bound, we have
        \begin{align*}
            \sum_{0 < m_2 < X/{m_1}} \chi \left( m_2 \right)
            &\ll q^{1/2} \log q \ll_\varepsilon q^{1/2 + \varepsilon},\\
            \sum_{0 < m_2 < X/{m_1}} \chi \left( m_2 \right)
            &\ll \frac{X}{m_1}. 
        \end{align*}
        Therefore, we obtain
        \begin{align*}
            T^+_\sigma \left( X , \chi \right)
            &= \sum_{0 < m_1 < X} \chi \left( m_1 \right) \left( \theta_\sigma \ast \mu \right) \left( m_1 \right) \sum_{0 < m_2 < X/{m_1}} \chi \left( m_2 \right)\\
            &\ll q^{1/2 + \varepsilon} \sum_{0 < m_1 < Xq^{-1/2}} \left| \left( \theta_\sigma \ast \mu \right) \left( m_1 \right) \right|
            +
            X \sum_{Xq^{-1/2} < m_1 < X} \frac{\left| \left( \theta_\sigma \ast \mu \right) \left( m_1 \right) \right|}{m_1}\\
            &\ll_\varepsilon q^{1/4 + \varepsilon} X^{1/2} r_\sigma^\varepsilon.
        \end{align*}
        \item \textbf{The case where $\chi$ is principal. }
        Using the estimate
        \begin{align*}
            \sum_{0 < m_2 < X/{m_1}} \chi \left( m_2 \right)
            = \frac{\varphi \left( q \right)}{q} \cdot \frac{X}{m_1} + O_\varepsilon \left( q^\varepsilon \right),
        \end{align*}
        we obtain
        \begin{align*}
            T^+_\sigma \left( X , \chi \right)
            &= \sum_{0 < m_1 < X} \chi \left( m_1 \right) \left( \theta_\sigma \ast \mu \right) \left( m_1 \right) \sum_{0 < m_2 < X/{m_1}} \chi \left( m_2 \right)\\
            &=
            \begin{aligned}[t]
                \frac{\varphi \left( q \right)}{q} X &\sum_{m_1 = 1}^\infty \frac{\chi \left( m_1 \right) \left( \theta_\sigma \ast \mu \right) \left( m_1 \right)}{m_1}\\
                &+ O \left( \frac{\varphi \left( q \right)}{q} X \sum_{m_1 >X} \frac{\left| \left( \theta_\sigma \ast \mu \right) \left( m_1 \right) \right|}{m_1} \right)
                + O_\varepsilon \left( q^\varepsilon \sum_{0 < m_1 < X} \left| \left( \theta_\sigma \ast \mu \right) \left( m_1 \right) \right| \right)
            \end{aligned}
            \\
            &= 
            \frac{\varphi \left( q \right)}{q} X \sum_{m_1 = 1}^\infty \frac{\chi \left( m_1 \right) \left( \theta_\sigma \ast \mu \right) \left( m_1 \right)}{m_1}
            + O_\varepsilon \left( q^{\varepsilon} X^{1/2} r_\sigma^\varepsilon \right). 
        \end{align*}
        By \eqref{thetamuconv}, we also have
        \begin{align*}
            &\frac{\varphi \left( q \right)}{q} \sum_{m_1 = 1}^\infty \frac{\chi \left( m_1 \right) \left( \theta_\sigma \ast \mu \right) \left( m_1 \right)}{m_1}\\
            &= \frac{\varphi \left( q \right)}{q}
            \prod_{p \mid r_\sigma} \left( 1 - \frac{\chi \left( p \right)}{p} \right)
            \prod_{p \mid u_\sigma t_\sigma} \left( 1 - \frac{\chi \left( p^2 \right)}{p^2} \right)
            \prod_{p \nmid P_\sigma} \left( 1 - \frac{\chi \left( p \right)}{p \left( p+1 \right)} - \frac{\chi \left( p^2 \right)}{p\left( p+1 \right)} \right)\\
            &= \frac{\varphi \left( q \right)}{q}
            \prod_{\substack{p \mid r_\sigma \\ p \nmid q}} \left( 1 - \frac{1}{p} \right)
            \prod_{\substack{p \mid u_\sigma t_\sigma \\ p \nmid q}} \left( 1 - \frac{1}{p^2} \right)
            \prod_{p \nmid qP_\sigma} \left( 1 - \frac{2}{p \left( p+1 \right)}\right).
        \end{align*}
    \end{enumerate}
    This completes the proof. 
\end{proof}
For convenience, we extend the definition of $a_\sigma \left( \chi \right)$ to all real Dirichlet characters by setting $a_\sigma \left( \chi \right) =0$ if $\chi$ is not principal. Then, for any $X>0$ and for any real Dirichlet character $\chi$ modulo $q$, Proposition~\ref{sxchi} implies that the asymptotic formula
\begin{equation*}
    T^\pm_\sigma \left( X , \chi \right) =
    a_\sigma \left( \chi \right) X + O_\varepsilon \left( q^{1/4+ \varepsilon} X^{1/2} r_\sigma^\varepsilon \right)
\end{equation*}
holds. 

Note that for any $\chi \in \mathcal{X}_\sigma$ and any squarefree positive integer $n$, the modulus of $\left( \frac{\cdot}{n} \right) \chi$ is $\ll n u_\sigma t_\sigma$. Furthermore, for a fixed $\chi$, there is at most one $n$ among all squarefree positive integers (not restricted to $n < N_0$) for which $\left( \frac{\cdot}{n} \right) \chi$ is principal. This implies that $a_\sigma \left( \left( \frac{\cdot}{n} \right) \chi \right)$ is non-zero for at most one such $n$. Using these facts and the bound $0 \le \psi \left( n \right) \le n^{-1}$, the inner sum over $n$ in \eqref{sigsigr} is estimated as follows:
\begin{align*}
    &\sum_{n < N_0} \psi \left( n \right)
    \left( \frac{- 2^a 3^{1-b} r_\sigma}{n} \right)
    T^\pm_\sigma \left( \frac{Y}{2^a 3^b r_\sigma} , \left( \frac{\cdot}{n} \right) \chi \right)\\
    &= 
    \sum_{n < N_0} \psi \left( n \right)
    \left( \frac{- 2^a 3^{1-b} r_\sigma}{n} \right) a_\sigma \left( \left( \frac{\cdot}{n} \right) \chi \right) \frac{Y}{2^a 3^b r_\sigma}
    + O_\varepsilon \left( \sum_{n < N_0} \psi \left( n \right)
    \left( n u_\sigma t_\sigma \right)^{1/4+ \varepsilon} \left( \frac{Y}{r_\sigma} \right)^{1/2} r_\sigma^\varepsilon \right)\\
    &= 
    \begin{aligned}[t]
        \sum_{n=1}^\infty \psi \left( n \right)
        \left( \frac{- 2^a 3^{1-b} r_\sigma}{n} \right) a_\sigma \left( \left( \frac{\cdot}{n} \right) \chi \right) \frac{Y}{2^a 3^b r_\sigma}
        + O \left( \sum_{n \ge N_0} \psi \left( n \right)
        \left| a_\sigma \left( \left( \frac{\cdot}{n} \right) \chi \right) \right| \frac{Y}{r_\sigma} \right)\\
        + O_\varepsilon \left(  Y^{1/2} u_\sigma^{1/4+ \varepsilon} r_\sigma^{-1/2 + \varepsilon} t_\sigma^{1/4+ \varepsilon} \sum_{n < N_0} n^{-3/4 + \varepsilon} \right)
    \end{aligned}
    \\
    &=
    \begin{aligned}[t]
        \sum_{n=1}^\infty \psi \left( n \right)
        \left( \frac{- 2^a 3^{1-b} r_\sigma}{n} \right) &a_\sigma \left( \left( \frac{\cdot}{n} \right) \chi \right) \frac{Y}{2^a 3^b r_\sigma}\\
        &+ O_\varepsilon \left( YN_0^{-1} r_\sigma^{-1} + Y^{1/2} N_0^{1/4 + \varepsilon} u_\sigma^{1/4+ \varepsilon} r_\sigma^{-1/2 + \varepsilon} t_\sigma^{1/4+ \varepsilon} \right).
    \end{aligned}
\end{align*}
Recalling that the number of elements in $\mathcal{A}_\sigma$ is $\ll 3^{\omega \left( 6 u_\sigma t_\sigma \right)} \ll_\varepsilon u_\sigma^\varepsilon t_\sigma^\varepsilon$, that for each $a$, $b$, and $\phi$, the number of $\chi \in \mathcal{X}_\sigma$ such that $c_\chi^\sigma \left( a,b,\phi \right) \neq 0$ is $\ll 2^{\omega \left( 6 u_\sigma t_\sigma \right) + 1} \ll_\varepsilon u_\sigma^\varepsilon t_\sigma^\varepsilon$, and that 
\begin{equation*}
    \delta_\sigma \left( a,b,\phi \right)
    c_\chi^\sigma \left( a,b,\phi \right)
    \ll_\varepsilon t_\sigma^{-1 + \varepsilon}, 
\end{equation*}
we deduce that there exists a constant $A' \left( \sigma \right) \ll_\varepsilon u_\sigma^\varepsilon r_\sigma^{-1} t_\sigma^{-1 + \varepsilon}$ such that
\begin{equation}\label{s(1)hyouka}
    S_{1} \left( N_0 ; \sigma , Y \right)
    = A' \left( \sigma \right) Y + O_\varepsilon \left( YN_0^{-1} u_\sigma^\varepsilon r_\sigma^{-1} t_\sigma^{-1 + \varepsilon}
    + Y^{1/2} N_0^{1/4 + \varepsilon} u_\sigma^{1/4+ \varepsilon} r_\sigma^{-1/2 + \varepsilon} t_\sigma^{- 3/4+ \varepsilon} \right). 
\end{equation}

\subsection{Completion of the proof}
With the estimations of $S_{1} \left( N_0 ; \sigma , Y \right)$, $S_{2} \left( N_0 , N_1 ; \sigma , Y \right)$, and $S_{3} \left( N_1 ; \sigma , Y \right)$ complete, we are now ready to bound the total sum $S \left( \sigma, Y \right)$. 
\begin{proof}
Combining the estimates \eqref{s(3)hyouka}, \eqref{s(2)hyouka}, and \eqref{s(1)hyouka}, we can estimate
\begin{equation*}
    S \left( \sigma, Y \right)
    = S_{1} \left( N_0 ; \sigma , Y \right)
    + S_{2} \left( N_0 , N_1 ; \sigma , Y \right)
    + S_{3} \left( N_1 ; \sigma , Y \right)
    = A' \left( \sigma \right) Y + E,
\end{equation*}
where
\begin{align*}
    E \ll_\varepsilon
    Y^{5/4 + \varepsilon} &N_1^{-1/2} r_\sigma^{-1} t_\sigma^{-1 + \varepsilon} 
    + Y^{1/2 + \varepsilon} N_1^\varepsilon r_\sigma^{-1/2} t_\sigma^{-1 + \varepsilon}\\
    &+ Y^{1+ \varepsilon} N_0^{-1/2 + \varepsilon} u_\sigma^\varepsilon r_\sigma^{-1} t_\sigma^{-1 + \varepsilon}
    + Y^{1/2} N_0^{1/4 + \varepsilon} u_\sigma^{1/4+ \varepsilon} r_\sigma^{-1/2 +\varepsilon} t_\sigma^{- 3/4+ \varepsilon}.
\end{align*}
Assuming $Y \ge u_\sigma^{1/2} r_\sigma t_\sigma^{1/2}$, we choose $N_0 = Y^{2/3} u_\sigma^{-1/3} r_\sigma^{-2/3} t_\sigma^{-1/3} \ge 1$ and $N_1 = Y^{7/6}$. This yields
\begin{equation*}
    E \ll_\varepsilon Y^{2/3 + \varepsilon} u_\sigma^{1/6 + \varepsilon} r_\sigma^{-2/3 + \varepsilon} t_\sigma^{-5/6 + \varepsilon}
    \ll_\varepsilon Y^{2/3 + \varepsilon} u_\sigma^{1/6} r_\sigma^{-2/3} t_\sigma^{-5/6}.
\end{equation*}
Here, since
\begin{equation*}
    r \left( \sigma , d \right) =
    \begin{dcases}
        0 &\text{if~} r_\sigma \nmid d,\\
        O_\varepsilon \left( \left| d \right|^\varepsilon t_\sigma^{-1 + \varepsilon} \right) &\text{if~} r_\sigma \mid d,
    \end{dcases}
\end{equation*}
it follows that
\begin{equation}\label{ravejimei}
    S \left( \sigma, Y \right)
    = \sum_{\substack{d \colon \textnormal{fund.disc.}  \\ 3 \neq \left| d \right| < Y}} r \left( \sigma , d \right)
    \ll_\varepsilon \sum_{\substack{d \colon \textnormal{fund.disc.}  \\ 3 \neq \left| d \right| < Y \\ r_\sigma \mid d}} \left| d \right|^\varepsilon t_\sigma^{-1 + \varepsilon}
    \ll Y^{1+ \varepsilon} r_\sigma^{-1} t_\sigma^{-1 + \varepsilon}.
\end{equation}
Hence, in the case $Y < u_\sigma^{1/2} r_\sigma t_\sigma^{1/2}$ as well, we have
\begin{align*}
    S \left( \sigma, Y \right) - A' \left( \sigma \right) Y
    \ll_\varepsilon Y^{1+ \varepsilon} u_\sigma^\varepsilon r_\sigma^{-1} t_\sigma^{-1 + \varepsilon}
    &=
    Y^{2/3 + 3 \varepsilon} u_\sigma^{1/6} r_\sigma^{-2/3} t_\sigma^{-5/6} \left( \frac{Y}{u_\sigma^{1/2} t_\sigma^{1/2}} \right)^{1/3 - 2 \varepsilon} r_\sigma^{-1/3}\\
    &\ll_\varepsilon Y^{2/3 + \varepsilon} u_\sigma^{1/6} r_\sigma^{-2/3} t_\sigma^{-5/6}.
\end{align*}
This completes the proof of Theorem~\ref{averd}. 
\end{proof}

\section{Estimates for the two-parameter counting function}\label{ponyz}
In this section, we prove Theorem~\ref{nyz}. We also show that the coefficient of the main term in Theorem~\ref{averd} coincides with the coefficient of the main term in Proposition~\ref{c1}, that is, $A \left( \sigma \right) = A' \left( \sigma \right)$. 

Combining the results from the previous sections, we now give the proof of Theorem~\ref{nyz}. We note that $A \left( \sigma \right) = A' \left( \sigma \right)$ is also shown in this proof. 

\begin{proof}[Proof of Theorem~\textnormal{\ref{nyz}}]
    By Theorem~\ref{btta} and Proposition~\ref{c1}, we obtain
    \begin{align*}
        &N \left( \sigma ; Y, Z \right)\\
        &= \sum_{\substack{f \colon 3\text{-adm.} \\ f< Z}} \Nfixf{Y}
        - \Nfixdpuresig{Z}{\sigma}\\
        &= \sum_{\substack{f \colon 3\text{-adm.} \\ f< Z}} C_1 \left( \sigma , f \right) Y + \sum_{\substack{f \colon 3\text{-adm.} \\ f < Z}} C_2 \left( \sigma , f \right) Y^{5/6}
        + \sum_{\substack{f \colon 3\text{-adm.} \\ f< Z}} E^f \left( \sigma , Y \right) + O_\varepsilon \left( Z^{1+\varepsilon} \right)\\
        &= A \left( \sigma \right) YZ + O_\varepsilon \left( YZ^{1/2 + \varepsilon} u_\sigma^\varepsilon r_\sigma^{-1 + \varepsilon} t_\sigma^{-1/2} +  Y^{5/6} Z^{2/3} r_\sigma^{-1 + \varepsilon} t_\sigma^{-1}
        + Y^{2/3 + \varepsilon} Z^{4/3 + \varepsilon} u_\sigma^{2/3} r_\sigma^{2/3} \right)\\
        &= A \left( \sigma \right) YZ + O_\varepsilon \left( YZ^{1/2 + \varepsilon} u_\sigma^\varepsilon r_\sigma^{-1 + \varepsilon} t_\sigma^{-1/2} + Y^{2/3 + \varepsilon} Z^{4/3 + \varepsilon} u_\sigma^{2/3} r_\sigma^{2/3} \right), 
    \end{align*}
    where the last equality follows from
    \begin{equation*}
        Y^{5/6} Z^{2/3} r_\sigma^{-1 + \varepsilon} t_\sigma^{-1} \ll \left( YZ^{1/2 + \varepsilon} u_\sigma^\varepsilon r_\sigma^{-1 + \varepsilon} t_\sigma^{-1/2} \right)^{1/2} \left( Y^{2/3 + \varepsilon} Z^{4/3 + \varepsilon} u_\sigma^{2/3} r_\sigma^{2/3} \right)^{1/2}.
    \end{equation*}
    On the other hand, combining Theorems~\ref{sbtt} and~\ref{averd}, we obtain
    \begin{align*}
        N \left( \sigma ; Y, Z \right)
        &= \sum_{\substack{d \colon \textnormal{fund.disc.}  \\ 3 \neq \left| d \right| < Y}} \Nfixd{Z}\\
        &= \sum_{\substack{d \colon \textnormal{fund.disc.}  \\ 3 \neq \left| d \right| < Y}} r \left( \sigma , d \right) Z
        + \sum_{\substack{d \colon \textnormal{fund.disc.}  \\ 3 \neq \left| d \right| < Y}} E_d \left( \sigma , Z \right)\\
        &= A' \left( \sigma \right) YZ
        + O_{\varepsilon} \left( Y^{2/3 + \varepsilon} Z u_\sigma^{1/6} r_\sigma^{-2/3} t_\sigma^{-5/6} + Y^{5/4 + \varepsilon} Z^{1/2 + \varepsilon} u_\sigma^{1/2} t_\sigma^{-1/2} \right).
    \end{align*}
    Combining these two asymptotic formulas for $N \left( \sigma ; Y, Z \right)$ and setting $Y = Z^{3/2}$, we obtain
    \begin{align*}
        A \left( \sigma \right) - A' \left( \sigma \right)
        \ll_\varepsilon 
        Z^{-1/2 + \varepsilon} &u_\sigma^\varepsilon r_\sigma^{-1 + \varepsilon} t_\sigma^{-1/2}
        +
        Z^{-1/6 + \varepsilon} u_\sigma^{2/3} r_\sigma^{2/3}\\
        &+
        Z^{-1/2 + \varepsilon} u_\sigma^{1/6} r_\sigma^{-2/3} t_\sigma^{-5/6}
        +
        Z^{-1/8 + \varepsilon} u_\sigma^{1/2} t_\sigma^{-1/2}. 
    \end{align*}
    Taking $Z \rightarrow \infty$, we deduce that $A \left( \sigma \right) = A' \left( \sigma \right)$, which completes the proof. 
\end{proof}

\section{Proof of the Main Theorem}\label{pomt}
In this section, we prove Theorem~\ref{maintheorem} and Proposition~\ref{coeffsigma}. We begin by stating a standard proposition which will be used in the proof. As it is a routine consequence of partial summation, we omit the proof. 
\begin{prop}\label{lfunc}
    Let $\left( a_n \right)_{n=1}^\infty$ be a sequence of complex numbers. Suppose that there exist $A \in \C$, $m > 0$, and $\theta <1$ such that
    \begin{equation*}
        \sum_{n < X} a_n = AX + E \left( X \right) \quad \text{and} \quad \left| E \left( X \right) \right| \le mX^{\theta},
    \end{equation*}
    for all $X \ge 1$.
    Note that the integral
    \begin{equation*}
        \int_1^{\infty} E \left( x \right) x^{-s-1} dx
    \end{equation*}
    converges absolutely for $\Re \left( s \right) > \theta$. Then the following hold:
    \begin{enumerate}
        \item For any $s \in \C$ and $X \ge 1$, 
        \begin{equation*}
            \left| \sum_{n < X} \frac{a_n}{n^s} - f \left( s , X \right) \right|
            \le 
            \begin{dcases}
                m \left( 1 + \frac{\left| s \right|}{\left| \Re \left( s \right) - \theta \right|} \right) X^{\theta - \Re \left( s \right)} &\text{if}~ \Re \left( s \right) \neq \theta,\\
                m \left( 1 + \left| s \right| \log X \right) &\text{if}~ \Re \left( s \right) = \theta,
            \end{dcases}
        \end{equation*}
        where
        \begin{equation*}
            f\left( s , X \right) = 
            \begin{dcases}
                A \log X + A + \int_1^{\infty} E \left( x \right) x^{-2} dx
                &\text{if}~ s=1,\\
                \frac{sA}{s-1} - \frac{A}{s-1} X^{1-s} 
                + s \int_1^{\infty} E \left( x \right) x^{-s-1} dx &\text{if}~ \Re \left( s \right) > \theta \text{ and } s \neq 1,\\
                \frac{sA}{s-1} - \frac{A}{s-1} X^{1-s} &\text{if}~ \Re \left( s \right) \le \theta.
            \end{dcases}
        \end{equation*}
        \item For $\Re \left( s \right) > 1$, the Dirichlet series
        $F \left( s \right) \coloneqq \sum_{n=1}^{\infty} a_n n^{-s}$ converges, and the relation
        \begin{equation*}
            \sum_{n=1}^{\infty} \frac{a_n}{n^s} = \frac{sA}{s-1} + s \int_1^{\infty} E \left( x \right) x^{-s-1} dx
        \end{equation*}
        provides an analytic continuation of $F \left( s \right)$ to the half-plane $\Re \left( s \right) > \theta$, where it is holomorphic except for a simple pole at $s=1$ with residue $A$. 
        \item Suppose further that $F \left( s \right)$ admits an Euler product of the form $F \left( s \right) = \prod_{p} F_p \left( s \right)$ for $\Re \left( s \right) > 1$. Then we have
        \begin{equation*}
            \int_1^{\infty} E \left( x \right) x^{-2} dx
            = A \left( \gamma -1 + \sum_{p} \left( \frac{{F_p}' \left( 1 \right)}{F_p \left( 1 \right)} + \frac{\log p}{p-1} \right) \right),
        \end{equation*}
        where $\gamma$ is Euler's constant, provided that the sum over primes converges. 
    \end{enumerate}
\end{prop}

By applying Proposition~\ref{lfunc} together with Proposition~\ref{c1}, we obtain the analytic continuation of $L_1 \left( \sigma , s \right)$ to $\Re \left( s \right) > \frac{1}{2}$:
\begin{equation}\label{l1ac}
    L_1 \left( \sigma , s \right)
    = \frac{sA \left( \sigma \right)}{s-1} + s \int_1^\infty E_\mathrm{F} \left( \sigma , x \right) x^{-s -1} dx.
\end{equation}
Next, we define $L_3 \left( \sigma , s \right)$ by the Dirichlet series
\begin{equation}\label{l3def}
    L_3 \left( \sigma , s \right) \coloneqq \sum_{\substack{d \colon \text{fund.disc.}  \\d \neq -3}} \frac{r \left( \sigma , d \right)}{\left| d \right|^s}.
\end{equation}
By Theorem~\ref{averd} and Proposition~\ref{lfunc}, this series converges for $\Re \left( s \right) > 1$, and $L_3 \left( \sigma , s \right)$ extends analytically to $\Re \left( s \right) > \frac{2}{3}$ as follows:
\begin{equation}\label{l3ac}
    L_3 \left( \sigma , s \right)
    = \frac{sA \left( \sigma \right)}{s-1} + s \int_1^\infty E_\mathrm{D} \left( \sigma , x \right) x^{-s -1} dx.
\end{equation}
We also define the constant $B \left( \sigma \right)$ by
\begin{equation}\label{bdef}
    B \left( \sigma \right) \coloneqq
    \lim_{s \rightarrow 1} \left( L_1 \left( \sigma , s \right) + L_3 \left( \sigma , \frac{1}{s} \right) \right)
    = A \left( \sigma \right)
    + \int_1^\infty \frac{E_\mathrm{F} \left( \sigma , x \right) + E_\mathrm{D} \left( \sigma , x \right)}{x^2} dx.
\end{equation}

Before proving Theorem~\ref{maintheorem}, we first establish Proposition~\ref{coeffsigma}. 

\begin{proof}[Proof of Proposition~\textnormal{\ref{coeffsigma}}]
Throughout this proof, we assume that $s$ is a real number. First, by comparing the local factors with those for $\mathscr{A}$, we have
\begin{align*}
    L_1 \left( \sigma , s \right) 
    &= L_1 \left( \mathscr{A} , s \right)\frac{L_1 \left( \sigma , s \right)}{L_1 \left( \mathscr{A} , s \right)}
    \ll_{s} r_\sigma^{-1} t_\sigma^{- s} &&\text{for}~ s > \frac{1}{2}, s \neq 1,\\
    L_2 \left( \sigma , s \right) 
    &= L_2 \left( \mathscr{A} , s \right)\frac{L_2 \left( \sigma , s \right)}{L_2 \left( \mathscr{A} , s \right)}
    \ll_{s, \varepsilon} r_\sigma^{-1 + \varepsilon} t_\sigma^{- s - 1/3} &&\text{for}~s > \frac{2}{3},\\
    A \left( \sigma \right) 
    &= A \left( \mathscr{A} \right)\frac{A \left( \sigma \right)}{A \left( \mathscr{A} \right)}
    \ll r_\sigma^{-1} t_\sigma^{-1}.
\end{align*}

Next, since $C_1 \left( \sigma , f \right)= 0$ unless $t_\sigma \mid f$, for $x \le t_\sigma$ we have
\begin{equation*}
    E_\mathrm{F} \left( \sigma , x \right)
    = \sum_{\substack{f \colon 3\text{-adm.} \\ f<x}} C_1 \left( \sigma , f \right) - A \left( \sigma \right) x= - A \left( \sigma \right) x
    \ll xr_\sigma^{-1} t_\sigma^{-1}.
\end{equation*}
Splitting the integral at $X_1 \coloneqq t_\sigma$ and applying this bound together with Proposition~\ref{c1}, we obtain for $s > \frac{1}{2}$ that
\begin{align*}
    \int_1^\infty E_\mathrm{F} \left( \sigma , x \right) x^{-s -1} dx
    &= \int_1^{X_1} E_\mathrm{F} \left( \sigma , x \right) x^{-s -1} dx
    + \int_{X_1}^{\infty} E_\mathrm{F} \left( \sigma , x \right) x^{-s -1} dx\\
    &\ll_\varepsilon
    r_\sigma^{-1} t_\sigma^{-1} \int_1^{X_1} x^{- s} dx
    + u_\sigma^{\varepsilon} r_\sigma^{-1 + \varepsilon} t_\sigma^{-1/2} \int_{X_1}^{\infty} x^{- s -1/2 + \varepsilon} dx\\
    &\ll_{s,\varepsilon} r_\sigma^{-1} t_\sigma^{-1}
    + X_1^{- s + 1 + \varepsilon} r_\sigma^{-1} t_\sigma^{-1}
    + X_1^{1/2 - s + \varepsilon} u_\sigma^{\varepsilon} r_\sigma^{-1 + \varepsilon} t_\sigma^{-1/2}\\
    &\ll_\varepsilon r_\sigma^{-1} t_\sigma^{-1}
    + u_\sigma^{\varepsilon} r_\sigma^{-1 + \varepsilon} t_\sigma^{- s + \varepsilon}.
\end{align*}
In particular, taking $s = 1$ yields
\begin{equation*}
    \int_1^\infty \frac{E_\mathrm{F} \left( \sigma , x \right)}{x^2} dx
    \ll_\varepsilon u_\sigma^{\varepsilon} r_\sigma^{-1 + \varepsilon} t_\sigma^{- 1 + \varepsilon}.
\end{equation*}
Similarly, by \eqref{ravejimei} and the bound for $A \left( \sigma \right)$ above, we have
\begin{equation*}
    E_\mathrm{D} \left( \sigma , x \right)
    = \sum_{\substack{d \colon \textnormal{fund.disc.}  \\ 3 \neq \left| d \right| < x}} r \left( \sigma , d \right)
    - A \left( \sigma \right) x
    \ll_\varepsilon x^{1+ \varepsilon} r_\sigma^{-1} t_\sigma^{-1 + \varepsilon}.
\end{equation*}
Splitting the integral at $X_2 \coloneqq u_\sigma^{1/2} r_\sigma t_\sigma^{1/2}$ and applying this bound together with Theorem~\ref{averd}, we obtain for $s > \frac{2}{3}$ that
\begin{align*}
    \int_1^\infty E_\mathrm{D} \left( \sigma , x \right) x^{-s -1} dx
    &= \int_1^{X_2} E_\mathrm{D} \left( \sigma , x \right) x^{-s -1} dx
    + \int_{X_2}^{\infty} E_\mathrm{D} \left( \sigma , x \right) x^{-s -1} dx\\
    &\ll_\varepsilon
    r_\sigma^{-1} t_\sigma^{-1 + \varepsilon} \int_1^{X_2} x^{- s + \varepsilon} dx
    + u_\sigma^{1/6} r_\sigma^{-2/3} t_\sigma^{-5/6} \int_{X_2}^{\infty} x^{- s -1/3 + \varepsilon} dx\\
    &\ll_{s,\varepsilon} r_\sigma^{-1} t_\sigma^{-1 + \varepsilon}
    + X_2^{1 - s + \varepsilon} r_\sigma^{-1} t_\sigma^{-1 + \varepsilon}
    + X_2^{2/3 - s + \varepsilon} u_\sigma^{1/6} r_\sigma^{-2/3} t_\sigma^{-5/6}\\
    &\ll_\varepsilon r_\sigma^{-1} t_\sigma^{-1 + \varepsilon}
    + u_\sigma^{\left( 1- s \right)/2 + \varepsilon} r_\sigma^{- s + \varepsilon} t_\sigma^{- \left( 1+ s \right)/2 + \varepsilon}.
\end{align*}
In particular, taking $s = 1$ yields
\begin{equation*}
    \int_1^\infty \frac{E_\mathrm{D} \left( \sigma , x \right)}{x^2} dx
    \ll_\varepsilon u_\sigma^{\varepsilon} r_\sigma^{- 1 + \varepsilon} t_\sigma^{- 1 + \varepsilon}.
\end{equation*}
From the estimates above, we obtain $B \left( \sigma \right) \ll_\varepsilon u_\sigma^{\varepsilon} r_\sigma^{- 1 + \varepsilon} t_\sigma^{- 1 + \varepsilon}$. Furthermore, for $s > \frac{2}{3}$ with $s \neq 1$, it follows that
\begin{align*}
    L_3 \left( \sigma , s \right)
    &= \frac{s A \left( \sigma \right)}{s-1} + s \int_1^\infty E_\mathrm{D} \left( \sigma , x \right) x^{-s -1} dx\\
    &\ll_{s, \varepsilon} r_\sigma^{-1} t_\sigma^{-1 + \varepsilon}
    + u_\sigma^{\left( 1- s \right)/2 + \varepsilon} r_\sigma^{- s + \varepsilon} t_\sigma^{- \left( 1+ s \right)/2 + \varepsilon}\\
    &\ll_\varepsilon
    \begin{dcases}
        r_\sigma^{-1} t_\sigma^{-1 + \varepsilon} &\text{if}~ s > 1,\\
        u_\sigma^{\left( 1- s \right)/2 + \varepsilon} r_\sigma^{- s + \varepsilon} t_\sigma^{- \left( 1+ s \right)/2 + \varepsilon} &\text{if}~ \frac{2}{3} < s < 1.
    \end{dcases}
\end{align*}
\end{proof}

Now we are ready to prove Theorem~\ref{maintheorem}. 

\begin{proof}[Proof of Theorem~\textnormal{\ref{maintheorem}}]
Pick $1 \le U \le X$ to be optimized later, and let $V \coloneqq X^{1/\beta} U^{-1/ \beta}$. We have
\begin{equation*}
    \begin{aligned}
        N_{\beta} \left( \sigma , X \right) 
        =
        &\sum_{\substack{f \colon 3\text{-adm.} \\ f< V}} \Nfixf{UV^{\beta} f^{- \beta}}
        + \sum_{\substack{d \colon \textnormal{fund.disc.}  \\ 3 \neq \left| d \right| < U}} \Nfixd{U^{1/ \beta} V \left| d \right|^{-1/ \beta}}\\
        &- N \left( \sigma ; U , V \right)
        - \Nfixdpuresig{V \min \left\{ 1 , \left( U/3 \right)^{1/ \beta} \right\}}{\sigma}.
    \end{aligned}   
\end{equation*}
Applying Theorems~\ref{btta} and~\ref{sbtt} (noting that the empty sums vanish when $U = 1$ or $U=X$), we obtain
\begin{equation*}
    N_{\beta} \left( \sigma , X \right)
    = 
    \begin{dcases}
         T_1 + T_2 + E_1 + E_3
         &\mathrm{if}~ \left( U , V \right)= \left( 1, X^{1/ \beta} \right),\\
         T_3 + E_2
         &\mathrm{if}~ \left( U , V \right)= \left( X, 1 \right),\\
         T_1 + T_2 +T_3 - A \left( \sigma \right) UV - E \left( \sigma ; U , V \right) + E_1 + E_2 + E_3
         &\mathrm{otherwise},
    \end{dcases}
\end{equation*}
where
\begin{align*}
    T_1 &= UV^{\beta} \sum_{\substack{f \colon 3\text{-adm.} \\ f< V}} \frac{C_1 \left( \sigma, f \right)}{f^{\beta}},\quad
    ~~ T_2 = U^{5/6} V^{5\beta / 6} \sum_{\substack{f \colon 3\text{-adm.} \\ f< V}} \frac{C_2 \left( \sigma, f \right)}{f^{5\beta/6}},\\
    T_3 &= U^{1/\beta} V \sum_{\substack{d \colon \textnormal{fund.disc.}  \\ 3 \neq \left| d \right| < U}} \frac{r \left( \sigma , d \right)}{\left| d \right|^{1/ \beta}}, \quad
    E_1 = \sum_{\substack{f \colon 3\text{-adm.} \\ f< V}} E^f \left( \sigma , U V^{\beta} f^{-\beta} \right),\\
    E_2 &= \sum_{\substack{d \colon \textnormal{fund.disc.}  \\ 3 \neq \left| d \right| < U}} E_d \left( \sigma , U^{1/ \beta} V \left| d \right|^{-1/ \beta} \right),\\
    E_3 &= O_\varepsilon \left( \Nfixdpuresig{V}{\sigma} \right).
\end{align*}
By Propositions~\ref{c1} and \ref{lfunc}, we have
\begin{align*}
    T_1
    =&
    \begin{dcases}
         A \left( \sigma \right) X \log V + A \left( \sigma \right) 
         X + X \int_1^\infty \frac{E_\mathrm{F} \left( \sigma , x \right)}{x^2} dx
         &\mathrm{if}~ \beta =1,\\
         L_1 \left( \sigma , \beta \right) X - \frac{A \left( \sigma \right)}{\beta - 1} UV
         &\mathrm{if}~ \beta \neq 1, \frac{1}{2} < \beta,\\
         - \frac{A \left( \sigma \right)}{\beta - 1} UV
         &\mathrm{if}~ \beta \le \frac{1}{2}
    \end{dcases}
    \\
    &+ O_{\beta , \varepsilon} \left( U V^{1/2 + \varepsilon} u_\sigma^\varepsilon r_\sigma^{-1 + \varepsilon} t_\sigma^{-1/2} \right).
\end{align*}
Similarly, by Theorem~\ref{averd} and Proposition~\ref{lfunc}, we obtain
\begin{align*}
    T_3
    =&
    \begin{dcases}
         A \left( \sigma \right) X \log U + A \left( \sigma \right) X
         + X \int_1^\infty \frac{E_\mathrm{D} \left( \sigma , x \right)}{x^2} dx
         &\mathrm{if}~ \beta =1,\\
         - \frac{\beta A \left( \sigma \right)}{1- \beta} UV
         &\mathrm{if}~ \beta \ge \frac{3}{2},\\
         L_3 \left( \sigma , \frac{1}{\beta} \right) X^{1/\beta} - \frac{\beta A \left( \sigma \right)}{1- \beta} UV
         &\mathrm{if}~ \beta \neq 1, \beta < \frac{3}{2}
    \end{dcases}
    \\
    &+ O_{\beta , \varepsilon} \left( U^{2/3 + \varepsilon} V u_\sigma^{1/6} r_\sigma^{-2/3} t_\sigma^{-5/6} \right).
\end{align*}
Combining these estimates yields
\begin{align*}
    &T_1 + T_3 - A \left( \sigma \right) UV\\
    =&
    \begin{dcases}
         A \left( \sigma \right)X \log X + B \left( \sigma \right) X 
         &\mathrm{if}~ \beta =1,\\
         L_1 \left( \sigma , \beta \right) X
         &\mathrm{if}~ \beta \ge \frac{3}{2},\\
         L_1 \left( \sigma , \beta \right) X
         + L_3 \left( \sigma , \frac{1}{\beta} \right) X^{1/\beta}
         &\mathrm{if}~ \beta \neq 1, \frac{1}{2} < \beta < \frac{3}{2},\\
         L_3 \left( \sigma , \frac{1}{\beta} \right) X^{1/\beta}
         &\mathrm{if}~ \beta \le \frac{1}{2}
    \end{dcases}
    \\
    &+ O_{\beta , \varepsilon} \left( U V^{1/2 + \varepsilon} u_\sigma^\varepsilon r_\sigma^{-1 + \varepsilon} t_\sigma^{-1/2} + U^{2/3 + \varepsilon} V u_\sigma^{1/6} r_\sigma^{-2/3} t_\sigma^{-5/6} \right).
\end{align*}
Furthermore, applying Proposition~\ref{lfunc} with \eqref{c_2ave} (taking $A=0$), we obtain
\begin{equation*}
    T_2
    =
    \begin{dcases}
         L_2 \left( \sigma , \frac{5 \beta}{6} \right) X^{5/6}
         + O_{\beta , \varepsilon} \left( U^{5/6} V^{2/3 + \varepsilon} r_\sigma^{-1 + \varepsilon} t_\sigma^{-1} \right)
         &\mathrm{if}~ \frac{4}{5} < \beta,\\
         O_{\beta , \varepsilon} \left( U^{5/6} V^{2/3 + \varepsilon} r_\sigma^{-1 + \varepsilon} t_\sigma^{-1} \right)
         &\mathrm{if}~ \beta \le \frac{4}{5}.
    \end{dcases}
\end{equation*}
Next, we estimate $E_1$, $E_2$, $E \left( \sigma ; U,V \right)$, and $E_3$. By Corollary~\ref{Efsum} and Theorem~\ref{sbtt}, it follows that
\begin{align*}
    \left| E_1 \right|
    &\ll_{\beta, \varepsilon} \left( UV^\beta \right)^{2/3 + \varepsilon} \left( 1 + V^{4/3 - 2\beta /3 +\varepsilon} \right) u_\sigma^{2/3} r_\sigma^{2/3}
    \ll_{\beta , \varepsilon}
    \left( X^{2/3 + \varepsilon} + U^{2/3 + \varepsilon} V^{4/3 +\varepsilon} \right) u_\sigma^{2/3} r_\sigma^{2/3}, \\
    \left| E_2 \right| 
    &\ll_{\beta,\varepsilon} \left( U^{1/ \beta} V \right)^{1/2 + \varepsilon} \left( 1 + U^{5/4 - 1/\left( 2\beta \right) + \varepsilon} \right) u_\sigma^{1/2} t_\sigma^{-1/2}\\
    &\ll_{\beta , \varepsilon} \left( X^{1/ \left( 2 \beta \right) + \varepsilon} + U^{5/4 + \varepsilon} V^{1/2 + \varepsilon} \right) u_\sigma^{1/2} t_\sigma^{-1/2}.
\end{align*}
For $E \left( \sigma ; U,V \right)$ and $E_3$, by Theorems~\ref{nyz} and~\ref{sbtt}, respectively, we have
\begin{align*}
    E \left( \sigma ; U,V \right) &\ll_\varepsilon
    \begin{aligned}[t]
        \min &\left\{ UV^{1/2 + \varepsilon} u_\sigma^\varepsilon r_\sigma^{-1 + \varepsilon} t_\sigma^{-1/2} + U^{2/3 + \varepsilon} V^{4/3 + \varepsilon} u_\sigma^{2/3} r_\sigma^{2/3} ,\right. \\
        &\quad\quad \left. U^{2/3 + \varepsilon} V u_\sigma^{1/6} r_\sigma^{-2/3} t_\sigma^{-5/6} + U^{5/4 + \varepsilon} V^{1/2 + \varepsilon} u_\sigma^{1/2} t_\sigma^{-1/2}
        \right\},
    \end{aligned}
    \\
    E_3
    &\ll_\varepsilon V^{1+\varepsilon}
    \ll_\varepsilon U^{2/3 + \varepsilon} V^{4/3 + \varepsilon} u_\sigma^{2/3} r_\sigma^{2/3}.
\end{align*}
We now set
\begin{equation*}
    E'_\beta \left( \sigma,  X \right) \coloneqq N_\beta \left( \sigma , X \right) - M'_\beta \left( \sigma , X \right),
\end{equation*}
where
\begin{align*}
    M'_\beta \left( \sigma , X \right)
    = &
    \begin{dcases}
         A \left( \sigma \right)X \log X + B \left( \sigma \right) X 
         &\mathrm{if}~ \beta =1,\\
         L_1 \left( \sigma , \beta \right) X
         &\mathrm{if}~ \beta \ge \frac{3}{2},\\
         L_1 \left( \sigma , \beta \right) X
         + L_3 \left( \sigma , \frac{1}{\beta} \right) X^{1/\beta}
         &\mathrm{if}~ \beta \neq 1, \frac{1}{2} < \beta < \frac{3}{2},\\
         L_3 \left( \sigma , \frac{1}{\beta} \right) X^{1/\beta}
         &\mathrm{if}~ \beta \le \frac{1}{2}
    \end{dcases}
    \\
    &+
    \begin{dcases}
         L_2 \left( \sigma , \frac{5 \beta}{6} \right) X^{5/6}
         &\mathrm{if}~ \frac{4}{5} < \beta,\\
         0
         &\mathrm{if}~ \beta \le \frac{4}{5}
    \end{dcases}
\end{align*}
and estimate $E'_\beta \left( \sigma,  X \right)$ according to the choice of $U$. First, for $\left( U , V \right) \neq \left( 1 , X^{1/ \beta} \right),\left( X , 1 \right)$, combining the error estimates above gives
\begin{align*}
    E'_\beta \left( \sigma,  X \right)
    \ll_{\beta,\varepsilon} &X^{2/3 + \varepsilon} u_\sigma^{2/3} r_\sigma^{2/3} + X^{1/ \left( 2 \beta \right) + \varepsilon} u_\sigma^{1/2} t_\sigma^{-1/2}\\
    &+ U V^{1/2 + \varepsilon} u_\sigma^\varepsilon r_\sigma^{-1 + \varepsilon} t_\sigma^{-1/2} 
    + U^{2/3 + \varepsilon} V u_\sigma^{1/6} r_\sigma^{-2/3} t_\sigma^{-5/6}\\
    &+ U^{5/6} V^{2/3 + \varepsilon} r_\sigma^{-1+ \varepsilon} t_\sigma^{-1}
    + U^{2/3 + \varepsilon} V^{4/3 +\varepsilon} u_\sigma^{2/3} r_\sigma^{2/3}
    + U^{5/4 + \varepsilon} V^{1/2 + \varepsilon} u_\sigma^{1/2} t_\sigma^{-1/2}.
\end{align*}
By the estimates
\begin{align*}
    U V^{1/2 + \varepsilon} u_\sigma^\varepsilon r_\sigma^{-1 + \varepsilon} t_\sigma^{-1/2}
    &\ll_{\varepsilon}
    \left( U^{2/3 + \varepsilon} V^{4/3 +\varepsilon} u_\sigma^{2/3} r_\sigma^{2/3} \right)^{3/7}
    \left( U^{5/4 + \varepsilon} V^{1/2 + \varepsilon} u_\sigma^{1/2} t_\sigma^{-1/2} \right)^{4/7},\\
    U^{2/3 + \varepsilon} V u_\sigma^{1/6} r_\sigma^{-2/3} t_\sigma^{-5/6}
    &\le
    U^{2/3 + \varepsilon} V^{4/3 +\varepsilon} u_\sigma^{2/3} r_\sigma^{2/3},\\
    U^{5/6} V^{2/3 + \varepsilon} r_\sigma^{-1+ \varepsilon} t_\sigma^{-1}
    &\ll_{\varepsilon}
    \left( U^{2/3 + \varepsilon} V^{4/3 +\varepsilon} u_\sigma^{2/3} r_\sigma^{2/3} \right)^{1/5}
    \left( U^{5/4 + \varepsilon} V^{1/2 + \varepsilon} u_\sigma^{1/2} t_\sigma^{-1/2} \right)^{4/5},
\end{align*}
we obtain
\begin{align*}
    &U V^{1/2 + \varepsilon} u_\sigma^\varepsilon r_\sigma^{-1 + \varepsilon} t_\sigma^{-1/2}
    + U^{2/3 + \varepsilon} V u_\sigma^{1/6} r_\sigma^{-2/3} t_\sigma^{-5/6}
    + U^{5/6} V^{2/3 + \varepsilon} r_\sigma^{-1+ \varepsilon} t_\sigma^{-1}\\
    &\ll_\varepsilon
    U^{2/3 + \varepsilon} V^{4/3 +\varepsilon} u_\sigma^{2/3} r_\sigma^{2/3}
    + U^{5/4 + \varepsilon} V^{1/2 + \varepsilon} u_\sigma^{1/2} t_\sigma^{-1/2}\\
    &\ll_\varepsilon
    X^\varepsilon \left( U^{2/3} V^{4/3} u_\sigma^{2/3} r_\sigma^{2/3}
    + U^{5/4} V^{1/2} u_\sigma^{1/2} t_\sigma^{-1/2} \right).
\end{align*}
Thus, the total error reduces to 
\begin{equation}\label{uvhyouka}
    E'_{\beta} \left( \sigma , X \right)
    \ll_{\beta,\varepsilon} 
    \begin{aligned}[t]
        & X^{2/3 + \varepsilon} u_\sigma^{2/3} r_\sigma^{2/3} + X^{1/ \left( 2 \beta \right) + \varepsilon} u_\sigma^{1/2} t_\sigma^{-1/2} \\
        &\quad\quad + X^\varepsilon \left( U^{2/3} V^{4/3} u_\sigma^{2/3} r_\sigma^{2/3}
    + U^{5/4} V^{1/2} u_\sigma^{1/2} t_\sigma^{-1/2} \right).
    \end{aligned}
\end{equation}
Next, for $\left( U , V \right) = \left( 1 , X^{1/ \beta} \right)$, combining the above estimates gives
\begin{align}
    E'_{\beta} \left( \sigma , X \right)
    &=
    \begin{dcases}
         - X \int_1^\infty \frac{E_\mathrm{D} \left( \sigma , x \right)}{x^2} dx
         &\mathrm{if}~ \beta =1,\\
         \frac{A \left( \sigma \right)}{1- \beta} X^{1/ \beta}
         &\mathrm{if}~ \beta \ge \frac{3}{2},\\
         -L_3 \left( \sigma , \frac{1}{\beta} \right) X^{1/\beta} + \frac{A \left( \sigma \right)}{1- \beta} X^{1/ \beta}
         &\mathrm{if}~ \beta \neq 1, \beta < \frac{3}{2}
    \end{dcases}
    \notag\\
    &\quad + O_{\beta , \varepsilon} \left( X^{1/\left( 2 \beta \right) + \varepsilon} u_\sigma^\varepsilon r_\sigma^{-1 + \varepsilon} t_\sigma^{-1/2}
    +
    \left( X^{2/3 + \varepsilon} + X^{4/\left( 3 \beta \right) +\varepsilon} \right) u_\sigma^{2/3} r_\sigma^{2/3} \right) \notag\\
    &\ll X^{1/\left( 2 \beta \right) + \varepsilon} u_\sigma^\varepsilon r_\sigma^{-1 + \varepsilon} t_\sigma^{-1/2}
    +
    \left( X^{2/3 + \varepsilon} + X^{4/\left( 3 \beta \right) +\varepsilon} \right) u_\sigma^{2/3} r_\sigma^{2/3}. \label{u=1hyouka}
\end{align}
Similarly, for $\left( U , V \right) = \left( X , 1 \right)$, combining the above estimates yields
\begin{align}
    E'_{\beta} \left( \sigma , X \right)
    &=
    \begin{dcases}
         - X \int_1^\infty \frac{E_\mathrm{F} \left( \sigma , x \right)}{x^2} dx - L_2 \left( \sigma , \frac{5 \beta}{6} \right) X^{5/6}
         &\mathrm{if}~ \beta =1,\\
         - L_1 \left( \sigma , \beta \right) X - \frac{\beta A \left( \sigma \right)}{1- \beta} X -L_2 \left( \sigma , \frac{5 \beta}{6} \right) X^{5/6}
         &\mathrm{if}~ \beta \neq 1,  \frac{4}{5} < \beta,\\
         - L_1 \left( \sigma , \beta \right) X - \frac{\beta A \left( \sigma \right)}{1- \beta} X
         &\mathrm{if}~ \frac{1}{2} < \beta \le \frac{4}{5},\\
         - \frac{\beta A \left( \sigma \right)}{1- \beta} X
         &\mathrm{if}~ \beta \le \frac{1}{2}
    \end{dcases}
    \notag\\
    &\quad + O_{\beta , \varepsilon} \left( X^{2/3 + \varepsilon} u_\sigma^{1/6} r_\sigma^{-2/3} t_\sigma^{-5/6}
    + \left( X^{1/ \left( 2 \beta \right) + \varepsilon} + X^{5/4 + \varepsilon} \right) u_\sigma^{1/2} t_\sigma^{-1/2} \right) \notag\\
    &\ll X^{2/3 + \varepsilon} u_\sigma^{1/6} r_\sigma^{-2/3} t_\sigma^{-5/6}
    + \left( X^{1/ \left( 2 \beta \right) + \varepsilon} + X^{5/4 + \varepsilon} \right) u_\sigma^{1/2} t_\sigma^{-1/2}. \label{v=1hyouka}
\end{align}

For $\beta \ge 2$ and $\beta \le \frac{2}{5}$, the claimed error bound follows immediately from \eqref{u=1hyouka} and \eqref{v=1hyouka}, respectively. 

Now suppose that $\frac{2}{5} < \beta < 2$. The estimate \eqref{uvhyouka} simplifies to
\begin{equation*}
    E'_{\beta} \left( \sigma , X \right)
    \ll_{\beta,\varepsilon} X^\varepsilon \left( U^{2/3} V^{4/3} u_\sigma^{2/3} r_\sigma^{2/3} + U^{5/4} V^{1/2} u_\sigma^{1/2} t_\sigma^{-1/2} \right).
\end{equation*}
If $X^7 > \left( u_\sigma r_\sigma^4 t_\sigma^3 \right)^2$, choosing
\begin{equation*}
    \left( U , V \right) = \left( X^{\frac{10}{10 + 7\beta}} \left( u_\sigma r_\sigma^4 t_\sigma^3 \right)^{\frac{2 \beta}{10 + 7\beta}} , X^{\frac{7}{10 + 7\beta}} \left( u_\sigma r_\sigma^4 t_\sigma^3 \right)^{-\frac{2}{10 + 7\beta}} \right),
\end{equation*}
(which satisfies $U,V > 1$) yields the desired bound. 

On the other hand, if $X^7 \le \left( u_\sigma r_\sigma^4 t_\sigma^3 \right)^2$, then \eqref{v=1hyouka} yields
\begin{align*}
    E'_{\beta} \left( \sigma , X \right)
    &\ll_{\beta , \varepsilon}
    X^{2/3 + \varepsilon} u_\sigma^{1/6} r_\sigma^{-2/3} t_\sigma^{-5/6}
    + \left( X^{1/ \left( 2 \beta \right) + \varepsilon} + X^{5/4 + \varepsilon} \right) u_\sigma^{1/2} t_\sigma^{-1/2}\\
    &\ll_{\beta , \varepsilon}
    X^{5/4 + \varepsilon} u_\sigma^{1/2} t_\sigma^{-1/2}\\
    &= X^{\frac{16}{10 + 7\beta} + \varepsilon} u_\sigma^{\frac{4 + 6 \beta}{10 + 7\beta}} \left( \frac{X^{7/2}}{u_\sigma} \right)^{\frac{5 \beta -2}{20 + 14 \beta}} t_\sigma^{-1/2}\\
    &\le X^{\frac{16}{10 + 7\beta} + \varepsilon} u_\sigma^{\frac{4 + 6 \beta}{10 + 7\beta}} \left( r_\sigma^4 t_\sigma^3 \right)^{\frac{5 \beta -2}{20 + 14 \beta}} t_\sigma^{-1/2}\\
    &= X^{\frac{16}{10 + 7\beta} + \varepsilon}
    u_\sigma^{\frac{4 + 6 \beta}{10 + 7\beta}}
    r_\sigma^{\frac{10 \beta -4}{10 + 7\beta}}
    t_\sigma^{\frac{-8 + 4 \beta}{10 + 7 \beta}}.
\end{align*}
Finally, note that $E_\beta \left( \sigma , X \right) = E'_\beta \left( \sigma , X \right) + M'_\beta \left( \sigma , X \right) - M_\beta \left( \sigma , X \right)$. By Proposition~\ref{coeffsigma}, the difference $M'_\beta \left( \sigma , X \right) - M_\beta \left( \sigma , X \right)$ is absorbed into the claimed error bound. This completes the proof of Theorem~\ref{maintheorem}. 
\end{proof}

We next establish an upper bound for $N_\beta \left( \sigma , X \right)$ and alternative asymptotic estimates for $\frac{2}{5} < \beta < 1$ and $1 < \beta < 2$ that give stronger error bounds than Theorem~\ref{maintheorem} when $u_\sigma$, $r_\sigma$, or $t_\sigma$ is large relative to $X$. 

\begin{thm}\label{anabou}
    For $X \ge 1$, the following estimates hold.
    \begin{enumerate}
        \item \label{anobou0} For any $\beta > 0$, 
        \begin{equation*}
            N_\beta \left( \sigma , X \right)
            \ll_{\beta , \varepsilon}
            \begin{dcases}
                X^{1/\beta + \varepsilon} t_\sigma^{-1} & \text{if}~ 0 < \beta \le 1,\\
                X^{1 + \varepsilon} t_\sigma^{-\beta} & \text{if}~ 1 < \beta. 
            \end{dcases}
        \end{equation*}
        \item \label{anobou1} If $\frac{2}{5} < \beta < 1$, then
        \begin{equation*}
            N_\beta \left( \sigma , X \right)
            = L_3 \left( \sigma , 1/ \beta \right) X^{1/ \beta}
            + O_{\beta , \varepsilon}
            \left( X^{\frac{3}{2 + \beta} + \varepsilon} u_\sigma^{\frac{2 \left( 1- \beta \right)}{2 + \beta}} t_\sigma^{-\frac{3 \beta}{2 + \beta}} \right).
        \end{equation*}
        \item \label{anobou2} If $1 < \beta < 2$, then
        \begin{equation*}
            N_\beta \left( \sigma , X \right) = L_1 \left( \sigma , \beta \right) X
            + L_2 \left( \sigma , \frac{5\beta}{6} \right) X^{5/6}
            + O_{\beta , \varepsilon} \left( X^{\frac{2}{1+ \beta}+ \varepsilon} \left( u_\sigma r_\sigma \right)^{\frac{2 \left( \beta - 1 \right)}{1 + \beta}} t_\sigma^{-\frac{2 \left( 2 - \beta \right)}{1+ \beta}} \right). 
        \end{equation*}
    \end{enumerate}
\end{thm}

\begin{proof}
    Note that $N_d^f \left( \sigma \right) = 0$ unless $t_\sigma \mid f$. By \cite[Lemma~15]{st}, for any $3$-admissible positive integer $f$ and any $Y > 0$, we have
    \begin{equation*}
        \sum_{\substack{d \colon \textnormal{fund.disc.}  \\ \left| d \right| < Y}} N_d^f \left( \sigma \right)
        =
        \begin{dcases}
            0 & \text{if}~ t_\sigma \nmid f,\\
            O_\varepsilon \left( Y^{1+ \varepsilon} f^{\varepsilon}  \right) & \text{if}~ t_\sigma \mid f.
        \end{dcases}
    \end{equation*}

    We first prove part \ref{anobou0}. By the bound above, we have
    \begin{equation*}
        N_\beta \left( \sigma , X \right)
        \le \sum_{\substack{f \colon 3\text{-adm.} \\ f< X^{1/ \beta}}} \sum_{\substack{d \colon \textnormal{fund.disc.}  \\ \left| d \right| < Xf^{-\beta}}} N_d^f \left( \sigma \right)
        \ll_\varepsilon \sum_{\substack{f \colon 3\text{-adm.} \\ f< X^{1/ \beta} \\ t_\sigma \mid f}} \left( Xf^{-\beta} \right)^{1 + \varepsilon} f^\varepsilon
        \ll_{\beta , \varepsilon}
        \begin{dcases}
            X^{1/\beta + \varepsilon} t_\sigma^{-1} & \text{if}~ 0 < \beta \le 1,\\
            X^{1 + \varepsilon} t_\sigma^{-\beta} & \text{if}~ 1 < \beta. 
        \end{dcases}
    \end{equation*}

    We next prove part \ref{anobou1}. Let $\frac{2}{5} < \beta < 1$. Pick $1 \le Y \le X$ to be optimized later, and decompose $N_\beta \left( \sigma , X \right)$ as
    \begin{equation*}
        N_\beta \left( \sigma , X \right)
        =
        \sum_{\substack{d \colon \textnormal{fund.disc.}  \\ 3 \neq \left| d \right| < Y}}
        \sum_{\substack{f \colon 3\text{-adm.} \\ f< \left( X / \left| d \right| \right)^{1/ \beta}}} N_d^f \left( \sigma \right)
        + \sum_{\substack{d \colon \textnormal{fund.disc.}  \\ 3 \neq \left| d \right| \ge Y}}
        \sum_{\substack{f \colon 3\text{-adm.} \\ f< \left( X / \left| d \right| \right)^{1/ \beta}}} N_d^f \left( \sigma \right). 
    \end{equation*}
    For the first sum, by Theorem~\ref{sbtt}, \eqref{rbound}, and \eqref{l3def}, we obtain
    \begin{align*}
        &\sum_{\substack{d \colon \textnormal{fund.disc.}  \\ 3 \neq \left| d \right| < Y}}
        \sum_{\substack{f \colon 3\text{-adm.} \\ f< \left( X / \left| d \right| \right)^{1/ \beta}}} N_d^f \left( \sigma \right)\\
        &=
        X^{1/ \beta} \sum_{\substack{d \colon \textnormal{fund.disc.}  \\ 3 \neq \left| d \right| < Y}} \frac{r \left( \sigma , d \right)}{\left| d \right|^{1/ \beta}}
        + \sum_{\substack{d \colon \textnormal{fund.disc.}  \\ 3 \neq \left| d \right| < Y}} E_d \left( \sigma , \left( \frac{X}{\left| d \right|} \right)^{1/ \beta} \right)\\
        &=
        \begin{aligned}[t]
            L_3 \left( \sigma , \frac{1}{\beta} \right) X^{1/ \beta}
            &+ O_\varepsilon \left( X^{1/ \beta} \sum_{\substack{d \colon \textnormal{fund.disc.}  \\ \left| d \right| \ge Y \\ r_\sigma \mid d}} \left| d \right|^{-1/ \beta + \varepsilon} t_\sigma^{-1 + \varepsilon} \right)\\
            &+ O_{\beta , \varepsilon} \left( X^{1/\left( 2 \beta \right) + \varepsilon} Y^{5/4 - 1/ \left( 2 \beta \right) + \varepsilon} u_\sigma^{1/2} t_\sigma^{-1/2} \right)
        \end{aligned}
        \\
        &=
        L_3 \left( \sigma , \frac{1}{\beta} \right) X^{1/ \beta}
        + O_{\beta , \varepsilon} \left( X^{1/ \beta} Y^{1-1/ \beta + \varepsilon} r_\sigma^{-1} t_\sigma^{-1 + \varepsilon} + X^{1/\left( 2 \beta \right) + \varepsilon} Y^{5/4 - 1/ \left( 2 \beta \right) + \varepsilon} u_\sigma^{1/2} t_\sigma^{-1/2} \right).
    \end{align*}
    For the second sum, by the bound established at the beginning of the proof, we have
    \begin{align*}
        \sum_{\substack{d \colon \textnormal{fund.disc.}  \\ 3 \neq \left| d \right| \ge Y}}
        \sum_{\substack{f \colon 3\text{-adm.} \\ f< \left( X / \left| d \right| \right)^{1/ \beta}}} N_d^f \left( \sigma \right)
        &=
        \sum_{\substack{f \colon 3\text{-adm.} \\ f< \left( X / Y \right)^{1/ \beta}}} \sum_{\substack{d \colon \textnormal{fund.disc.}  \\ Y \le \left| d \right| < Xf^{- \beta} \\ d \neq -3}} N_d^f \left( \sigma \right)\\
        &\ll_\varepsilon \sum_{\substack{f \colon 3\text{-adm.} \\ f< \left( X / Y \right)^{1/ \beta} \\ t_\sigma \mid f}} \left( Xf^{- \beta} \right)^{1+ \varepsilon} f^\varepsilon\\
        &\ll_{\beta , \varepsilon} X^{1 + \varepsilon} \left( \frac{X}{Y} \right)^{1/\beta - 1 + \varepsilon} t_\sigma^{-1}\\
        &\ll_{\beta , \varepsilon} X^{1/\beta + \varepsilon} Y^{1- 1/\beta} t_\sigma^{-1}.
    \end{align*}
    Combining these estimates and using $Y \le X$, we obtain
    \begin{equation*}
        N_\beta \left( \sigma , X \right) - L_3 \left( \sigma , \frac{1}{\beta} \right) X^{1/ \beta}
        \ll_{\beta , \varepsilon} X^{1/ \beta + \varepsilon} Y^{1-1/ \beta} t_\sigma^{-1 + \varepsilon} + X^{1/\left( 2 \beta \right) + \varepsilon} Y^{5/4 - 1/ \left( 2 \beta \right)} u_\sigma^{1/2} t_\sigma^{-1/2}.
    \end{equation*}
    Assuming $X^{1/ \beta} \ge u_\sigma t_\sigma$, we choose $Y = X^{\frac{2}{2 + \beta}} \left( u_\sigma t_\sigma \right)^{- \frac{2 \beta}{2 + \beta}}$, which satisfies $1 \le Y \le X$. Since $t_\sigma \le X^{1/\beta}$ allows us to absorb $t_\sigma^\varepsilon$ into $X^\varepsilon$, this yields
    \begin{align*}
        N_\beta \left( \sigma , X \right) - L_3 \left( \sigma , \frac{1}{\beta} \right) X^{1/ \beta}
        &\ll_{\beta , \varepsilon}
        X^{1/ \beta + \varepsilon} Y^{1-1/ \beta} t_\sigma^{-1} + X^{1/\left( 2 \beta \right) + \varepsilon} Y^{5/4 - 1/ \left( 2 \beta \right)} u_\sigma^{1/2} t_\sigma^{-1/2}\\
        &\ll_{\beta , \varepsilon}
        X^{\frac{3}{2 + \beta} + \varepsilon} u_\sigma^{\frac{2 \left( 1- \beta \right)}{2 + \beta}} t_\sigma^{-\frac{3 \beta}{2 + \beta}}.
    \end{align*}
    On the other hand, if $X^{1/ \beta} < u_\sigma t_\sigma$, then by part \ref{anobou0} and Proposition~\ref{coeffsigma}, we have
    \begin{align*}
        N_\beta \left( \sigma , X \right) - L_3 \left( \sigma , 1/ \beta \right) X^{1/ \beta} \ll_{\beta , \varepsilon} X^{1/\beta + \varepsilon} t_\sigma^{-1 + \varepsilon}
        &= X^{\frac{3}{2 + \beta} + \left( 1 + \frac{1}{\beta} \right) \varepsilon} t_\sigma^{-\frac{3 \beta}{2 + \beta}} \left( \frac{X^{1/ \beta}}{t_\sigma} \right)^{\frac{2 \left( 1- \beta \right)}{2 + \beta} - \varepsilon}
        \\
        &\ll_{\beta , \varepsilon}
        X^{\frac{3}{2 + \beta} + \varepsilon} u_\sigma^{\frac{2 \left( 1- \beta \right)}{2 + \beta}} t_\sigma^{-\frac{3 \beta}{2 + \beta}}.
    \end{align*}
    
    We finally prove part \ref{anobou2}. Let $1 < \beta < 2$. Pick $1 \le Z \le X^{1/ \beta}$ to be optimized later, and decompose $N_\beta \left( \sigma , X \right)$ as
    \begin{equation*}
        N_\beta \left( \sigma , X \right)
        = \sum_{\substack{f \colon 3\text{-adm.} \\ f< Z}} \sum_{\substack{d \colon \textnormal{fund.disc.}  \\ \left| d \right| < Xf^{-\beta}}} N_d^f \left( \sigma \right)
        + \sum_{\substack{f \colon 3\text{-adm.} \\ Z \le f < X^{1/ \beta}}} \sum_{\substack{d \colon \textnormal{fund.disc.}  \\ 3 \neq \left| d \right| < Xf^{-\beta}}} N_d^f \left( \sigma \right)
        - \sum_{\substack{f \colon 3\text{-adm.} \\ f< \left( X / 3 \right)^{1/ \beta}}} N_{-3}^f \left( \sigma \right). 
    \end{equation*}
    For the first sum, by Theorem~\ref{btta}, Corollary~\ref{Efsum}, and the bounds for $C_1 \left( \sigma, f \right)$ and $C_2 \left( \sigma, f \right)$ in Section~\ref{sec2}, we obtain
    \begin{align*}
        &\sum_{\substack{f \colon 3\text{-adm.} \\ f< Z}} \sum_{\substack{d \colon \textnormal{fund.disc.}  \\ \left| d \right| < Xf^{-\beta}}} N_d^f \left( \sigma \right)\\
        &=
        X \sum_{\substack{f \colon 3\text{-adm.} \\ f< Z}} \frac{C_1 \left( \sigma, f \right)}{f^{\beta}}
        + X^{5/6} \sum_{\substack{f \colon 3\text{-adm.} \\ f< Z}} \frac{C_2 \left( \sigma, f \right)}{f^{5\beta/6}}
        + \sum_{\substack{f \colon 3\text{-adm.} \\ f< Z}} E^f \left( \sigma , X f^{-\beta} \right)\\
        &=
        \begin{aligned}[t]
            &L_1 \left( \sigma , \beta \right) X
            + L_2 \left( \sigma , \frac{5\beta}{6} \right) X^{5/6}\\
            &- X \sum_{\substack{f \colon 3\text{-adm.} \\ f \ge Z}} \frac{C_1 \left( \sigma, f \right)}{f^{\beta}}
            - X^{5/6} \sum_{\substack{f \colon 3\text{-adm.} \\ f \ge Z}} \frac{C_2 \left( \sigma, f \right)}{f^{5\beta/6}}
            + \sum_{\substack{f \colon 3\text{-adm.} \\ f< Z}} E^f \left( \sigma , X f^{-\beta} \right)
        \end{aligned}
        \\
        &=
        L_1 \left( \sigma , \beta \right) X
        + L_2 \left( \sigma , \frac{5\beta}{6} \right) X^{5/6}+ O_{\beta , \varepsilon} \left( X Z^{1 - \beta} t_\sigma^{-1}
        + X^{2/3 + \varepsilon} Z^{4/3 - 2 \beta/3 + \varepsilon} u_\sigma^{2/3} r_\sigma^{2/3} \right). 
    \end{align*}
    For the second and third sums, the bound at the beginning of the proof gives
    \begin{align*}
        \sum_{\substack{f \colon 3\text{-adm.} \\ Z \le f < X^{1/ \beta}}} \sum_{\substack{d \colon \textnormal{fund.disc.}  \\ 3 \neq \left| d \right| < Xf^{-\beta}}} N_d^f \left( \sigma \right)
        &\ll_\varepsilon
        \sum_{\substack{f \colon 3\text{-adm.} \\ Z \le f < X^{1/ \beta} \\ t_\sigma \mid f}} \left( X f^{-\beta} \right)^{1+ \varepsilon} f^\varepsilon
        \ll_{\beta , \varepsilon} X^{1 + \varepsilon} Z^{1- \beta} t_\sigma^{-1},
        \\
        \sum_{\substack{f \colon 3\text{-adm.} \\ f< \left( X / 3 \right)^{1/ \beta}}} N_{-3}^f \left( \sigma \right)
        &\ll_\varepsilon \sum_{\substack{f \colon 3\text{-adm.} \\ f< \left( X / 3 \right)^{1/ \beta} \\ t_\sigma \mid f}} f^\varepsilon
        \ll_{\beta , \varepsilon} X^{1/ \beta + \varepsilon} t_\sigma^{-1}. 
    \end{align*}
    Combining these estimates and using $Z \le X$ and $\beta < 2$, we obtain
    \begin{align*}
        &N_\beta \left( \sigma , X \right) - L_1 \left( \sigma , \beta \right) X
        - L_2 \left( \sigma , \frac{5\beta}{6} \right) X^{5/6}\\
        &\ll_{\beta , \varepsilon} X^{1+ \varepsilon} Z^{1 - \beta} t_\sigma^{-1}
        + X^{2/3 + \varepsilon} Z^{4/3 - 2 \beta/3} u_\sigma^{2/3} r_\sigma^{2/3}
        + X^{1/ \beta + \varepsilon} t_\sigma^{-1}. 
    \end{align*}
    Assuming $X \ge \left( u_\sigma r_\sigma \right)^2 t_\sigma^3$, we choose $Z= X^{\frac{1}{1+ \beta}} \left( u_\sigma r_\sigma \right)^{-\frac{2}{1+ \beta}} t_\sigma^{-\frac{3}{1 + \beta}}$, which satisfies $1 \le Z \le X^{1/ \beta}$. Substituting this into the bound above (and noting that the third term is absorbed since $\beta > 1$) yields
    \begin{equation*}
        N_\beta \left( \sigma , X \right) - L_1 \left( \sigma , \beta \right) X
        - L_2 \left( \sigma , \frac{5\beta}{6} \right) X^{5/6}
        \ll_{\beta , \varepsilon} X^{\frac{2}{1+ \beta}+ \varepsilon} \left( u_\sigma r_\sigma \right)^{\frac{2 \left( \beta - 1 \right)}{1 + \beta}} t_\sigma^{-\frac{2 \left( 2 - \beta \right)}{1+ \beta}}. 
    \end{equation*}
    On the other hand, if $X < \left( u_\sigma r_\sigma \right)^2 t_\sigma^3$, then by part \ref{anobou0} and Proposition~\ref{coeffsigma}, we have
    \begin{align*}
        N_\beta \left( \sigma , X \right) - L_1 \left( \sigma , \beta \right) X
        - L_2 \left( \sigma , \frac{5\beta}{6} \right) X^{5/6}
        &\ll_{\beta , \varepsilon} X^{1 + \varepsilon} t_\sigma^{-\beta}\\
        &\le X^{1 + \varepsilon} t_\sigma^{-1}\\
        &\le X^{\frac{2}{1+ \beta}+ \varepsilon} \left( u_\sigma r_\sigma \right)^{\frac{2 \left( \beta - 1 \right)}{1 + \beta}} t_\sigma^{-\frac{2 \left( 2 - \beta \right)}{1+ \beta}}. 
    \end{align*}
    This completes the proof. 
\end{proof}

\begin{rem}\label{rmgene}
    Theorem~\ref{maintheorem} extends to more general collections $\sigma = \left( \sigma_v \right)$ obtained by relaxing the condition for $p \ge 5$ so that $\sigma_p$ is a union of splitting types for finitely many primes $p \ge 5$ and $\sigma_p = \mathscr{A}_p$ otherwise. For such a collection $\sigma$, define $u'_\sigma$, $r'_\sigma$, and $t'_\sigma$ to be the products of those primes $p \ge 5$ with $\sigma_p \neq \mathscr{A}_p$ for which $\sigma_p$ contains at least one unramified splitting type, $\sigma_p$ contains $( 1^2 1)$ but no unramified splitting types, and $\sigma_p = (1^3)$, respectively. For $\beta \ge 2$, the proof of Theorem~\ref{maintheorem} applies directly to such $\sigma$ without modification. For $\beta < 2$, splitting $\sigma_p$ into its unramified, $(1^2 1)$, and $(1^3)$ parts at each prime $p \mid u'_\sigma r'_\sigma$ decomposes the set of cubic fields in $\sigma$ into a disjoint union of at most $3^{\omega \left( u'_\sigma \right)} 2^{\omega \left( {r'_\sigma} \right)} \ll_\varepsilon {u'_\sigma}^\varepsilon {r'_\sigma}^\varepsilon$ sets defined by pure collections, and we may sum Theorem~\ref{maintheorem} over them. In both cases, we obtain an asymptotic formula for $N_{\beta} \left( \sigma , X \right)$ with error term
    \begin{equation*}
        \begin{dcases}
            O_{\beta, \varepsilon} \left( X^{1/ \left( 2 \beta \right) + \varepsilon} {u'_\sigma}^{1/2 + \varepsilon} {r'_\sigma}^{\varepsilon}{t'_\sigma}^{-1/2} \right)
            &\text{if}~\beta \le \frac{2}{5},\\
            O_{\beta, \varepsilon} \left( X^{\frac{16}{10 + 7\beta} + \varepsilon}
            {u'_\sigma}^{\frac{4 + 6 \beta}{10 + 7\beta} + \varepsilon}
            {r'_\sigma}^{\frac{10 \beta -4}{10 + 7\beta} + \varepsilon}
            {t'_\sigma}^{\frac{-8 + 4 \beta}{10 + 7 \beta}} \right)
            &\text{if}~\frac{2}{5} < \beta < 2,\\
            O_{\beta, \varepsilon} \left( X^{2/3 + \varepsilon} {u'_\sigma}^{2/3} {r'_\sigma}^{2/3} \right)
            &\text{if}~\beta \ge 2.
        \end{dcases}
    \end{equation*}
    Theorem~\ref{anabou} also extends to such $\sigma$ by the same argument. 
\end{rem}

\section{\texorpdfstring{$S_3$}{S3}-sextic fields: Proof of Theorem~\ref{s3sextic}}\label{pos3sextic}
In this section, we establish the following theorem, which generalizes Theorem~\ref{s3sextic} to counting $S_3$-sextic fields with specified local conditions. 

Let $\Sigma = \left( \Sigma_p \right)_p$ be a collection of local conditions for $S_3$-sextic fields over all primes $p$. For each prime $p$, we define $\Sigma_p$ to be a set of splitting types of $S_3$-sextic fields at $p$. We assume that for all but finitely many primes $p$, $\Sigma_p$ consists of all possible splitting types at $p$. All possible splitting types are explicitly given as follows:
\begin{itemize}
    \item \makebox[3cm][l]{for $p=3$ \hfill :} $(111111), (222) , (33) , (1^2 1^2 1^2) , (1^3 1^3) , (2^3) , (1^6)$;
    \item \makebox[3cm][l]{for $p \equiv 1 \pmod{3}$ \hfill :} $(111111), (222) , (33) , (1^2 1^2 1^2) , (1^3 1^3)$; 
    \item \makebox[3cm][l]{for $p \equiv 2 \pmod{3}$ \hfill :} $(111111), (222) , (33) , (1^2 1^2 1^2) , (2^3)$. 
\end{itemize}
We say that $\Sigma = \left( \Sigma_p \right)_p$ is \textit{pure} if, for every prime $p$, $\Sigma_p$ consists of either a single possible splitting type or all possible types at $p$. For a pure collection $\Sigma = \left( \Sigma_p \right)_p$, we define $u_\Sigma$, $r_\Sigma$, and $t_\Sigma$ to be the products of those primes $p \ge 5$ for which $\Sigma_p \subseteq \left\{ (111111), (222), (33) \right\}$, $\Sigma_p = \left\{ (1^2 1^2 1^2) \right\}$, and $\Sigma_p \subseteq \left\{ (1^3 1^3), (2^3) \right\}$, respectively. We say that an $S_3$-sextic field $F$ satisfies $\Sigma = \left( \Sigma_p \right)_p$ if, for every prime $p$, the splitting type of $F$ at $p$ is an element of $\Sigma_p$. We denote by $N^{\pm}_6 \left( S_3 , X ; \Sigma \right)$ the number of isomorphism classes of $S_3$-sextic fields $F$ satisfying $\Sigma$ such that $0 < \pm \disc \left( F \right) < X$. 

\begin{thm}\label{s3sextic-gene}
    Let $\Sigma$ be a pure collection of local conditions for $S_3$-sextic fields as above. Then, for $X \ge 1$, we have
    \begin{equation*}
        N^{\pm}_6 \left( S_3 , X ; \Sigma \right)
        =
        c_6^\pm \left( \Sigma \right) X^{1/3}
        + k_6^\pm \left( \Sigma \right)
        X^{5/18}
        + O_\varepsilon \left( X^{8/29 + \varepsilon} u_\Sigma^{18/29} r_\Sigma^{14/29} t_\Sigma^{-4/29} \right),
    \end{equation*}
    where the constants $c_6^\pm \left( \Sigma \right)$ and $k_6^\pm \left( \Sigma \right)$ are explicitly given in \eqref{c6Sigma} and \eqref{k6Sigma}. 
\end{thm}

\begin{proof}
The isomorphism classes of Galois sextic fields with Galois group $S_3$ are in one-to-one correspondence with the isomorphism classes of non-cyclic cubic fields $K$ by associating each $K$ with its Galois closure $\widetilde{K}$ over $\Q$ (noting that the three cubic subfields of $\widetilde{K}$ are all isomorphic to $K$), and the discriminant of the Galois closure is given by $\disc \bigl( \widetilde{K} \bigr) = {\rk{D}}^3 {\rk{F}}^4$. Furthermore, for a prime $p$, when the Galois closure $\widetilde{K}$ has the splitting type $(111111)$, $(222)$, $(33)$, or $(1^2 1^2 1^2)$, $K$ has the splitting type $(111)$, $(21)$, $(3)$, or $(1^2 1)$, respectively. When $\widetilde{K}$ has $(1^3 1^3)$, $(2^3)$, or $(1^6)$, $K$ is always totally ramified at $p$, while the quadratic resolvent field of $K$ is split, inert, or ramified, respectively. 

Let $\Sigma = \left( \Sigma_p \right)_p$ be a pure collection of local conditions for $S_3$-sextic fields. Based on the correspondence described above, for each prime $p$, $\Sigma_p$ defines a local condition $\sigma_p$ for cubic fields. This induces a pure collection of local conditions $\sigma^{\pm} = \left( \sigma_v \right)_v$ for cubic fields, where $\sigma_\infty = \left\{ \R^3 \right\}$ for the sign $+$ and $\sigma_\infty = \left\{ \R \times \C \right\}$ for the sign $-$. By construction, we have $u_\Sigma = u_{\sigma^{\pm}}$, $r_\Sigma = r_{\sigma^{\pm}}$, and $t_\Sigma = t_{\sigma^{\pm}}$. Using $\sigma^\pm$, the counting function decomposes as
\begin{align*}
    N^{\pm}_6 \left( S_3 , X ; \Sigma \right)
    &= \# \left\{ K \in \sigma^{\pm} ~\middle\vert~ 0< \pm \rk{D}^3 \rk{F}^4 < X , \rk{D} \neq 1 \right\}\\
    &= N_{4/3} \left( \sigma^{\pm} , X^{1/3} \right)
    + \Nfixdpuresig{\left( X/{27} \right)^{1/4}}{\sigma^{\pm}}
    - \Nfixdcycsig{X^{1/4}}{\sigma^{\pm}}.
\end{align*}
Applying Theorem~\ref{maintheorem} with $\beta =\frac{4}{3}$, we obtain
\begin{equation*}
    N_{4/3} \left( \sigma^{\pm} , X^{1/3} \right)
    = L_1 \left( \sigma^{\pm} , \frac{4}{3} \right) X^{1/3} 
    + L_2 \left( \sigma^{\pm} , \frac{10}{9} \right) X^{5/18}
    + O_\varepsilon \left( X^{8/29 + \varepsilon} u_{\sigma^\pm}^{18/29} r_{\sigma^\pm}^{14/29} t_{\sigma^\pm}^{-4/29}  \right).
\end{equation*}
For the remaining terms, we immediately have
\begin{equation*}
    \Nfixdpuresig{\left( X/{27} \right)^{1/4}}{\sigma^+} =
    \Nfixdcycsig{X^{1/4}}{\sigma^-} = 0.
\end{equation*}
On the other hand, using Theorem~\ref{sbtt} and the bounds \eqref{rbound} and \eqref{kappabound}, we obtain
\begin{align*}
    &\Nfixdpuresig{\left( X/{27} \right)^{1/4}}{\sigma^-}\\
    &=
    r \left( \sigma^- , -3 \right) \left( \frac{X}{27} \right)^{1/4} \left( \log \left( \frac{X}{27} \right)^{1/4} + \kappa \left( \sigma^- \right) \right)
    + E_{-3} \left( \sigma^- , \left( \frac{X}{27} \right)^{1/4} \right)\\
    &\ll_\varepsilon
    X^{1/4 + \varepsilon} u_{\sigma^-}^{1/2} t_{\sigma^-}^{-1/2}
\end{align*}
and
\begin{equation*}
    \Nfixdcycsig{X^{1/4}}{\sigma^{+}}
    =
    r \left( \sigma^+ , 1 \right) X^{1/4}
    + E_{1} \left( \sigma^+ , X^{1/4} \right) \ll_\varepsilon X^{1/4 + \varepsilon} u_{\sigma^+}^{1/2} t_{\sigma^+}^{-1/2}.
\end{equation*}
Combining these estimates yields
\begin{equation*}
    N^{\pm}_6 \left( S_3 , X ; \Sigma \right)
    = L_1 \left( \sigma^{\pm} , \frac{4}{3} \right) X^{1/3} 
    + L_2 \left( \sigma^{\pm} , \frac{10}{9} \right) X^{5/18}
    + O_\varepsilon \left( X^{8/29 + \varepsilon} u_\Sigma^{18/29} r_\Sigma^{14/29} t_\Sigma^{-4/29}  \right).
\end{equation*}
This completes the proof, with $c_6^\pm \left( \Sigma \right) = L_1 \left( \sigma^{\pm} , \frac{4}{3} \right)$ and $k_6^\pm \left( \Sigma \right) = L_2 \left( \sigma^{\pm} , \frac{10}{9} \right)$. 
\end{proof}

We now give explicit expressions for the constants $c_6^\pm \left( \Sigma \right)$ and $k_6^\pm \left( \Sigma \right)$. By the Euler product representations of $L_1 \left( \sigma^{\pm} , s \right)$ and $L_2 \left( \sigma^{\pm} , s \right)$ in Section~\ref{sec2}, we have
\begin{align}
    c_6^\pm \left( \Sigma \right) &= \frac{c^\pm}{12} \prod_{p} c_p \left( \Sigma _p\right) \left( 1- \frac{1}{p} \right),\label{c6Sigma}\\
    k_6^\pm \left( \Sigma \right) &= \frac{4 k^\pm \zeta \left( 1/3 \right)}{5 \Gamma \left( 2/3 \right)^3} \prod_{p} k_p \left( \Sigma _p\right) \frac{1- p^{-2/3}}{1+ p^{-1}},\label{k6Sigma}
\end{align}
where $c^+ = 1$, $c^- = 3$, $k^+ = 1$, $k^- = \sqrt{3}$, and
\begin{equation*}
    c_p \left( \Sigma_p \right)
    = c_p \left( \sigma_p^\pm, \frac{4}{3} \right)
    \quad \text{and} \quad
    k_p \left( \Sigma _p\right)
    = k_p \left( \sigma_p^\pm, \frac{10}{9} \right) \frac{\left( 1- p^{-5/3} \right) \left( 1+ p^{-1} \right)}{1- p^{-2/3}}.
\end{equation*}
Table~\ref{s3keisuu} summarizes the values of $c_p \left( \Sigma _p\right)$ and $k_p \left( \Sigma_p \right)$ for each splitting type $\Sigma_p$, together with the corresponding local condition $\sigma_p$ for cubic fields. The values of $c_p \left( \Sigma _p\right)$ and $k_p \left( \Sigma_p \right)$ are computed using the formulas in Section~\ref{sec2}, based on this correspondence. 

\begin{table}[ht]
    \centering
    \begin{NiceTabular}{cl|c|c|c}[cell-space-limits=3pt]
        $\Sigma_p$ && $\sigma_p$ & $c_p \left( \Sigma _p\right)$
        & $k_p \left( \Sigma_p \right)$
        \\
        \hline
        \hline
        $(111111)$ && $(111)$ & $\frac{1}{6}$ & $\frac{\left( 1+ p^{-1/3} \right)^2}{6}$
        \\
        \hline
        $(222)$ && $(21)$ & $\frac{1}{2}$ & $\frac{1+ p^{-2/3}}{2}$
        \\
        \hline
        $(33)$ && $(3)$ & $\frac{1}{3}$ & $\frac{1- p^{-1/3} + p^{-2/3}}{3}$
        \\
        \hline
        $( 1^2 1^2 1^2 )$ && $(1^2 1)$ & $\frac{1}{p}$ & $\frac{1+ p^{-1/3}}{p}$
        \\
        \hline
        \Block{2-1}{$( 1^3 1^3 )$} & $p = 3 $ & $(1^3)_{4+}$ & $\frac{1}{3^{8/3}}$ & $\frac{1}{3^{26/9}}$
        \\
        \Hline[tikz=dashed]
        & $p \equiv 1 \pmod{3}$ & $(1^3)$ & $\frac{1}{p^{4/3}}$ & $\frac{1}{p^{13/9}}$
        \\
        \hline
        \Block{2-1}{$( 2^3 )$} & $p = 3$ & $(1^3)_{4-}$ & $\frac{1}{3^{8/3}}$ & $\frac{1}{3^{26/9}}$
        \\
        \Hline[tikz=dashed] 
        & $p \equiv 2 \pmod{3}$ & $(1^3)$ & $\frac{1}{p^{4/3}}$ & $\frac{1}{p^{13/9}}$
        \\
        \hline
        $( 1^6 )$ & $p=3$ & $(1^3)_3 \cup (1^3)_5$ & $\frac{2}{3^{7/3}} + \frac{1}{3^{8/3}}$ & $\frac{2}{3^{22/9}} + \frac{1}{3^{26/9}}$
    \end{NiceTabular}
    \caption{Values of $c_p \left( \Sigma _p\right)$ and $k_p \left( \Sigma_p \right)$}
    \label{s3keisuu}
\end{table}

\begin{rem}
    In \cite[Section~4]{tt3}, the ratios of local contributions for $(111111)$, $(222)$, $(33)$, $(1^2 1^2 1^2)$, and $(1^3 1^3)$ are discussed. We note that our computations in Table~\ref{s3keisuu} for $p \equiv 2 \pmod{3}$ and $p=3$ differ from the ratios provided there. In particular, their ratios do not account for $(2^3)$ and $(1^6)$ which arise for such primes. It appears that the previous ratios are incorrect for these cases. 
\end{rem}

Taking $\Sigma_p$ to be the set of all possible splitting types for every prime $p$ yields Theorem~\ref{s3sextic} with
\begin{align}
    &c_6^\pm = \frac{c^\pm}{18} \left( \frac{4}{3} + \frac{1}{3^{5/3}} + \frac{2}{3^{7/3}} \right) \prod_{p \neq 3} \left( 1 + \frac{1}{p} + \frac{1}{p^{4/3}} \right) \left( 1- \frac{1}{p} \right), \label{c6}\\
    \begin{split}
    k_6^\pm =
    \frac{k^\pm \zeta \left( 1/3 \right)}{5 \Gamma \left( 2/3 \right)^3} \left( \frac{11}{3} - \frac{1}{3^{2/3}} + \frac{1}{3^{8/9}} + \frac{2}{3^{13/9}} - \frac{1}{3^{14/9}} -
    \frac{2}{3^{19/9}} \right)\\
    \times \prod_{p \neq 3} \left\{ 1+ \frac{1}{p^{4/9} \left( p+1 \right)} \left( 1 -  \frac{1}{p^{2/9}} - \frac{1}{p^{5/9}} - \frac{1}{p^{2/3}} \right) \right\}. 
    \end{split}
    \label{k6}
\end{align}

\section{Radical of the discriminant: Proof of Theorem~\ref{radical}}\label{poradical}
In this section, we establish the following theorem, which generalizes Theorem~\ref{radical} to counting cubic fields with specified local conditions. For a pure collection $\sigma$, we define
\begin{equation*}
    N_{\mathrm{R}} \left( \sigma , X \right)
    \coloneqq
    \# \left\{ K \in \sigma ~\middle\vert~ \rk{R} < X \right\}.
\end{equation*}

\begin{thm}\label{radical-gene}
    Let $\sigma$ be a pure collection. Then there exist constants $a_{\mathrm{R}} \left( \sigma \right)$ and $b_{\mathrm{R}} \left( \sigma \right)$ such that for $X \ge 1$, 
    \begin{equation*}
        N_{\mathrm{R}} \left( \sigma , X \right)
        = a_{\mathrm{R}} \left( \sigma \right) X \log X + b_{\mathrm{R}} \left( \sigma \right) X + O_{\varepsilon} \left( X^{16/17 + \varepsilon} u_\sigma^{10/17} r_\sigma^{6/17} t_\sigma^{-4/17} \right).
    \end{equation*}
\end{thm}

\begin{proof}
First, to apply Theorem~\ref{maintheorem}, we investigate the difference between $\rk{R}$ and $\disc_1 \left( K \right)$ for a cubic field $K$. For each prime $p$, the possible values for the $p$-part of this difference are given by
\begin{equation*}
    \left\{ v_p \left( \frac{ \rk{D} \rk{F}}{\rk{R}} \right) ~\middle\vert~ K \colon \text{cubic field} \right\}
    =
    \begin{dcases}
        \left\{ 0 , 1 , 2 \right\} & \mathrm{if}~ p=2, \\
        \left\{ 0 , 1 , 2 \right\} & \mathrm{if}~ p=3, \\
        \left\{ 0 \right\} & \mathrm{if}~ p \ge 5.
    \end{dcases}
\end{equation*}
Furthermore, for each $a = \left( a_1 , a_2 \right) \in \mathcal{E}_p$, the value $v_p \left( \disc_1 \left( K \right) / \rk{R} \right)$ is determined independently of the cubic fields $K$ satisfying $K \otimes_\Q \Q_p \in \mathscr{A}_p \left( a \right)$. Thus, we define $\varphi_p \left( a \right) = \varphi_p \left( a_1 ,  a_2 \right)$ to be this value. It follows that $\varphi_p \left( a_1 , a_2 \right) = \max \left\{ a_1 + a_2 -1 , 0 \right\}$.

Next, for integers $n,m \in \left\{ 0,1,2 \right\}$, we define the collection of local conditions $\sigma_{\mathrm{R}} \left( n,m \right) = \left( \sigma_{\mathrm{R}} \left( n,m \right)_v  \right)_v$ by setting, for each place $v$ of $\Q$, 
\begin{equation*}
    \sigma_{\mathrm{R}} \left( n,m \right)_v \coloneqq
    \begin{dcases}
        \mathscr{A}^{\left( n \right)}_2 & \mathrm{if}~ v= 2,\\
        \mathscr{A}^{\left( m \right)}_3 & \mathrm{if}~ v= 3,\\
        \mathscr{A}_v & \mathrm{if}~ v \ge 5,v= \infty
    \end{dcases}
\end{equation*}
where
\begin{align*}
    \mathscr{A}^{\left( n \right)}_2
    &=
    \bigcup_{\substack{a \in \mathcal{E}_2 \\ \varphi_2 \left( a \right) = n}} \mathscr{A}_2 \left( a \right)
    =
    \begin{dcases}
        \mathscr{A}_2 \left( 0 , 0 \right) \cup \mathscr{A}_2 \left( 0 , 1 \right) & \mathrm{if}~ n=0,\\
        \mathscr{A}_2 \left( 2,0 \right) & \mathrm{if}~ n=1,\\
        \mathscr{A}_2 \left( 3,0 \right) & \mathrm{if}~ n=2,
    \end{dcases}\\
    \mathscr{A}^{\left( m \right)}_3
    &=
    \bigcup_{\substack{a \in \mathcal{E}_3 \\ \varphi_3 \left( a \right) = m
    }} \mathscr{A}_3 \left( a \right)
    =
    \begin{dcases}
        \mathscr{A}_3 \left( 0 , 0 \right) \cup \mathscr{A}_3 \left( 1 , 0 \right) & \mathrm{if}~ m=0,\\
        \mathscr{A}_3 \left( 1 , 1 \right) \cup \mathscr{A}_3 \left( 0 , 2 \right) & \mathrm{if}~ m=1,\\
        \mathscr{A}_3 \left( 1,2 \right) & \mathrm{if}~ m=2.
    \end{dcases}
\end{align*}
For a pure collection $\sigma = \left( \sigma_v \right)_v$, we define $\sigma \cap \sigma_{\mathrm{R}} \left( n,m \right) \coloneqq \left( \sigma_v \cap \sigma_{\mathrm{R}} \left( n,m \right)_v \right)_v$, which is consistent with our abuse of notation identifying a collection of local conditions with the corresponding set of cubic fields. Each $\sigma \cap \sigma_{\mathrm{R}} \left( n,m \right)$ is again a pure collection satisfying $u_{\sigma \cap \sigma_{\mathrm{R}} \left( n,m \right)} = u_\sigma$, $r_{\sigma \cap \sigma_{\mathrm{R}} \left( n,m \right)} = r_\sigma$, and $t_{\sigma \cap \sigma_{\mathrm{R}} \left( n,m \right)} = t_\sigma$. Using these collections, the counting function $N_{\mathrm{R}} \left( \sigma , X \right)$ can be decomposed as follows:
\begin{equation*}
    N_{\mathrm{R}} \left( \sigma , X \right)
    =
    \sum_{0 \le n,m \le 2} N_1 \left( \sigma \cap \sigma_{\mathrm{R}} \left( n,m \right) , 2^n 3^m X \right)
    + \sum_{0 \le n,m \le 2} N_1^{\mathrm{pr}} \left( \sigma \cap \sigma_{\mathrm{R}} \left( n,m \right) , 2^n 3^m X \right).
\end{equation*}

First, we estimate the contribution of pure cubic fields to the second term in the decomposition of $N_{\mathrm{R}} \left( \sigma , X \right)$. Since $v_2 \left( -3 \right) = 0$, we have $N_1^{\mathrm{pr}} \left( \sigma \cap \sigma_{\mathrm{R}} \left( n,m \right) , 2^n 3^m X \right) = 0$ for $n = 1,2$. Applying Theorem~\ref{sbtt}, we obtain
\begin{align*}
    &\sum_{0 \le n,m \le 2} N_1^{\mathrm{pr}} \left( \sigma \cap \sigma_{\mathrm{R}} \left( n,m \right) , 2^n 3^m X \right)\\
    &= \sum_{0 \le m \le 2} N_1^{\mathrm{pr}} \left( \sigma \cap \sigma_{\mathrm{R}} \left( 0,m \right) , 3^m X \right)\\
    &=
    \sum_{0 \le m \le 2}
    \Nfixdpuresig{3^{m-1} X}{\sigma \cap \sigma_{\mathrm{R}} \left( 0,m \right)}\\
    &=
    \begin{aligned}[t]
        \sum_{0 \le m \le 2}
        r \left( \sigma \cap \sigma_{\mathrm{R}} \left( 0,m \right) , -3 \right) 3^{m-1} X \left( \left( m - 1 \right) \log 3 + \log X + \kappa \left( \sigma \cap \sigma_{\mathrm{R}} \left( 0,m \right) \right) \right)&\\
        + O_\varepsilon \left( X^{1/2 + \varepsilon} u_\sigma^{1/2} t_\sigma^{-1/2} \right)&
    \end{aligned}
    \\
    &=
    A^{\mathrm{pr}}_{\mathrm{R}} \left( \sigma \right) X \log X
    + B^{\mathrm{pr}}_{\mathrm{R}} \left( \sigma \right) X
    + O_\varepsilon \left( X^{1/2 + \varepsilon} u_\sigma^{1/2} t_\sigma^{-1/2} \right),
\end{align*}
where
\begin{align*}
    A^{\mathrm{pr}}_{\mathrm{R}} \left( \sigma \right) &= \sum_{0 \le m \le 2} 3^{m-1} r \left( \sigma \cap \sigma_{\mathrm{R}} \left( 0,m \right) , -3 \right),\\
    B^{\mathrm{pr}}_{\mathrm{R}} \left( \sigma \right)
    &= \sum_{0 \le m \le 2} 3^{m-1} r \left( \sigma \cap \sigma_{\mathrm{R}} \left( 0,m \right) , -3 \right) \left( \left( m - 1 \right) \log 3 + \kappa \left( \sigma \cap \sigma_{\mathrm{R}} \left( 0,m \right) \right) \right).
\end{align*}

Next, we estimate the first term in the decomposition of $N_{\mathrm{R}} \left( \sigma , X \right)$. Applying Theorem~\ref{maintheorem} with $\beta = 1$, we obtain
\begin{align*}
    &\sum_{0 \le n,m \le 2} N_1 \left( \sigma \cap \sigma_{\mathrm{R}} \left( n,m \right) , 2^n 3^m X \right)\\
    &= 
    \begin{aligned}[t]
        &\sum_{0 \le n,m \le 2} 2^n 3^m A \left( \sigma \cap \sigma_{\mathrm{R}} \left( n,m \right) \right) X \left( n \log 2 + m \log 3 + \log X \right)\\
        & +\sum_{0 \le n,m \le 2} 2^n 3^m \left( A \left( \sigma \cap \sigma_{\mathrm{R}} \left( n,m \right) \right) + \int_1^\infty \frac{E_\mathrm{F} \left( \sigma \cap \sigma_{\mathrm{R}} \left( n,m \right) , x \right) + E_\mathrm{D} \left( \sigma \cap \sigma_{\mathrm{R}} \left( n,m \right) , x \right)}{x^2} dx \right) X\\
        &\quad \quad + O_\varepsilon \left( X^{16/17 + \varepsilon} u_\sigma^{10/17} r_\sigma^{6/17} t_\sigma^{-4/17} \right)\\
    \end{aligned}\\
    &=
    \begin{aligned}[t]
        A_{\mathrm{R}} \left( \sigma \right) X \log X + 
        \left(
        B_{\mathrm{R}} \left( \sigma \right) + \int_1^\infty \frac{E_{\mathrm{F} , \mathrm{R}} \left( \sigma , x \right) + E_{\mathrm{D} , \mathrm{R}} \left( \sigma , x \right)}{x^2} dx
        \right) X&\\
        + O_\varepsilon \left( X^{16/17 + \varepsilon} u_\sigma^{10/17} r_\sigma^{6/17} t_\sigma^{-4/17} \right),&
    \end{aligned}
\end{align*}
where
\begin{align*}
    A_{\mathrm{R}} \left( \sigma \right) &= \sum_{0 \le n,m \le 2} 2^n 3^m A \left( \sigma \cap \sigma_{\mathrm{R}} \left( n,m \right) \right),\\
    B_{\mathrm{R}} \left( \sigma \right) &= \sum_{0 \le n,m \le 2} 2^n 3^m A \left( \sigma \cap \sigma_{\mathrm{R}} \left( n,m \right) \right) \left( 1 + n \log 2 + m \log 3 \right),\\
    E_{\mathrm{F} , \mathrm{R}} \left( \sigma , x \right)
    &= \sum_{0 \le n,m \le 2} 2^n 3^m E_\mathrm{F} \left( \sigma \cap \sigma_{\mathrm{R}} \left( n,m \right) , x \right),\\
    E_{\mathrm{D} , \mathrm{R}} \left( \sigma , x \right)
    &= \sum_{0 \le n,m \le 2} 2^n 3^m E_\mathrm{D} \left( \sigma \cap \sigma_{\mathrm{R}} \left( n,m \right) , x \right).
\end{align*}

Combining these results completes the proof of Theorem~\ref{radical-gene}, with 
\begin{align*}
    a_{\mathrm{R}} \left( \sigma \right)
    &= A_{\mathrm{R}} \left( \sigma \right) + A^{\mathrm{pr}}_{\mathrm{R}} \left( \sigma \right),
    \\
    b_{\mathrm{R}} \left( \sigma \right)
    &= B_{\mathrm{R}} \left( \sigma \right) + \int_1^\infty \frac{E_{\mathrm{F} , \mathrm{R}} \left( \sigma , x \right) + E_{\mathrm{D} , \mathrm{R}} \left( \sigma , x \right)}{x^2} dx + B^{\mathrm{pr}}_{\mathrm{R}} \left( \sigma \right).
\end{align*}
\end{proof}

Taking $\sigma = \mathscr{A}^\pm$ in Theorem~\ref{radical-gene} immediately yields Theorem~\ref{radical} with $a^\pm_{\mathrm{R}} = a_{\mathrm{R}} \left( \mathscr{A}^\pm \right)$ and $b^\pm_{\mathrm{R}} = b_{\mathrm{R}} \left( \mathscr{A}^\pm \right)$. We now compute $a^\pm_{\mathrm{R}}$ and $b^\pm_{\mathrm{R}}$ explicitly. For convenience, we write $\sigma_{\mathrm{R}}^\pm \left( n,m \right) = \mathscr{A}^\pm \cap \sigma_{\mathrm{R}} \left( n,m \right)$ and $A^\pm_{\mathrm{R}} = A_{\mathrm{R}} \left( \mathscr{A}^\pm \right)$. 

Note that $A^{\mathrm{pr}}_{\mathrm{R}} \left( \mathscr{A}^+ \right) = B^{\mathrm{pr}}_{\mathrm{R}} \left( \mathscr{A}^+ \right) = 0$. For the negative sign, by \eqref{aboconv-3}, \eqref{kappa}, and Table~\ref{wpd}, we have
\begin{align*}
    r \left( \sigma_{\mathrm{R}}^- \left( 0,m \right) , -3 \right)
    &=
    \prod_p \left( 1 + \frac{2}{p} \right) \left( 1 - \frac{1}{p} \right)^2
    \times
    \begin{dcases}
        \frac{1}{10} &\text{if~} m=0,\\
        \frac{1}{15} &\text{if~} m=1,2, 
    \end{dcases}
    \\
    \kappa \left( \sigma_{\mathrm{R}}^- \left( 0,m \right) \right)
    &=
    2 \gamma - 1 - \left( m-1 \right) \log 3
    + 6 \sum_{p \neq 3} \frac{\log p}{\left( p + 2 \right) \left( p - 1 \right)},
\end{align*}
and hence
\begin{align*}
    A^{\mathrm{pr}}_{\mathrm{R}} \left( \mathscr{A}^- \right)
    &= \frac{3}{10} \prod_p \left( 1 + \frac{2}{p} \right) \left( 1 - \frac{1}{p} \right)^2,\\
    B^{\mathrm{pr}}_{\mathrm{R}} \left( \mathscr{A}^- \right)
    &= 
    \frac{3}{10}
    \left( 2 \gamma - 1 + 6 \sum_{p \neq 3} \frac{\log p}{\left( p + 2 \right) \left( p - 1 \right)} \right) \prod_p \left( 1 + \frac{2}{p} \right) \left( 1 - \frac{1}{p} \right)^2.
\end{align*}
From Table~\ref{ck}, we have
\begin{align}
    c_2 \left( \sigma_{\mathrm{R}} \left( n,m \right)_2 , s \right)
    &= c_2 \left( \mathscr{A}^{\left( n \right)}_2 , s \right)
    =
    \begin{dcases}
        1 + \frac{1}{2^s} & \mathrm{if}~ n=0,\\
        \frac{1}{4} & \mathrm{if}~ n=1 , 2,
    \end{dcases} \label{r2factor} \\
    c_3 \left( \sigma_{\mathrm{R}} \left( n,m \right)_3 , s \right)
    &= c_3 \left( \mathscr{A}^{\left( m \right)}_3 , s \right)
    =
    \begin{dcases}
        \frac{4}{3} & \mathrm{if}~ m=0,\\
        \frac{2}{3^{s+1}} + \frac{2}{3^{2s}} & \mathrm{if}~ m=1,\\
        \frac{1}{3^{2s}} & \mathrm{if}~ m=2.
    \end{dcases}
    \label{r3factor}
\end{align}
Therefore, we obtain
\begin{align*}
    A_{\mathrm{R}}^\pm
    = A_{\mathrm{R}} \left( \mathscr{A}^\pm \right)
    &= \sum_{0 \le n,m \le 2} 2^n 3^m A \left( \sigma_{\mathrm{R}}^\pm \left( n,m \right) \right)
    = \frac{11}{40} c^{\pm}
    \prod_{p} \left( 1+ \frac{2}{p} \right)
    \left( 1- \frac{1}{p} \right)^2,\\
    B_{\mathrm{R}} \left( \mathscr{A}^\pm \right)
    &=
    \sum_{0 \le n,m \le 2} 2^n 3^m \left( 1+ n \log 2 + m \log 3 \right) A \left( \sigma_{\mathrm{R}}^\pm \left( n,m \right) \right)\\
    &= \frac{11}{40} c^{\pm} \left( 1 + \frac{5}{6} \log 2 + \frac{10}{11} \log 3 \right)
    \prod_{p} \left( 1+ \frac{2}{p} \right)
    \left( 1- \frac{1}{p} \right)^2.
\end{align*}

Next, we define 
\begin{align*}
    C^{\pm}_{\mathrm{R}} \left( f \right) 
    &\coloneqq \sum_{0 \le n,m \le 2} 2^n 3^m C_1 \left( \sigma_{\mathrm{R}}^\pm \left( n,m \right) , f \right),\\
    r_{\mathrm{R}} \left( d \right)
    &\coloneqq
    \sum_{0 \le n,m \le 2} 2^n 3^m r \left( \sigma_{\mathrm{R}} \left( n,m \right) , d \right),\\
    L^{\pm}_{1,\mathrm{R}} \left( s \right) 
    &\coloneqq \sum_{0 \le n,m \le 2} 2^n 3^m L_1 \left( \sigma_{\mathrm{R}}^\pm \left( n,m \right) , s \right)
    = \sum_{f \colon 3\text{-adm.}} \frac{C^{\pm}_{\mathrm{R}} \left( f \right)}{f^s},\\
    L^{\pm}_{3,\mathrm{R}} \left( s \right)
    &\coloneqq
    \sum_{0 \le n,m \le 2} 2^n 3^m L_3 \left( \sigma_{\mathrm{R}}^\pm \left( n,m \right) , s \right)
    =\sum_{\substack{d \colon \text{fund.disc.}  \\ 0 < \pm d \neq 3}} \frac{r_{\mathrm{R}} \left( d \right) }{\left| d \right|^s}.
\end{align*}
It follows from Proposition~\ref{c1} and Theorem~\ref{averd} that
\begin{align*}
    E^{\pm}_{\mathrm{F} , \mathrm{R}} \left( Z \right)
    &= \sum_{\substack{f \colon 3\text{-adm.} \\ f<Z}} C^{\pm}_{\mathrm{R}} \left( f \right) - A_{\mathrm{R}}^\pm Z
    \ll_\varepsilon Z^{1/2 + \varepsilon},\\
    E^{\pm}_{\mathrm{D} , \mathrm{R}} \left( Y \right)
    &= \sum_{\substack{d \colon \textnormal{fund.disc.}  \\ 0 < \pm d < Y \\ d \neq -3}}
    r_{\mathrm{R}} \left( d \right) - A_{\mathrm{R}}^\pm Y
    \ll_\varepsilon Y^{2/3 + \varepsilon}.
\end{align*}
Furthermore, from \eqref{r2factor} and \eqref{r3factor}, we obtain the following Euler product representation, which converges absolutely for $\Re \left( s \right) > 1$:
\begin{equation*}
    L^{\pm}_{1,\mathrm{R}} \left( s \right)
    = \frac{c^{\pm}}{36}
    \left( \frac{5}{2}+ \frac{1}{2^s} \right)
    \left( \frac{4}{3} + \frac{2}{3^s} + \frac{15}{3^{2s}} \right)
    \prod_{p \ge 5} \left( 1+ \frac{1}{p} + \frac{1}{p^s} \right) \left( 1- \frac{1}{p} \right).
\end{equation*}
Thus, Proposition~\ref{lfunc} gives
\begin{equation*}
    \int_1^\infty \frac{E^{\pm}_{\mathrm{F} , \mathrm{R}} \left( x \right)}{x^2} dx
    = A^{\pm}_{\mathrm{R}} \left( \gamma - 1 + \frac{5}{6} \log 2
    - \frac{13}{22} \log 3 + 3 \sum_{p \ge 5} \frac{\log p}{\left( p+2 \right) \left( p-1 \right)}
    \right).
\end{equation*}

On the other hand, we give an explicit representation for $r_{\mathrm{R}} \left( d \right)$. From \eqref{feuler}, we obtain
\begin{equation*}
    \sum_{0 \le n,m \le 2} 2^n 3^m f_{\sigma_{\mathrm{R}} \left( n,m \right) , d} \left( s \right)
    = W_\infty \left( \mathscr{A}_\infty , d \right) H_2 \left( d,s \right)
    H_3 \left( d,s \right)
    \prod_{p \nmid 6d} \left( 1 + \frac{1+ \left( -3d/p \right)}{p^s} \right),
\end{equation*}
where
\begin{align*}
    H_2 \left( d,s \right)
    &= \sum_{0 \le n \le 2} 2^n \sum_{\substack{\ell_2 \in \BLC_2 \\ \ell_2 \subseteq \mathscr{A}^{\left( n \right)}_2}} w_2 \left( \ell_2 , d , s \right)
    =
    \begin{dcases}
        1 &\text{if}~ d \equiv \pm 1 \pmod{8}, \\
        1 + \frac{2}{2^s} &\text{if}~ d \equiv \pm 3 \pmod{8}, \\
        2^{v_2 \left( d \right) -1} &\text{if}~ 2 \mid d, \\
    \end{dcases}\\
    H_3 \left( d,s \right)
    &= \sum_{0 \le m \le 2} 3^m \sum_{\substack{\ell_3 \in \BLC_3 \\ \ell_3 \subseteq \mathscr{A}^{\left( m \right)}_3}} w_3 \left( \ell_3 , d , s \right)
    =
    \begin{dcases}
        1+ \frac{6}{3^{2s}} &\text{if}~ 3 \nmid d, \\
        1+ \frac{6}{3^s} &\text{if}~ d \equiv 3 \pmod{9}, \\
        1+ \frac{6}{3^s} + \frac{54}{3^{2s}} &\text{if}~ d \equiv 6 \pmod{9}.
    \end{dcases}
\end{align*}
Taking the residue at $s=1$, for $d \neq -3$, $r_{\mathrm{R}} \left( d \right)$ is given by
\begin{align*}
    r_{\mathrm{R}} \left( d \right)
    &= \sum_{0 \le n,m \le 2} 2^n 3^m r \left( \sigma_{\mathrm{R}} \left( n,m \right) , d \right)\\
    &= \lim_{s \rightarrow 1} \frac{1}{\zeta \left( s \right)} \sum_{0 \le n,m \le 2} 2^n 3^m f_{\sigma_{\mathrm{R}} \left( n,m \right) , d} \left( s \right)\\
    &= W_\infty \left( \mathscr{A}_\infty , d \right) H_2 \left( d,1 \right) H_3 \left( d,1 \right)
    \prod_{p \mid 6d} \left( 1 - \frac{1}{p} \right)
    \prod_{p \nmid 6d} \left( 1 + \frac{1+ \left( -3d/p \right)}{p} \right) \left( 1 - \frac{1}{p} \right).
\end{align*}

Combining the above calculations yields
\begin{align}
    &a^\pm_{\mathrm{R}}
    = \left( \frac{11}{40} c^\pm + a_{\mathrm{pr}}^\pm \right)
    \prod_{p} \left( 1+ \frac{2}{p} \right) \left( 1- \frac{1}{p} \right)^2, \label{ar}
    \\
    \begin{split}
        b^\pm_{\mathrm{R}}
        = I^\pm + \frac{11}{40} c^\pm \left( \gamma + \frac{5}{3} \log 2 + \frac{7}{22} \log 3 + 3 \sum_{p \ge 5} \frac{\log p}{\left( p+2 \right) \left( p-1 \right)}
        \right)
        \prod_{p} \left( 1+ \frac{2}{p} \right) \left( 1- \frac{1}{p} \right)^2\\
        \quad\quad\quad + a_{\mathrm{pr}}^\pm
        \left( 2 \gamma - 1 + 6 \sum_{p \neq 3} \frac{\log p}{\left( p + 2 \right) \left( p - 1 \right)} \right) \prod_p \left( 1 + \frac{2}{p} \right) \left( 1 - \frac{1}{p} \right)^2,\notag
    \end{split}
\end{align}
where $a_{\mathrm{pr}}^+ = 0$, $a_{\mathrm{pr}}^- = \frac{3}{10}$, and, by Proposition~\ref{lfunc}, 
\begin{equation*}
    I^{\pm}
    =
    \int^{\infty}_1 \frac{E^{\pm}_{\mathrm{D}, \mathrm{R}} \left( x \right)}{x^2} dx
    = \lim_{s \rightarrow 1} \left( L^{\pm}_{3,\mathrm{R}} \left( s \right) - \frac{sA^{\pm}_{\mathrm{R}}}{s-1} \right).
\end{equation*}
Note that $I^\pm$ is the only obstacle to a further quantitative analysis of $b^\pm_{\mathrm{R}}$. 

\printbibliography
\end{document}